\documentclass[12pt,reqno]{amsart}
\usepackage[T1]{fontenc}
\usepackage{lmodern,amsmath,amssymb,mathtools}
\usepackage[a4paper,top=30mm,bottom=29mm,left=30mm,right=30mm]{geometry}
\usepackage[expansion=false]{microtype}
\usepackage[hidelinks]{hyperref}
\hypersetup{pdftitle={Existence and optimal compactness for the sigma-k-Yamabe problem},pdfauthor={Chuanqiang Chen, Zhenghuan Gao, and Wangzhe Wu}}
\newtheorem{theorem}{Theorem}[section]
\newtheorem{lemma}[theorem]{Lemma}
\newtheorem{remark}[theorem]{Remark}
\newcommand{\Ric}{\operatorname{Ric}}
\newcommand{\tr}{\operatorname{tr}}
\newcommand{\dd}{\mathrm{d}}
\numberwithin{equation}{section}
\allowdisplaybreaks[2]
\title[Existence and optimal compactness for the $\sigma_k$-Yamabe problem]{Existence and optimal compactness for the $\sigma_k$-Yamabe problem}

\author[Chuanqiang Chen]{Chuanqiang Chen}
\address{School of Mathematics and Statistics,
Ningbo University, Ningbo, Zhejiang, China}
\email{chenchuanqiang@nbu.edu.cn}

\author[Zhenghuan Gao]{Zhenghuan Gao}
\address{School of Mathematics and Statistics, Xi'an Jiaotong University, Xi'an, Shaanxi, China}
\email{gzhmath@xjtu.edu.cn}

\author[Wangzhe Wu]{Wangzhe Wu}
\address{School of Mathematics and Statistics,
Ningbo University, Ningbo, Zhejiang, China}
\email{wuwz18@mail.ustc.edu.cn}

\date{}
\begin{document}
\begin{abstract}
Let $(M^n,h)$ be a smooth closed connected Riemannian manifold
with $n\ge3$ and $h$ $k$-admissible for some $2\le k\le n$.
For $n\le N(k)$, we prove that $[h]$ contains a smooth metric
$g$ satisfying $\sigma_k(g^{-1}A_g)=1$.
In particular, this solves the positive $k$-Yamabe problem
for every $2\le k\le n$ in dimensions $n\le N(k)$.
Outside the round conformal class, the solution set is compact
in $C^\infty$. In a companion paper, we construct noncompact
examples for every $n>N(k)$, proving sharpness.
In particular, $N(2)=N(3)=26$.
For $k=2$, Deng, Lu, Wei and Ye first proved compactness
for $5\le n\le26$, and Deng, Lu and Wei first proved noncompactness
for $ n\ge27$.
Our proof of compactness applies to all $k\ge2$ without
requiring the linearized equation to be in divergence form. It combines a local dilation identity, a comparison
with a Green function and the positive mass theorem.
\end{abstract}
\maketitle
\section{Introduction}

\subsection{The \texorpdfstring{$\sigma_k$}{sigma-k}-Yamabe equation and main result}

Let $(M^n,h)$ be a smooth closed connected Riemannian manifold, with
$n\ge3$. For $g\in[h]$, its Schouten tensor is
\begin{equation}\label{intro:schouten}
 A_g:=\frac{1}{n-2}\left(\Ric_g-\frac{R_g}{2(n-1)}g\right).
\end{equation}
For a self-adjoint endomorphism $S$, let $\lambda(S)$ be its
eigenvalue vector and write $\sigma_k(S):=\sigma_k(\lambda(S))$,
where $\sigma_k$ is the $k$th elementary symmetric polynomial.
The G\aa rding cone is
\begin{equation}\label{intro:cone}
 \Gamma_k:=\{\lambda\in\mathbb R^n:\sigma_j(\lambda)>0
                         \text{ for }1\le j\le k\}.
\end{equation}
A metric $g$ is $k$-admissible if
$\lambda(g^{-1}A_g)\in\Gamma_k$ at every point. On this cone, we set
\begin{equation}\label{intro:Fk}
           F_k:=\left(\frac{\sigma_k}{\binom nk}\right)^{1/k},
           \qquad F_k(I)=1 .
\end{equation}
The operator is increasing and concave, as in the theory of
Hessian equations~\cite{lit1-cns}. For the conformal
formulation and the role of the Schouten tensor, see \cite{lili,lit1-via}.

For $g\in[h]$ we write
\begin{equation}\label{intro:conformal-variables}
 g=e^{2u}h .
\end{equation}
By \eqref{intro:schouten},
\begin{align}\label{12122335}
    \tr_g A_g=\sigma_1(g^{-1}A_g)=\frac{R_g}{2(n-1)}.
\end{align}
Thus $k=1$ is the Yamabe problem.

The positive $k$-Yamabe problem asks whether every conformal class
containing a $k$-admissible metric contains a $k$-admissible solution
of $\sigma_k(g^{-1}A_g)=1$. This corresponds to the case
$(F_k,\Gamma_k)$ of Conjecture~1.1$'$ of A.~Li and Y.Y.~Li~\cite{lili}.
The normalizations $F_k=1$ and $\sigma_k=1$ are equivalent
under constant rescaling, since
\begin{equation}\label{intro:normalization}
 \sigma_k((cg)^{-1}A_{cg})
 =c^{-k}\sigma_k(g^{-1}A_g)
 \qquad(c>0).
\end{equation}

Existence is known for $k=1$, for $k=2$, and whenever
$n\le2k$. It is also known for every $k$ on locally
conformally flat manifolds.
For references, see Section~\ref{12171028}.

For $2<k<n/2$, existence on general manifolds remains
a fundamental open problem in conformal geometry
(see, for instance, \cite[\S5.3, Problem~1]{stw12}).
In this paper, we establish existence in the range
$2k<n\le N(k)$ under the assumption that
$h$ is $k$-admissible.

The compactness of the solution set of the $\sigma_k$-Yamabe
problem for $k\ge2$ has attracted considerable attention
(see, for instance,
\cite{cgy,gv,lili-first,lit1-lngreen,lnweyl,linguyen,stw12,
lit1-tw-critical,via02}).
Throughout the discussion of compactness, we exclude the
round conformal class.
By analogy with the classical Yamabe problem, it is natural
to expect that, for each fixed $k$, compactness holds in low
dimensions and fails in general in sufficiently high dimensions.

For $k=1$, the sharp dimension bound for compactness is
$24$~\cite{lit1-brendle,lit1-bm,kms}.
For $k=2$, Deng, Lu, Wei and Ye~\cite{dlwy} first proved
compactness for $5\le n\le26$.
Deng, Lu and Wei~\cite{dlw} constructed noncompact
examples in every dimension $n\ge27$. These results
give the sharp bound $26$.
For $k\ge3$, to the best of our knowledge, even the precise
value of the sharp dimension bound had not been conjectured.

In this paper, we determine
the sharp dimension bound for compactness for every $k\ge2$.
For $k\ge2$, let $N(k)$ be given by the middle
column below. In the companion paper~\cite{cgw}, we construct, for every
$k\ge2$ and $n\ge N(k)+1$, a nonround conformal class on
$\mathbb S^n$ in which the solution set is noncompact.
\begin{equation}\label{intro:threshold}
 \begin{array}{c|c|c}
 k & N(k) & N(k)+1 \\ \hline
 2,3          &26&27\\
 4            &27&28\\
 5,6          &28&29\\
 7\le k\le9   &2k+15&2k+16\\
 10,11        &34&35\\
 12\le k\le25 &2k+11&2k+12\\
 26,27        &62&63\\
 k\ge28       &2k+7&2k+8
 \end{array}
\end{equation}

\begin{theorem}\label{main}
Let $(M^n,h)$ be a smooth closed connected Riemannian manifold with
$n\ge3$ and $2\le k\le n$. Suppose that $h$ is $k$-admissible and
that $(M^n,h)$ is not conformally diffeomorphic to the round sphere.
If $n\le N(k)$, then the set
\[
 \big\{g\in[h]: g\text{ is smooth and }\sigma_k(g^{-1}A_g)=1
                   \text{ on }M\big\}
\]
is nonempty and compact in the $C^\infty$ topology.
\end{theorem}

Our proof of compactness for $k=2$ is independent of
and different from that of Deng, Lu, Wei and Ye.
We treat all $k\ge2$ by the same argument, which does not
require the linearized $\sigma_k$-Yamabe equation to be
in divergence form.

\begin{remark}
Every solution in Theorem~\ref{main} is automatically
$k$-admissible, as observed by Viaclovsky~\cite{lit1-via}.
Indeed, at a maximum of $u$ we have $\dd u=0$. The conformal
change formulas \eqref{inner:conformal} and \eqref{inner:raise} give
\[
 g^{-1}A_g=e^{-2u}h^{-1}(A_h-\nabla_h^2u),\qquad
 \nabla_h^2u\le0 .
\]
Since $h$ is $k$-admissible and $-\nabla_h^2u$ is nonnegative
there, $\lambda(g^{-1}A_g)\in\Gamma_k$ at this point.
The equation $\sigma_k=1$ and the connectedness of $M$ then
keep the eigenvalues in the same component $\Gamma_k$ of
$\{\sigma_k>0\}$ throughout $M$.
\end{remark}
\begin{remark}
To see why the round class is excluded, take the round metric $g_*$
of sectional curvature $2$ and its pullback $g_a$ by $y\mapsto ay$
in stereographic coordinates. Then
\[
 g_*=\frac{|\dd y|^2}{(1+|y|^2/2)^2},
 \qquad
 g_a=\frac{a^2|\dd y|^2}{(1+a^2|y|^2/2)^2},
 \qquad a>0.
\]
Since $g_*^{-1}A_{g_*}=I$, each $g_a$ satisfies $F_k(g_a^{-1}A_{g_a})=1$.
At $y=0$ we have $g_a(0)=a^2g_*(0)$. By
\eqref{intro:normalization}, the metrics $\binom nk^{1/k}g_a$
solve $\sigma_k=1$ and are unbounded in $C^0$ as $a\to\infty$.
\end{remark}

\subsection{Existence, rigidity, and compactness}\label{12171028}

For $k=1$, Yamabe~\cite{lit1-yamabe} introduced a variational approach
based on subcritical approximation.
Trudinger~\cite{lit1-trudinger} identified a gap in the original
proof and established existence when the Yamabe constant is
sufficiently small, including the nonpositive case.
Aubin~\cite{lit1-aubin} proved existence whenever the Yamabe
constant is strictly below that of the round sphere.
Using local test functions, he established this strict inequality
for $n\ge6$ on manifolds that are not locally conformally flat.
Schoen~\cite{lit1-schoen} resolved the remaining cases by
constructing test functions from the Green function of the
conformal Laplacian and applying the positive mass theorem.
Lee and Parker~\cite{lp} introduced conformal normal coordinates
and gave a unified treatment of Aubin's local argument and
Schoen's global argument.

Schoen~\cite{lit1-schoenvar} asked for uniform bounds for all
normalized solutions in a fixed conformal class and developed
the blow-up approach to this problem. The classification of
entire solutions by Caffarelli, Gidas and Spruck~\cite{lit1-cgs}
identifies the standard bubble at a blow-up point.
On closed manifolds with positive Yamabe constant that are
not conformally equivalent to the round sphere,
Druet~\cite{lit1-druet} established compactness for $3\le n\le5$.
Li and Zhang~\cite{lit1-lz} and, independently,
Marques~\cite{lit1-marques} extended this result to $3\le n\le7$.
For $n\ge6$, Li and Zhang~\cite{lit1-lz} and
Marques~\cite{lit1-marques} proved compactness if the Weyl
tensor $\mathcal W_h$ is nowhere zero. For $n\ge8$, Li and
Zhang also proved compactness under the weaker condition
$|\mathcal W_h|+|\nabla_h\mathcal W_h|>0$ on $M$.

Without additional curvature assumptions the sharp dimension
bound for the classical problem is $24$.
\[
\begin{array}{rll}
       n\le24 & \text{compactness} & \text{Khuri, Marques and Schoen~\cite{kms}},\\
 25\le n\le51 & \text{noncompact examples} & \text{Brendle and Marques~\cite{lit1-bm}},\\
       n\ge52 & \text{noncompact examples} & \text{Brendle~\cite{lit1-brendle}} .
\end{array}
\]
The proof of compactness combines the sign of a local Pohozaev
form with the positive mass theorem.

For $k\ge2$, we assume that $h$ is $k$-admissible. In all
compactness statements we exclude the round conformal class.
On closed locally conformally flat manifolds, Li and
Li~\cite{lili-first} proved existence and compactness for all $k$.
Independently, Guan and Wang~\cite{gw} proved existence by a
conformal flow in this setting for $n\ne2k$.

The $\sigma_2$-Yamabe equation has a special divergence
structure. By the contracted Bianchi identity, the first
Newton tensor
\[
 T_1(A_g):=(\tr_g A_g)g-A_g
\]
is divergence free. This property underlies the variational
structure of the equation. For $k\ge3$, the Newton tensor
$T_{k-1}(A_g)$ need not be divergence free on a general
manifold~\cite{bg-variational}.

For every $k\ge2$, we derive the local dilation identity
\eqref{inner:signed} by testing the trace equation
\eqref{inner:trace} against the dilation test function $\Phi$.
This derivation makes no use of the divergence structure
of the $\sigma_2$-Yamabe equation.

In dimension four, $\int_M \sigma_2(g^{-1}A_g)\,\dd v_g$ is
conformally invariant. Chang, Gursky and Yang used this
invariant to construct $2$-admissible metrics under geometric
integral assumptions~\cite{lit1-cgy}. They also proved existence
and compactness for $k=2$~\cite{cgy}. Gursky and
Viaclovsky~\cite{gv-volume} proved compactness for $2\le k\le4$
in dimension four.

For $k=2$, Ge and Wang~\cite{lit1-gewang} proved
existence on oriented manifolds of dimension $n\ge9$ when
the Weyl tensor is not identically zero.
Sheng, Trudinger and Wang~\cite{stw} used the variational
structure to prove existence for all $n\ge5$. In the same
range, Ge, Wang and Wei~\cite{gww} proved that the infimum
\[
 \inf_{g\in[h],\ R_g>0}
 \frac{\displaystyle\int_M\sigma_2(g^{-1}A_g)\,\dd v_g}
      {\operatorname{Vol}_g(M)^{(n-4)/n}}
\]
is attained by a strictly $2$-admissible solution of the
$\sigma_2$-Yamabe equation whenever both this infimum and the
Yamabe constant are positive.

For $k=2$ and $n\ge5$, Wu~\cite{lit1-wu}
proved that if $h$ is a positive Einstein metric, then
every conformal metric with constant $\sigma_2$-curvature
is Einstein. Consequently, the normalized solution is
unique unless $(M,h)$ is conformally diffeomorphic to
the round sphere.

For general $k$, Gursky and Viaclovsky~\cite{gv}
proved existence and compactness for $n<2k$.
Trudinger and Wang~\cite{lit1-tw-critical} treated the case $n=2k$.
For $n\le2k$, Li and Nguyen~\cite{linguyen}
obtained both results for a larger class of equations.
Their existence proof uses Y.Y.~Li's degree theory for
nonlinear elliptic operators~\cite{lit26-degree}.

Li and Nguyen~\cite{linguyen} also proved
compactness for families of solutions satisfying
\[
 \Ric_g\ge-(n-1)\alpha^2g
\]
for some fixed $\alpha\ge0$.
When $n\le2k$, this condition follows from
$k$-admissibility, which implies $\Ric_g\ge0$
by Guan, Viaclovsky and Wang~\cite{lit1-gvw}.
For $n>2k$, $k$-admissibility alone does not imply
nonnegative Ricci curvature.

More recently, Li and Nguyen~\cite{lnweyl}
established compactness and existence for a general class
of fully nonlinear Yamabe equations under a nonvanishing
condition on the Weyl tensor of the background metric.
For the $\sigma_k$-Yamabe problem, their results apply
if $h$ is $k$-admissible and either
\[
 \begin{aligned}
 &n\ge6,\qquad |\mathcal W_h|>0 &&\text{on }M,
 \quad\text{or}\\
 &n\ge8,\qquad |\mathcal W_h|+|\nabla_h\mathcal W_h|>0
 &&\text{on }M.
 \end{aligned}
\]

For $2k<n\le N(k)$, Theorem~\ref{main} establishes both
existence and compactness without any additional curvature
assumptions on the background metric or the solution metrics.
The key is to derive uniform a priori estimates for the
critical equation and its subcritical approximations.
We outline the proof below.

\subsection{Outline of the proof}

For $n\le2k$, Theorem~\ref{main} follows from
Li and Nguyen~\cite{linguyen}.
Indeed, taking $(f,\Gamma)=(\sigma_k^{1/k},\Gamma_k)$
and $\psi\equiv1$ gives existence and a uniform $C^5$
bound for $u$. Standard elliptic estimates then give
$C^\infty$ compactness.

It remains to consider $2k<n\le N(k)$.
Under the hypotheses of Theorem~\ref{main}, we first
derive a priori estimates for smooth admissible solutions of
\[
 F_k(g^{-1}A_g)=e^{-\delta u/k},\qquad
 g=e^{2u}h,\qquad 0\le\delta\le k.
\]
By Lemma~\ref{lem:height-regularity}, it suffices to bound
$\max_M u$ independently of $\delta$.
At $\delta=0$, these estimates imply compactness.

Suppose by contradiction that $\max_M u_j\to\infty$.
Rescaling around a maximum point, we obtain the round
limit \eqref{inner:bubble} at the scale $\ell_j$.
To measure the error in this approximation, we introduce
a nonnegative quantity $\mathcal P_j$ in \eqref{defect}.

The main idea is to apply the same local dilation identity
\eqref{inner:signed} on balls of different radii to obtain
two incompatible estimates
\begin{align}\label{12180052}
    c\ell_j^{n-2k}\le\mathcal P_j=o(\ell_j^{n-2k}).
\end{align}

On the full coordinate ball, we reduce the upper bound in \eqref{12180052}
to the positivity of a quadratic form $\mathfrak Q_k$ in Section~\ref{inner:section}.
The analysis of this quadratic form in
Section~\ref{sec:dimension-certificate} and
Appendix~\ref{app:algebra} determines the dimension
bound $N(k)$.

On smaller balls, the dilation identity allows us to
compare the spherical mean of the conformal factor
with the Green function of the conformal Laplacian.
The positive mass theorem then gives the lower bound
for every $n>2k$, as shown in Sections~\ref{sec:cylinder}
and~\ref{sec:green}.

This contradiction in \eqref{12180052} establishes the desired a priori estimates.
Finally, in Section~\ref{sec:continuation}, we combine these
estimates with the eigenvalue theorem of Duncan and
Nguyen~\cite{dn} and Schaefer's fixed point
theorem to obtain a solution of the critical equation.

\section*{Acknowledgments}
The authors would like to thank Prof. Bin Deng for valuable comments and suggestions.

\section{The inner projection}\label{inner:section}

Throughout the proof, we assume $k\ge2$ and $n>2k$.
Let $(M^n,h)$ be a smooth closed connected Riemannian manifold
with $h$ $k$-admissible.
Let $u$ be a smooth admissible solution of
\begin{equation}\label{peak-eq}
 F_k(g^{-1}A_g)=e^{-\delta u/k},\qquad g=e^{2u}h,\qquad
 \lambda(g^{-1}A_g)\in\Gamma_k,\qquad 0\le\delta\le k.
\end{equation}
We first derive a priori estimates for such solutions.
Existence will be proved in Section~\ref{sec:continuation}.
When $\max_M u\to\infty$, Lemma~\ref{lem:peak-limit} identifies the
rescaled limit at a maximum as the round metric
$(1+|y|^2/2)^{-2}|\dd y|^2$. We use its
dilation test function $\Phi$ from \eqref{inner:dilation-field} first
on the full coordinate ball and then on smaller balls in
Section~\ref{sec:cylinder}. Throughout this section, $c$ and $C$ denote positive constants
that may change from line to line. Any dependence on $\rho$
is explicitly indicated by a subscript, as in $C_\rho$.

\subsection{Rescaling at a maximum}

We write $I$ for the Euclidean metric or the identity matrix,
as appropriate, and $D$ and $D^2$ for the Euclidean gradient
and Hessian. We sum over repeated coordinate indices.
We use $I$ to identify Euclidean vectors and covectors, so
$x_a=\delta_{ab}x^b$. For a metric $b$, $\dd u$ is the
differential of $u$ and $\nabla_b u=b^{-1}\dd u$ is its gradient.
The conformal change formula is
\begin{align}
 W_b[u]&:=b^{-1}\left(A_b-\nabla_b^2u+\dd u\otimes \dd u-\frac12|\dd u|_b^2 b\right),\label{inner:conformal}\\
 (e^{2u}b)^{-1}A_{e^{2u}b}&=e^{-2u}W_b[u].\label{inner:raise}
\end{align}
Here $W_b[u]=b^{-1}A_{e^{2u}b}$ uses $b$ to raise the index.
By \eqref{intro:schouten}, constant rescaling leaves the Schouten
tensor unchanged as a $(0,2)$-tensor. Thus, for constants
$c\in\mathbb R$ and $r>0$, we have
\begin{equation}\label{12122344}
 W_b[u+c]=W_b[u],\qquad W_{r^2b}[u]=r^{-2}W_b[u].
\end{equation}
By \eqref{inner:raise} and homogeneity of $F_k$, \eqref{peak-eq} is
equivalent to
\begin{equation}\label{inner:equation-u}
 F_k(W_h[u])=e^{(2-\delta/k)u},\qquad \lambda(W_h[u])\in\Gamma_k .
\end{equation}
The cone $\Gamma_k$ is convex, and $F_k$ extends continuously to \(\overline{\Gamma_k}\) with \(F_k=0\) on \(\partial\Gamma_k\)~\cite{lit1-cns,lit26-garding}.

We use the conformal Laplacian both in the proof of
Lemma~\ref{lem:peak-limit} and in the Green function comparison
in Section~\ref{sec:green}. Set $\Delta_h:=\operatorname{div}_h\nabla_h$
and write $g=e^{2u}h=V^{4/(n-2)}h$ with $V:=e^{(n-2)u/2}$. Then
\begin{equation}\label{intro:scalar-factor}
 L_h:=-\Delta_h+\frac{n-2}{4(n-1)}R_h,\qquad
 L_hV=\frac{n-2}{4(n-1)}R_g V^{(n+2)/(n-2)} .
\end{equation}
By \eqref{12122335},
we obtain
\begin{equation}\label{intro:positive-scalar}
 \lambda(g^{-1}A_g)\in\Gamma_k\ \Longrightarrow\ R_g>0
  \ \Longrightarrow\ L_hV>0 .
\end{equation}

\begin{lemma}[Limit at a maximum]\label{lem:peak-limit}
Let $u_j$ solve \eqref{peak-eq} with $0\le\delta_j\le k$ and
$u_j(z_j)=\max_M u_j\to\infty$. Choose coordinates $x$ centered at
$z_j$ with $h_{ab}(0)=\delta_{ab}$ and uniform bounds of every order
for the coefficients of $h$ on a fixed ball.  Set
\begin{equation}\label{intro:scale}
 \ell_j:=e^{-\frac{2k - \delta_j}{2k}u_j(z_j)},\qquad
 q_j(y):=u_j(z_j)-u_j(\ell_j y).
\end{equation}
Then
\begin{equation}\label{inner:bubble}
 \delta_j\longrightarrow0,\qquad
 q_j\longrightarrow\log(1+|y|^2/2)
 \quad\text{in }C^\infty_{\rm loc}(\mathbb R^n).
\end{equation}
\end{lemma}

\begin{proof}
Under $x=\ell_j y$, the pullback of $h$ is $\ell_j^2 h_j$, where
$h_j:=h_{ab}(\ell_j y)\,\dd y^a\,\dd y^b$. So the pullback of $e^{2u_j}h$ is
\begin{equation}\label{inner:normalized}
 \ell_j^2e^{2u_j(\ell_j y)}h_j
 =\ell_j^2e^{2u_j(z_j)}e^{-2q_j}h_j .
\end{equation}
Since $\ell_j\to0$, we have $h_j\to |\dd y|^2$ smoothly on compact sets.

Note that $\ell_j^2e^{2u_j(z_j)}$ are constants. By \eqref{12122344}, the conformal change formula
\eqref{inner:raise}, and the original equation
\eqref{peak-eq}, together with
$\ell_j^2=e^{-(2-\delta_j/k)u_j(z_j)}$, we obtain
\begin{equation}\label{inner:scaled}
 F_k(W_{h_j}[-q_j])
 =\ell_j^2e^{(2-\delta_j/k)u_j(\ell_j y)}
 =e^{-(2-\delta_j/k)q_j}.
\end{equation}
By the maximum condition and $0\le\delta_j\le k$,
\[
 q_j(0)=0,\qquad q_j\ge0,\qquad 1\le 2-\delta_j/k\le2.
\]
Since $1\le2-\delta_j/k\le2$, the functions
$s\mapsto e^{-(2-\delta_j/k)s}$ have uniform $C^2$ bounds
on $[0,\infty)$.
By \eqref{inner:conformal}, equation \eqref{inner:scaled}
satisfies Chen's local estimate
\cite[Theorem~1(a)]{chen}, which does not require a uniform
positive lower bound for the right-hand side.
Since $h_j\to I$ smoothly on compact sets, this estimate gives
\[
 \sup_{|y|<R}(|Dq_j|_I+|D^2q_j|_I)\le C_R
\]
for every fixed $R>0$ and all sufficiently large $j$,
where $C_R$ is independent of $j$.
Using $q_j(0)=0$, we also obtain
\[
 0\le q_j(y)
 =\int_0^1 Dq_j(sy)\cdot y\,\dd s
 \le RC_R
 \qquad(|y|<R).
\]
Thus \eqref{inner:scaled} gives
$F_k(W_{h_j}[-q_j])\ge e^{-2RC_R}$ for $|y|<R$.
So $\lambda(W_{h_j}[-q_j])$ keeps
in a fixed compact subset of $\Gamma_k$.
Evans--Krylov estimates
\cite{lit26-evans,lit26-krylov} and differentiation of
the equation then give smooth bounds on smaller balls.
Passing to a diagonal subsequence, we have
\[
 q_j\longrightarrow q
 \quad\text{in }C^\infty_{\rm loc}(\mathbb R^n),
 \qquad
 \delta_j\longrightarrow\delta\in[0,k].
\]

To apply the Euclidean classification, write
$g:=e^{-2q}|\dd y|^2=V_\infty^{4/(n-2)}|\dd y|^2$ with $V_\infty:=e^{-(n-2)q/2}$.
Passing to the limit in \eqref{inner:scaled} and using
\eqref{inner:raise}, we obtain
\begin{equation}\label{inner:liouville-equation}
 F_k(g^{-1}A_g)
 =e^{\delta q/k}
 =V_\infty^{-2\delta/[k(n-2)]}.
\end{equation}
Admissibility and \eqref{intro:scalar-factor} give
\[
 -\Delta_I V_\infty
 =\frac{n-2}{4(n-1)}
   R_g V_\infty^{(n+2)/(n-2)}
 >0.
\]
Equation \eqref{inner:liouville-equation} is in the
range of Li and Li~\cite[Theorem~1.3]{lili}, with
\[
 1\le p=\frac{n+2}{n-2}-\frac{2\delta}{k(n-2)}
 \le\frac{n+2}{n-2}.
\]
The strict inequality $-\Delta_I V_\infty>0$ excludes the constant solution.
Their theorem therefore gives $p=(n+2)/(n-2)$, hence $\delta=0$,
and identifies $V_\infty$ as a round bubble.
Since $V_\infty(0)=\max_{\mathbb R^n}V_\infty=1$, we have
\[
 V_\infty=(1+c|y|^2)^{-(n-2)/2}
 \qquad\text{for some }c>0.
\]
Thus $q=\log(1+c|y|^2)$. Since $Dq(0)=0$ and $D^2q(0)=2cI$,
\eqref{inner:conformal} and \eqref{inner:liouville-equation} give
\begin{align*}
    &2c=F_k(2cI)=F_k(g^{-1}A_g)(0)=1,\\
    \Rightarrow &q=\log(1+|y|^2/2).
\end{align*}
Every subsequence admits a further subsequence with
this same limit, which proves \eqref{inner:bubble}.
\end{proof}

\subsection{The trace equation and the two defect integrals}

In this subsection, we derive the error equation around the
standard bubble, introduce the dilation test function, and define
a nonnegative quantity measuring the error for the subsequent
quantitative blow-up analysis.

Let $u_j$ and $z_j$ be as in Lemma~\ref{lem:peak-limit}.
Then $\ell_j\to0$ and $\delta_j\to0$. Set
\begin{equation}\label{12141603}
 t:=|y|,\qquad B:=1+\frac{t^2}{2},\qquad
 g_*:=B^{-2}|\dd y|^2 .
\end{equation}
By \eqref{inner:bubble}, the normalized metrics $e^{-2q_j}h_j$
in \eqref{inner:normalized} converge smoothly to $g_*$ on fixed balls.
A subscript $*$ refers to $g_*$, which has sectional curvature $2$
and satisfies $g_*^{-1}A_{g_*}=I$.
We now choose conformal normal coordinates to control the error
from the volume density on expanding balls in
\eqref{inner:density-phi} and \eqref{inner:density-errors}.

We apply the construction of Lee and Parker
\cite[Theorem~5.1 and its proof]{lp} with order $n+1$
to avoid an extra logarithmic factor in \eqref{inner:volume-error}.
For each $z_j$ we obtain a smooth function $\psi_j$ on $M$ satisfying
\begin{align}\label{12131206}
   \psi_j(z_j)=0, \qquad \dd\psi_j(z_j)=0,
\end{align}
such that, in geodesic normal coordinates $x$ for
$\beta_j:=e^{-2\psi_j}h$ at $z_j$, we have
\begin{equation}\label{inner:volume}
 (\beta_j)_{ab}(x)x^b=x_a,\qquad
 \sqrt{\det\beta_j}=1+O_2(|x|^{n+1}).
\end{equation}
The first identity is the Gauss lemma. Here $T=O_a(r^b)$ means
that $|\partial^\alpha T|\le C r^{b-|\alpha|}$ componentwise
for $|\alpha|\le a$ in the indicated coordinates.

We fix these choices smoothly in the center on each of finitely
many coordinate neighborhoods. When passing to a limit of centers
we work in a single such neighborhood containing the limit.
By compactness, the Lee--Parker construction gives a common
coordinate radius $r_0>0$ and uniform smooth bounds for
$\psi_j$ and the coefficients of $\beta_j$.
Since $\psi_j(z_j)=0$, we have
$h_{ab}(0)=(\beta_j)_{ab}(0)=\delta_{ab}$.
Thus the proof of Lemma~\ref{lem:peak-limit} applies in these coordinates.

To separate the change in the background metric from the error
in $q_j$, set
\begin{align}\label{12141123}
     \widetilde\beta_j:=(\beta_j)_{ab}(\ell_j y)\,\dd y^a\,\dd y^b,\qquad
 K_j:=B^{-2}\widetilde\beta_j,\qquad
 w_j:=q_j-\psi_j(\ell_j y)-\log B .
\end{align}
Since $h_j=e^{2\psi_j(\ell_j y)}\widetilde\beta_j$, the normalized
metric in \eqref{inner:normalized} satisfies
\begin{equation}\label{inner:rescaled-metric}
 e^{-2q_j}h_j
 =e^{-2(q_j-\psi_j(\ell_j y))}\widetilde\beta_j
 =e^{-2w_j}K_j .
\end{equation}
We have
\begin{align}\label{12142058}
    \widetilde\beta_j\to |\dd y|^2, \qquad \text{and}\qquad \psi_j(\ell_j y)\to0,
\end{align}
smoothly on compact sets. Combining \eqref{12142058} with
\eqref{inner:bubble} in \eqref{12141123} and using \eqref{12141603} gives
\begin{align}\label{12142059}
   K_j\to g_*, \qquad  \text{and}\qquad w_j\to0,
\end{align}
in $C^\infty_{\rm loc}$.
Moreover, 
\begin{align}\label{12161707}
    w_j(0)=0, \qquad \dd w_j(0)=0
\end{align}
 by the maximum condition
and \eqref{12131206}.

Applying \eqref{inner:raise} to both expressions for the
metric in \eqref{inner:rescaled-metric} and using \eqref{inner:scaled},
we obtain
\begin{align}\label{12131654}
    e^{2w_j}F_k(W_{K_j}[-w_j])
 =e^{2q_j}F_k(W_{h_j}[-q_j])=e^{\delta_j q_j/k}.
\end{align}
In local estimates we suppress the index $j$, writing
$z=z_j$, $\ell=\ell_j$ and $\delta=\delta_j$.
Thus $r:=|x|=\ell t$.
For any metric $b$, write
\begin{align}\label{12131652}
    J_b:=\tr_b A_b= \frac{R_b}{2(n-1)}.
\end{align}
Combining \eqref{intro:scale}, \eqref{inner:rescaled-metric} and \eqref{12131654}
with the trace of \eqref{inner:conformal}, we obtain

 \begin{align}
  &q(y)=u(z)-u(\ell y)=\log B+w(y)+\psi(\ell y), \label{12131702}\\
  &F_k(W_K[-w])=e^Z,\qquad
  Z:=\frac{\delta}{k}q-2w,\label{inner:Z}\\
 &\tr W_K[-w]=J_K+\Delta_K w-\frac{n-2}{2}|\dd w|_K^2 \label{12131703}.
 \end{align}
Therefore by \eqref{inner:Z} and \eqref{12131703}, we get the equation for $w$:
\begin{align}
 (\Delta_K+2n)w&=\frac nk\delta q+E_k+n-J_K, 
 \label{inner:trace}
\end{align}
where
\begin{align}\label{12161451}
    E_k&:=\tr W_K[-w]+\frac{n-2}{2}|\dd w|_K^2- n(1+Z) \notag\\
    &=\tr W_K[-w]-n F_k(W_K[-w])+\frac{n-2}{2}|\dd w|_K^2+n(e^Z-1-Z) \ge 0.
\end{align}
Here $\tr W_K[-w]-n F_k(W_K[-w]) \ge 0$ by the Maclaurin inequality on
$\Gamma_k$. 

Differentiating the round bubble under dilations gives
\begin{align}\label{12141637}
     \mathcal X:=y\cdot\partial_y= \sum_{a=1}^n y^a\partial_{y^a}, \qquad
 \Phi:=\mathcal X(\log B)-1=\frac{t^2-2}{t^2+2} \in [-1, 1).
\end{align}
Since $\partial_t\Phi=2t/B^2$ and $g_*=B^{-2}I$, we have
\begin{equation}\label{inner:phi-gradient}
 \nabla_*\Phi=B^2(\partial_t\Phi)\partial_t=2\mathcal X .
\end{equation}
Moreover,
\begin{align}
 \operatorname{div}_*\mathcal X
 &=B^n\sum_{a=1}^n\partial_{y^a}(B^{-n}y^a)\notag\\
 &=n-\frac nB\sum_{a=1}^n y^a\partial_{y^a}B \notag\\
 &=n\bigl(1-\mathcal X(\log B)\bigr)
 =-n\Phi. \label{12141713}
\end{align}
Consequently,
\begin{equation}\label{inner:dilation-field}
 (\Delta_*+2n)\Phi=0,\qquad
 \Phi\le0\ \text{for }t\le\sqrt2,\qquad
 \Phi\ge0\ \text{for }t\ge\sqrt2 .
\end{equation}
Put $R_\ell:=r_0/\ell$, with $r_0$ as above.
Define the two weighted integrals by
\begin{equation}\label{inner:defect-pieces}
 Q_\pm:=\int_{t<R_\ell}\Phi_\pm E_k\,\dd v_K,
 \qquad \Phi_\pm:=\max(\pm\Phi,0).
\end{equation}
So by local smooth convergence of $w$, we have
\begin{align}\label{12161314}
    Q_- = -\int_{t \le \sqrt{2}} \Phi E_k\,\dd v_K \rightarrow 0.
\end{align}
Testing \eqref{inner:trace} against $\Phi$ gives the difference
$Q_+-Q_-$. Besides we also need the control of $Q_++Q_-$. The two integrals behave
differently under rescaling. The integral $Q_-$ is over the fixed ball $t<\sqrt2$,
while $Q_+$ is over $\sqrt2<t<R_\ell$, whose outer radius
tends to infinity.

In normal coordinates $x$ centered at $z$, we have
$\beta(0)=I$ and $\partial_a\beta(0)=0$.
For $d\ge2$, define the homogeneous Taylor term
\[
 H_{d,z}(x):=
 \sum_{|\alpha|=d}
 \frac{\partial^\alpha(\log\beta)(0)}{\alpha!}\,x^\alpha.
\]
Here $\log\beta$ is the matrix logarithm, and the derivatives
are taken in the $x$ coordinates. For any integer $m\ge1$,
\begin{align}\label{12131842}
    \log\beta(x)
 =\sum_{d=2}^{m}H_{d,z}(x)+O(|x|^{m+1}),
\end{align}
where the sum is empty if $m=1$. 

Under $x=\ell y$, this term becomes
$H_{d,z}(\ell y)=\ell^d H_{d,z}(y)$.
Its squared norm on any fixed $y$-ball is therefore
$O(\ell^{2d})$, which is $o(\ell^{n-2k})$ when $2d>n-2k$. We therefore set
\begin{equation}\label{indices}
 m:=\max\left\{1,\left\lfloor\frac{n-2k}{2}\right\rfloor\right\}.
\end{equation}
Here $\lfloor a\rfloor:=\max\{i\in\mathbb Z:i\le a\}$.
By \eqref{12131842}, the Taylor remainder is $O(|x|^{m+1})$.
Since $2m+2>n-2k$, its squared norm after $x=\ell y$ is
$O(\ell^{2m+2})=o(\ell^{n-2k})$ on fixed $y$-balls.

By \eqref{inner:volume}, $\beta(x)x=x$.
Thus, for $x\ne0$, the vector $x$ is an eigenvector of
$\beta(x)$ with eigenvalue $1$, and hence
\begin{align}\label{12131943}
    (\log\beta(x))x=0.
\end{align}
Taking the logarithm of the volume density in \eqref{inner:volume} gives
\begin{align}\label{12131944}
    \tr\log\beta=\log\det\beta=O(r^{n+1}).
\end{align}
Comparing the homogeneous Taylor terms in \eqref{12131943} and \eqref{12131944},
we obtain
\begin{align}\label{12161440}
     H_{d,z}(x)x=0,\qquad
 \tr H_{d,z}(x)=0
 \qquad(2\le d\le n).
\end{align}
The weighted estimate \eqref{scalar:moment} below bounds
the contribution of the Taylor remainder over $t<R_\ell$
by $C\mathcal R(\ell)$, where $C > 0$ is a constant and 
\begin{equation}\label{peak:error}
 \mathcal R(\ell):=\ell^{2m+2}+\ell^{n-2}(1+|\log\ell|)
                 =o(\ell^{n-2k}).
\end{equation}
Write $\theta:=y/t=x/r$. For a function $w$ of $y$ we use the
round average and the normalized $L^2$ norm at fixed $t$,
\begin{equation}\label{12132011}
 \langle w\rangle(t):=\frac1{|\mathbb S^{n-1}|}
   \int_{\mathbb S^{n-1}}w(t\theta)\,\dd\theta,\qquad
 \|w(t,\cdot)\|_2^2:=\langle |w|^2\rangle(t).
\end{equation}
Here $\dd\theta$ is the round area measure. We use the same
notation at radius $r$ for functions of $x$ and omit the
radius when it is clear. For a homogeneous matrix polynomial,
$\|H_{d,z}\|_2^2=\langle |H_{d,z}|_I^2\rangle(1)$.
We measure the total error by
\begin{equation}\label{defect}
 \mathcal P_j:=\delta+Q_++Q_-+
       \sum_{d=2}^m\ell^{2d}\|H_{d,z}\|_2^2 .
\end{equation}
 In \eqref{defect} we display $j$
only on $\mathcal P_j$. All terms on the right refer to the same
solution $u_j$ and center $z_j$.

\subsection{The two bounds and the dilation identity}

Let $u_j$ and $z_j$ be as in Lemma~\ref{lem:peak-limit}.
We establish the following two bounds for $\mathcal P_j$
defined in \eqref{defect}.

\begin{theorem}[Lower bound]\label{two}
If $(M^n,h)$ is not conformally diffeomorphic to the round sphere,
then
\begin{equation}\label{lower}
                    \liminf_{j\to\infty}\ell_j^{-(n-2k)}\mathcal P_j>0 .
\end{equation}
\end{theorem}

\begin{theorem}[Upper bound]\label{thm:upper}
Consider sums of the form
\[
 H=\sum_{\substack{2\le d\le m\\2d+4<n}}H_d,
\]
where each $H_d$ is a homogeneous symmetric matrix polynomial
of degree $d$ satisfying
\[
 H_d(y)y=0,\qquad \tr H_d=0.
\]
If the quadratic form $\mathfrak Q_k$ in \eqref{inner:form}
is positive definite on this space, then
\begin{equation}\label{upper}
                         \mathcal P_j=O(\mathcal R(\ell_j)).
\end{equation}
\end{theorem}

If the sum is empty, no positivity assumption is required.
Since $\mathcal R(\ell)=o(\ell^{n-2k})$ by \eqref{peak:error},
the two bounds exclude blow-up when both hypotheses are satisfied.
We prove Theorem~\ref{thm:upper} in this section and
Theorem~\ref{two} in Sections~\ref{sec:cylinder} and~\ref{sec:green}.

Both proofs start by testing \eqref{inner:trace} against $\Phi$.
Integrating by parts twice on $t<\rho$ gives, for $0<\rho\le R_\ell$,
\begin{align}
 \frac{n\delta}{k}\int_{t<\rho}\Phi q\,\dd v_K
      +\int_{t<\rho}\Phi E_k\,\dd v_K
   & =\int_{t<\rho}\Phi(J_K-n)\,\dd v_K\notag\\
   &\quad+\int_{t<\rho}w(\Delta_K+2n)\Phi\,\dd v_K\notag\\
   &\quad+\int_{t=\rho}(\Phi\,\partial_{\nu_K}w
                        -w\,\partial_{\nu_K}\Phi)\,\dd S_K .
 \label{inner:signed}
\end{align}
Here $\nu_K$ and $\dd S_K$ are the outward unit normal and area
measure induced by $K$ on $t=\rho$.

In polar coordinates $y=t\theta$, by the Gauss lemma, $\partial_t$ is the unit normal to
the sphere $\{|y|=t\}$ with respect to $\widetilde\beta$.
Hence 
\[
 \dd v_{\widetilde\beta}
 =\dd t\,\dd S_{\widetilde\beta}
 =t^{n-1}\mathcal D_\ell\,\dd t\,\dd\theta.
\]
Since $K=B^{-2}\widetilde\beta$, we obtain
 \begin{align}
 \dd v_K&=B^{-n}t^{n-1}\mathcal D_\ell\,\dd t\,\dd\theta,\label{12161041}\\
 \dd S_K&=B^{1-n}\dd S_{\widetilde\beta}
      =\left(\frac{t}{B}\right)^{n-1}
        \mathcal D_\ell\,\dd\theta.\label{12161042}
 \end{align}
Here
\begin{equation}\label{inner:polar-density}
 \mathcal D_\ell(y):=\sqrt{\det\widetilde\beta(y)}.
\end{equation}
Then by \eqref{inner:volume},
\begin{align}\label{12160947}
    \mathcal D_\ell(y) = 1 + O_2(\ell^{n+1}|y|^{n+1}).
\end{align}
On the unit round sphere $(\mathbb S^{n-1},\gamma_{\mathrm{rd}})$
we use the subscript $\theta$ for angular derivatives.
In particular, $\nabla_\theta$ and $\Delta_\theta$ are the
round gradient and Laplacian.

\begin{lemma}[Estimates on spheres]\label{lem:sphere-estimates}
For $1\le t\le R_\ell$ we have
\begin{equation}\label{sphere:bounds}
 t\|\partial_t w(t,\cdot)\|_2+\|\nabla_\theta w(t,\cdot)\|_2\le C,
\end{equation}
and
\begin{align}\label{12141614}
    \|w(t,\cdot)\|_2\le C(1+\log t).
\end{align}
Moreover,
\begin{equation}\label{sphere:dilation-bound}
 \left\langle
 |\Phi\mathcal Xw-w\mathcal X\Phi|
 \right\rangle\le C.
\end{equation}
In particular,
\begin{equation}\label{inner:theta-mass}
 \int_{t<R_\ell}|\Phi q|\,\dd v_K\le C,
\end{equation}
and
\begin{align}\label{12141709}
    \frac nk\int_{t<R_\ell}\Phi q\,\dd v_K
              \longrightarrow\frac{\operatorname{Vol}(g_*)}{k}.
\end{align}
Here $\operatorname{Vol}(g_*):=\int_{\mathbb R^n}\dd v_*
=2^{-n/2}|\mathbb S^n|$.
\end{lemma}

\begin{proof}
For any symmetric matrix $S$ with $\lambda(S)\in\Gamma_2$,
we have $\tr S>0$ and $(\tr S)^2-|S|^2=2\sigma_2(S)>0$.
Hence
\begin{equation}\label{inner:tangential}
 \tr S>|S|\ge\lambda_{\max}(S).
\end{equation}

On $|y|=t$, let $\nabla_T$, $\Delta_T$ and $\tr_T$ denote
the gradient, Laplacian and trace for the metric induced by
$\widetilde\beta$. By \eqref{12141123} and
\eqref{inner:rescaled-metric}, the metric
\[
 e^{-2w}K=e^{-2(w+\log B)}\widetilde\beta
\]
is $k$-admissible. Thus $\widetilde\beta^{-1}A_{e^{-2w}K}$ has
eigenvalues in $\Gamma_k\subset\Gamma_2$. Since its radial
component is at most its largest eigenvalue,
\eqref{inner:tangential} gives $\tr_T A_{e^{-2w}K}>0$.

For any smooth function $\varphi$, the Gauss lemma and
\eqref{inner:polar-density} give
\begin{align}
 \Delta_{\widetilde\beta}\varphi
 &=\frac{1}{t^{n-1}\mathcal D_\ell}
   \partial_t\!\left(t^{n-1}\mathcal D_\ell\,\partial_t\varphi\right)
   +\Delta_T\varphi\notag\\
   &=\partial_t^2\varphi+
   \left(\frac{n-1}{t}+\partial_t\log\mathcal D_\ell\right)
   \partial_t\varphi+\Delta_T\varphi.
 \label{inner:polar-laplacian}
\end{align}
The radial curves are unit-speed $\widetilde\beta$-geodesics,
so the radial component of $\nabla_{\widetilde\beta}^2\varphi$
is $\partial_t^2\varphi$. Taking $\varphi=w+\log B$ and using
$\partial_t\log B=t/B$, we obtain
\begin{equation}\label{inner:tangential-hessian}
 \tr_T\nabla_{\widetilde\beta}^2(w+\log B)
 =\Delta_T w+
 \left(\frac{n-1}{t}+\partial_t\log\mathcal D_\ell\right)
 \left(\partial_t w+\frac tB\right).
\end{equation}
Since $\log B$ is radial,
$|\dd(w+\log B)|_{\widetilde\beta}^2
=(\partial_t w+t/B)^2+|\nabla_T w|^2$.
Taking the tangential trace in \eqref{inner:conformal}
and using \eqref{inner:tangential-hessian}, we find
\begin{align}
 0&<\tr_T A_{e^{-2w}K}\notag\\
 &=\tr_T A_{\widetilde\beta}+\Delta_T w
 +\left(\frac{n-1}{t}+\partial_t\log\mathcal D_\ell\right)
  \left(\partial_t w+\frac tB\right)\notag\\
 &\quad-\frac{n-1}{2}\left(\partial_t w+\frac tB\right)^2
       -\frac{n-3}{2}|\nabla_T w|^2.
 \label{inner:tangential-trace}
\end{align}

Since $\ell t\le r_0$, the uniform curvature bounds and
\eqref{inner:volume} give
\[
 |A_{\widetilde\beta}|_{\widetilde\beta}(y)
 =\ell^2|A_\beta|_\beta(\ell y)\le C\ell^2\le Ct^{-2},
 \qquad
 \frac{n-1}{t}+\partial_t\log\mathcal D_\ell
 =\frac{n-1+O((\ell t)^{n+1})}{t}.
\]
Since $n>2k\ge4$, Young's inequality absorbs the linear term
in \eqref{inner:tangential-trace} into the radial square.
Using $t/B\le2/t$ and
$|\partial_t w|^2\le2(\partial_t w+t/B)^2+8/t^2$, we obtain
\[
 c\left(|\partial_t w|^2+|\nabla_T w|^2\right)
 \le \Delta_T w+Ct^{-2}.
\]
Integrate over $|y|=t$ with respect to
$\dd S_{\widetilde\beta}=t^{n-1}\mathcal D_\ell\,\dd\theta$.
The integral of $\Delta_T w$ vanishes, so
\begin{equation}\label{inner:sphere-energy}
 \int_{|y|=t}\left(|\partial_t w|^2+|\nabla_T w|^2\right)
 \,\dd S_{\widetilde\beta}\le Ct^{n-3}.
\end{equation}
The metrics $\widetilde\beta$ and $I$ are uniformly equivalent
on $t\le R_\ell$. Comparing their induced metrics on $|y|=t$
and writing $y=t\theta$, we obtain
\[
 |\nabla_T w|^2\ge ct^{-2}|\nabla_\theta w|^2,
 \qquad c\le\mathcal D_\ell\le C.
\]
Thus \eqref{inner:sphere-energy} gives
\[
 t^2\|\partial_t w\|_2^2+\|\nabla_\theta w\|_2^2\le C.
\]
This proves \eqref{sphere:bounds}. Integrating in $t$ gives
\[
 \|w(t,\cdot)\|_2
 \le \|w(1,\cdot)\|_2+\int_1^t\|\partial_s w(s,\cdot)\|_2\,\dd s
 \le C(1+\log t),
\]
where we used local convergence. Since $|\Phi|\le1$ and $|\mathcal X\Phi|\le Ct^{-2}$,
\eqref{sphere:bounds} and \eqref{12141614} give
\begin{align*}
 \left\langle|\Phi\mathcal Xw-w\mathcal X\Phi|\right\rangle
 &\le t\|\partial_t w\|_2
       +Ct^{-2}\|w\|_2\\
 &\le C\big(1+t^{-2}(1+\log t)\big)\le C.
\end{align*} 
By \eqref{12131702} and \eqref{12141614},
$\|q(t,\cdot)\|_2\le C(1+\log t)$ for $1\le t\le R_\ell$.
Thus for $R\ge2$,
\[
 \int_{R<t<R_\ell}|\Phi q|\,\dd v_K
 \le C\int_R^\infty (1+\log t)t^{-n-1}\,\dd t
 \le CR^{-n}(1+\log R).
\]
Together with local convergence this gives \eqref{inner:theta-mass}
and $\int_{t<R_\ell}\Phi q\,\dd v_K\to\int_{\mathbb R^n}\Phi\log B\,\dd v_*$.
By \eqref{12141637} and \eqref{12141713},
\[
 \operatorname{div}_*\mathcal X=-n\Phi,\qquad
 \operatorname{div}_*((\log B)\mathcal X)=1+\Phi-n\Phi\log B .
\]
On $t=R$ the two fluxes are $|\mathbb S^{n-1}|(R/B(R))^n$
times $1$ and $\log B(R)$, respectively, and both tend to zero.
Integrating first the left identity and then the right gives
$\int\Phi\,\dd v_*=0$ and $n\int\Phi\log B\,\dd v_*=\operatorname{Vol}(g_*)$,
as required in \eqref{12141709}.
\end{proof}

Since $\Phi$ is radial, the curvature term
\[
\begin{aligned}
\int_{t<\rho}\Phi(J_K-n)\,\dd v_K
&=\int_0^\rho
  \Phi(t)B(t)^{-n}t^{n-1}
  \int_{\mathbb S^{n-1}}(J_K-n)\mathcal D_\ell\,\dd\theta\,\dd t\\
&=|\mathbb S^{n-1}|
  \int_0^\rho
  \Phi(t)B(t)^{-n}t^{n-1}
  \big\langle(J_K-n)\mathcal D_\ell\big\rangle\,\dd t.
\end{aligned}
\]
in \eqref{inner:signed} depends only on
$\langle(J_K-n)\mathcal D_\ell\rangle$.
The next lemma bounds it by using the Taylor
coefficients of $\log\beta$. For each integer $L\ge1$ with $2L+2\le n$, set
\begin{equation}\label{inner:radial-error}
 e_L(r):=\sum_{d=2}^L\|H_{d,z}\|_2^2r^{2d}+r^{2L+2},
 \qquad r=\ell t.
\end{equation}
The last term comes from the Taylor remainder of order $L+1$.

\begin{lemma}[Scalar curvature and volume errors]\label{lem:scalar-moment}
For each integer $L$ in \eqref{inner:radial-error} and
$0<t\le R_\ell$ we have
\begin{equation}\label{scalar:pointwise}
 |\langle (J_K-n)\mathcal D_\ell\rangle|
       \le C t^{-2}B^2 e_L(\ell t).
\end{equation}
For every $0<\rho\le R_\ell$,
\begin{align}
 \left|\int_{t<\rho}\Phi(J_K-n)\,\dd v_K\right|
   &\le C\left(\sum_{d=2}^m\ell^{2d}\|H_{d,z}\|_2^2+\mathcal R(\ell)\right),
       \label{scalar:moment}\\
 \int_{t<\rho}|w(\Delta_K+2n)\Phi|\,\dd v_K
   &\le C\ell^n(1+|\log\ell|). \label{inner:volume-error}
\end{align}
For $1\le\rho\le R_\ell$, we also have
\begin{equation}\label{scalar:tail}
 \left|\int_{\rho<t<R_\ell}\Phi(J_K-n)\,\dd v_K\right|
 \le C\rho^{-2}\sum_{d=2}^m\ell^{2d}\|H_{d,z}\|_2^2
      +C\mathcal R(\ell).
\end{equation}
The constants are uniform in $j$ and $\rho$.
\end{lemma}

\begin{proof}
For a radial function $\varphi$, the Gauss lemma and
\eqref{inner:polar-laplacian} give
\begin{align}
 |\dd\varphi|_{\widetilde\beta}^2&=(\partial_t \varphi)^2,\\
 \Delta_{\widetilde\beta}\varphi&=\Delta_I \varphi+
 (\partial_t\log\mathcal D_\ell)\partial_t \varphi.
\end{align}
Since $\widetilde\beta \rightarrow I$, let us compare $K=B^{-2}\widetilde\beta$ with $g_*=B^{-2}I$.
For any metric $b$ and smooth function $v$, the conformal
change formulas give
 \begin{align}\label{12152154}
 \Delta_{B^{-2}b}v
 &=B^2\left(
   \Delta_bv-(n-2)\langle \dd\log B,\dd v\rangle_b
   \right),
 \end{align}
and  by taking the trace in
\eqref{inner:conformal} we have
 \begin{align}\label{12152155}
 J_{B^{-2}b}
 &=B^2\left(
   J_b+\Delta_b\log B
   -\frac{n-2}{2}|\dd\log B|_b^2
   \right).
 \end{align}
Since $\log B$ and $\Phi$ are radial, the Gauss lemma gives
\[
 \begin{aligned}
 \langle \dd\log B,\dd\Phi\rangle_{\widetilde\beta}
 &=(\partial_t\log B)(\partial_t\Phi)
 =\langle \dd\log B,\dd\Phi\rangle_I,\\
 |\dd\log B|_{\widetilde\beta}^2
 &=(\partial_t\log B)^2
 =|\dd\log B|_I^2.
 \end{aligned}
\]
Now we choose $b = \widetilde\beta$ or $I$ in \eqref{12152154} and \eqref{12152155}.
So using 
\eqref{inner:dilation-field}, \eqref{inner:polar-laplacian}, $J_I=0$, $J_{g_*}=n$ and
$J_{\widetilde\beta}(y)=\ell^2J_\beta(\ell y)$, we obtain
\begin{align}
 J_K-n
 &=B^2\left(
   J_{\widetilde\beta}
   +(\Delta_{\widetilde\beta}-\Delta_I)\log B
   \right)\notag\\
 &=B^2\left(
   \ell^2J_\beta(\ell y)
   +(\partial_t\log B)\partial_t\log\mathcal D_\ell
   \right),\label{inner:density-errors}\\
   (\Delta_K+2n)\Phi
 &=B^2(\Delta_{\widetilde\beta}-\Delta_I)\Phi \notag\\
 &=B^2(\partial_t\Phi)\partial_t\log\mathcal D_\ell. \label{inner:density-phi}
\end{align}

We now estimate the curvature term in the original coordinates
$x$, with $r=|x|$. Set $S:=\log\beta$.
By \eqref{inner:volume}, 
\begin{align}\label{12160940}
    S(0) = \partial S(0) = 0, \qquad Sx=0,\qquad
 \tr S=\log\det\beta=O_2(r^{n+1}).
\end{align}
Here $\partial S:=(\partial_aS_{ij})$ and
$\partial^2S:=(\partial_a\partial_bS_{ij})$,
where the derivatives are taken in the $x$ coordinates
and the pointwise norms are computed with respect to $I$.
Since $r < r_0$ and $r_0$ is small, we have
\begin{align}
    |S|\le 1.
\end{align}

\begin{samepage}
For any symmetric tensor $S$, a prime at $I$ denotes differentiation
at $s=0$ along the path $\exp(sS)=I+sS+O(s^2)$.
The Ricci variation formula (see \cite[Lemma~2]{FM} or
\cite[(1.25)]{Viaclovsky2016}) gives
\begin{equation}\label{inner:linearized-ricci}
 2\Ric'_I[S]_{ij}
 =\partial_i\partial_aS_{aj}
  +\partial_j\partial_aS_{ai}
  -\Delta_I S_{ij}
  -\partial_i\partial_j\tr S.
\end{equation}
Since $\Ric_I=0$, differentiating $R_g=g^{ij}(\Ric_g)_{ij}$
at $I$ gives
\begin{equation}\label{inner:linearized-scalar}
 R'_I[S]=\tr\Ric'_I[S]
 =\partial_i\partial_jS_{ij}-\Delta_I\tr S.
\end{equation}
Finally, the first variation of \eqref{intro:schouten} at $I$,
where $R_I=0$, gives
\begin{equation}\label{inner:linearized-schouten}
 A'_I[S]=\frac1{n-2}\left(
 \Ric'_I[S]-\frac{R'_I[S]}{2(n-1)}I\right),
 \qquad \tr A'_I[S]=\frac{R'_I[S]}{2(n-1)}.
\end{equation}
\end{samepage}

For $S=\log\beta$, differentiating $Sx=0$ gives
\[
 0=\partial_j(S_{ij}x_i)
  =x_i\partial_jS_{ij}+\tr S.
\]
Set $V_i:=\partial_jS_{ij}-\partial_i\tr S$.
By \eqref{inner:linearized-scalar},
$\operatorname{div}_I V=R'_I[S]$, and
\begin{equation}\label{12152214}
    \begin{aligned}
 V\cdot\theta
 &=\frac1r\left(
   x_i\partial_jS_{ij}-x_i\partial_i\tr S
   \right)\\
 &=-\frac1r(r\partial_r+1)\tr S,
 \end{aligned}
\end{equation}
where $\theta=x/r$ and $x_i\partial_i=r\partial_r$.
The divergence theorem gives
\begin{equation}\label{12152213}
    \begin{aligned}
 \int_{|x|<r}R'_I[S]\,\dd x
 &=\int_{|x|=r}V\cdot\theta\,\dd S_I\\
 &=|\mathbb S^{n-1}|r^{n-1}\langle V\cdot\theta\rangle.
 \end{aligned}
\end{equation}
Differentiating \eqref{12152213} from $r$ and using \eqref{12152214}, we obtain
\[
 \begin{aligned}
 \langle R'_I[S]\rangle
 &=r^{1-n}\partial_r
   \left(r^{n-1}\langle V\cdot\theta\rangle\right)\\
 &=-r^{1-n}\partial_r
   \left[r^{n-2}(r\partial_r+1)\langle\tr S\rangle\right].
 \end{aligned}
\]
Here spherical averaging commutes with $\partial_r$. Thus we deduce that
\begin{equation}\label{inner:radial-cancellation}
 \begin{aligned}
 r^2\langle R'_I[S]\rangle
  &=-(r\partial_r+n-2)(r\partial_r+1)\langle\tr S\rangle.
 \end{aligned}
\end{equation}
Expanding $S$ at the origin gives
\[
 S(x)=\sum_{d=2}^L H_{d,z}(x)+O_2(r^{L+1}).
\]
Recall $H_{d,z}$ is homogeneous of degree $d$.
By the equivalence of norms on the finite-dimensional space,
\[
\sup_{|\theta|=1}
\left(
|H_{d,z}(\theta)|
+|\partial H_{d,z}(\theta)|
+|\partial^2H_{d,z}(\theta)|
\right)
\le C_d\|H_{d,z}\|_2.
\]
Consequently,
\[
 |S|+r|\partial S|+r^2|\partial^2S|
 \le C\left(\sum_{d=2}^L r^d\|H_{d,z}\|_2+r^{L+1}\right).
\]

We next estimate the difference between $R_\beta$ and its
linearization $R'_I[S]$. The coordinate formula for the
scalar curvature gives
\[
 R_\beta
 =\beta^{ij}\beta^{ab}
 \big(\partial_i\partial_a\beta_{jb}
     -\partial_i\partial_j\beta_{ab}\big)
 +O(|\partial\beta|^2).
\]
Since $\beta=\exp S$, we have
\[
 \begin{aligned}
 \beta^{-1}&=I+O(|S|),\\
 \partial\beta&=\partial S+O(|S||\partial S|),\\
 \partial^2\beta&=\partial^2S
 +O\big(|S||\partial^2S|+|\partial S|^2\big).
 \end{aligned}
\]
Substituting these expansions into the above formula yields
\begin{align*}
 R_\beta
 &=\partial_i\partial_jS_{ij}-\Delta_I\tr S
   +O\big(|S||\partial^2S|+|\partial S|^2\big)\\
 &=R'_I[S]+O\big(|S||\partial^2S|+|\partial S|^2\big).
\end{align*}
Consequently, by \eqref{inner:radial-error}
\begin{align*}
 r^2|R_\beta-R'_I[S]|
 &\le Cr^2\big(|S||\partial^2S|+|\partial S|^2\big)\\
 &\le C\big(|S|+r|\partial S|+r^2|\partial^2S|\big)^2\\
 &\le Ce_L(r).
\end{align*}
Combining this estimate with \eqref{inner:radial-cancellation}
and \eqref{12160940}, we obtain
\begin{equation}\label{inner:scalar-average}
 \begin{aligned}
 r^2|\langle R_\beta\rangle|
 &\le r^2|\langle R'_I[S]\rangle|
      +r^2\langle|R_\beta-R'_I[S]|\rangle\\
 &\le C\big(r^{n+1}+e_L(r)\big)
 \le Ce_L(r),
 \end{aligned}
\end{equation}
where we used $2L+2\le n$ and $r\le r_0\le1$.

We now return to the rescaled coordinates $y$, with
$r=\ell t$. By \eqref{12160947},
\[
 \mathcal D_\ell=1+O(r^{n+1}),\qquad
 t|\partial_t\log\mathcal D_\ell|
 =r\left|\partial_r\log\sqrt{\det\beta}\right|
 \le Cr^{n+1}.
\]
Since $R_\beta$ is uniformly bounded,
\[
 \begin{aligned}
 r^2|\langle R_\beta\mathcal D_\ell\rangle|
 &\le r^2|\langle R_\beta\rangle|
      +r^2\langle|R_\beta||\mathcal D_\ell-1|\rangle\\
 &\le Ce_L(r)+Cr^{n+3}
 \le Ce_L(r).
 \end{aligned}
\]
Here $R_\beta$ is evaluated at $x=\ell y$.
Using $J_\beta=R_\beta/(2(n-1))$ and
$t\partial_t\log B=t^2/B\le2$ in
\eqref{inner:density-errors}, we obtain
\begin{align*}
 \frac{t^2}{B^2}
 |\langle(J_K-n)\mathcal D_\ell\rangle|
 &\le r^2|\langle J_\beta\mathcal D_\ell\rangle| +
 |t\partial_t\log B|
 \left\langle t|\partial_t\log\mathcal D_\ell|
                   \mathcal D_\ell\right\rangle\\
 &\le C\big(e_L(r)+r^{n+1}\big)\\
 &\le Ce_L(r).
\end{align*}
This proves \eqref{scalar:pointwise}.

We prove \eqref{scalar:moment} and \eqref{scalar:tail} together.
Since $\Phi$ is radial and $|\Phi|\le1$, \eqref{12161041} and
\eqref{scalar:pointwise} with $L=m$ give
\begin{align*}
 \left|\int_{t<\rho}\Phi(J_K-n)\,\dd v_K\right|
 &\le C\int_0^\rho B^{-n}t^{n-1}
       |\langle(J_K-n)\mathcal D_\ell\rangle|\,\dd t\\
 &\le C\int_0^\rho \left(\frac{t}{B}\right)^{n-2}
       e_m(\ell t)\,\frac{\dd t}{t}.
\end{align*}
For $\rho<t<R_\ell$, the same bounds hold with both radial
integrals taken from $\rho$ to $R_\ell$.
By \eqref{inner:radial-error},
\[
 e_m(\ell t)
 =\sum_{d=2}^m\ell^{2d}\|H_{d,z}\|_2^2t^{2d}
   +\ell^{2m+2}t^{2m+2}.
\]
For each $2\le d\le m$, \eqref{indices} gives
$2d+2-n\le 2-2k\le-2$. Since $B=1+t^2/2$, we have
\begin{align*}
 \int_0^1\left(\frac{t}{B}\right)^{n-2}t^{2d}\,\frac{\dd t}{t}
 &\le \int_0^1 t^{n-2+2d}\,\frac{\dd t}{t}\le C,\\
 \int_\rho^{R_\ell}\left(\frac{t}{B}\right)^{n-2}t^{2d}\,\frac{\dd t}{t}
 &\le C\int_\rho^\infty t^{2d+2-n}\,\frac{\dd t}{t}
 \le C\rho^{-2}
 \qquad (1\le\rho\le R_\ell).
\end{align*}
Taking $\rho=1$ in the second estimate gives a uniform bound
over $1<t<R_\ell$. In both cases we can estimate the Taylor
remainder over $0<t<R_\ell$. Since $R_\ell=r_0/\ell$,
\eqref{peak:error} gives
\begin{align*}
 &\ell^{2m+2}\int_0^{R_\ell}
    \left(\frac{t}{B}\right)^{n-2}
    t^{2m+2}\,\frac{\dd t}{t}\\
 &\qquad\le
 C\ell^{2m+2}\left(
 1+\int_1^{R_\ell}t^{2m+4-n}\,\frac{\dd t}{t}\right)
 \le C\mathcal R(\ell).
\end{align*}
This proves \eqref{scalar:moment} and \eqref{scalar:tail}.

Finally, we estimate the error in \eqref{inner:volume-error}.
Since $B^2\partial_t\Phi=2t$, \eqref{inner:density-phi} gives
\[
 |(\Delta_K+2n)\Phi|
 =2t|\partial_t\log\mathcal D_\ell|
 \le C(\ell t)^{n+1}.
\]
Using the volume form of $K$, $\mathcal D_\ell\le C$
and the Cauchy--Schwarz inequality on $\mathbb S^{n-1}$,
we obtain
\begin{align*}
 &\int_{t<\rho}|w(\Delta_K+2n)\Phi|\,\dd v_K\\
 &\qquad\le C\ell^{n+1}
 \int_0^\rho B^{-n}t^{2n}
       \int_{\mathbb S^{n-1}}|w|\,\dd\theta\,\dd t\\
 &\qquad\le C\ell^{n+1}
 \int_0^\rho\left(\frac{t^2}{B}\right)^n
             \|w(t,\cdot)\|_2\,\dd t\\
 &\qquad\le C\ell^{n+1}
 \int_0^{R_\ell}\|w(t,\cdot)\|_2\,\dd t,
\end{align*}
where we used $t^2/B\le2$ in the last inequality.
By \eqref{12142059}, $w$ is uniformly bounded on $t\le1$.
For $1\le t\le R_\ell$, we use \eqref{12141614} to conclude that
\begin{align*}
 \int_{t<\rho}|w(\Delta_K+2n)\Phi|\,\dd v_K
 &\le C\ell^{n+1}
 \left(1+\int_1^{R_\ell}(1+\log t)\,\dd t\right)\\
 &\le C\ell^{n+1}(1+R_\ell\log R_\ell)\\
 &\le C\ell^n(1+|\log\ell|).
\end{align*}
This proves \eqref{inner:volume-error}.
\end{proof}

\subsection{Proof of Theorem~\ref{thm:upper}}\label{sec:projected-upper}

We argue by contradiction. If \eqref{upper} fails, we will
normalize the rescaled Taylor coefficients $\ell^d H_{d,z}$
to obtain a nonzero polynomial $H$ in the space of
Theorem~\ref{thm:upper} satisfying $\mathfrak Q_k(H)\le0$.
We choose the normalization on the fixed ball $t<2$
to ensure that the limit is nonzero.

\medskip
\noindent\textit{Step 1. Normalization on a fixed ball.}
Apply \eqref{inner:signed} on the ball $t<R_\ell$.
When $t=R_\ell=r_0/\ell$, we have $\partial_{\nu_K}=B\partial_t$.
By \eqref{12161042}, \eqref{12160947} and Cauchy--Schwarz,
\begin{align*}
 &\int_{t=R_\ell}|\Phi\,\partial_{\nu_K}w
                     -w\,\partial_{\nu_K}\Phi|\,\dd S_K\\
 &\qquad\le C\left(\frac{t}{B}\right)^{n-2}
       \big(t\|\partial_t w\|_2+t|\partial_t\Phi|\|w\|_2\big)\\
 &\qquad\le C\left(\frac{t}{B}\right)^{n-2}
       \big(1+t^{-2}(1+\log t)\big)
       \le Ct^{2-n}=O(\ell^{n-2}),
\end{align*}
where we used \eqref{sphere:bounds}, \eqref{12141614} and
$t\partial_t\Phi=O(t^{-2})$.

Set
\begin{equation}\label{inner:local-size}
 \varepsilon^2:=\int_{t<2}E_k\,\dd v_K
      +\sum_{d=2}^m\ell^{2d}\|H_{d,z}\|_2^2 .
\end{equation}
By \eqref{12142059}, $E_k\to0$ uniformly on $t\le2$.
Since the Taylor coefficients are uniformly bounded, we deduce that
$\varepsilon\to0$.

By \eqref{12141709}, the coefficient of $\delta$ in
\eqref{inner:signed} is bounded below by $c>0$ for large $j$.
Thus the boundary estimate and \eqref{inner:volume-error} give
\begin{equation}\label{inner:outer-bound}
 c\delta+Q_+
 \le Q_-+\int_{t<R_\ell}\Phi(J_K-n)\,\dd v_K
       +C\mathcal R(\ell).
\end{equation}
By \eqref{12141637}, we have 
\[
Q_-\le\int_{t<2}E_k\,\dd v_K\le\varepsilon^2.
\]
So \eqref{scalar:moment} and \eqref{inner:local-size} yield
\[
 \delta+Q_+\le C\big(\varepsilon^2+\mathcal R(\ell)\big).
\]
Moreover, $\Phi\ge1/3$ on $t\ge2$. Hence
\begin{equation}\label{inner:total-energy}
 \delta+\int_{t<R_\ell}E_k\,\dd v_K
 \le\delta+\varepsilon^2+3Q_+
 \le C\big(\varepsilon^2+\mathcal R(\ell)\big).
\end{equation}
The same bound holds for $\mathcal P_j$ by \eqref{defect}.

If \eqref{upper} fails, then along a subsequence
$\mathcal P_j/\mathcal R(\ell)\to\infty$. The preceding bound forces
$\varepsilon^2/\mathcal R(\ell)\to\infty$. Thus $\varepsilon>0$
for large $j$, and \eqref{inner:total-energy} gives
\begin{equation}\label{inner:size}
 \mathcal R(\ell)=o(\varepsilon^2),\qquad
 \delta+\int_{t<R_\ell}E_k\,\dd v_K\le C\varepsilon^2 .
\end{equation}

\medskip
\noindent\textit{Step 2. The normalized limit.}
By \eqref{peak:error}, \eqref{inner:local-size} and \eqref{inner:size},
\[
 \ell^{m+1}=o(\varepsilon),\qquad
 \ell^d\|H_{d,z}\|_2\le\varepsilon\quad(2\le d\le m).
\]
After rescaling $x=\ell y$, the Taylor remainder in
\eqref{12131842} is $O(\ell^{m+1})=o(\varepsilon)$
in $C^\infty_{\rm loc}(\mathbb R^n)$.
By finite dimensionality, along a further subsequence,
\begin{equation}\label{inner:metric-limit}
 \frac{\ell^d H_{d,z}}{\varepsilon}\longrightarrow H_d,\qquad
 \frac{\log\widetilde\beta}{\varepsilon}\longrightarrow
 H:=\sum_{d=2}^m H_d\quad\text{in } C^\infty_{\rm loc}.
\end{equation}
By \eqref{12161440}, 
\begin{align}\label{12161635}
    H_d(y)y =  H(y)y=0, \qquad \tr H_d= \tr H= 0
\end{align}

We next estimate $w/\varepsilon$. By \eqref{12131702} and \eqref{inner:Z},
\[
 Z=\frac{\delta}{k}(\log B+\psi(\ell y))- \frac{2k - \delta}{k} w .
\]
On each fixed ball $t<\rho$, we have $Z\to0$ uniformly and $2-\delta/k\ge1$.
Thus
\begin{align}\label{12161455}
   w^2\le C_\rho(Z^2+\delta^2), \qquad \text{and} \qquad Z^2\le C(e^Z-1-Z).
\end{align}
By \eqref{12142059}, \eqref{12161451}, \eqref{inner:size} and \eqref{12161455}
\begin{align}\label{inner:local-L2}
     \int_{t<\rho} (w^2+|\dd w|_*^2)\,\dd v_*
 &\le C_\rho \int_{t<\rho} (e^Z - 1 - Z + \delta^2 +|\dd w|_*^2)\,\dd v_* \notag\\
 &\le C_\rho\left(\int_{t<\rho} E_k\,\dd v_K+\delta^2\right)
 \le C_\rho\varepsilon^2 . 
\end{align}

\smallskip
\noindent\textit{Local estimates for $w/\varepsilon$.}
To improve \eqref{inner:local-L2} to local $C^2$ estimates,
we linearize \eqref{inner:Z} along the path $sw$, $0\le s\le1$.
Put $f_j:=w/\varepsilon$ and
\[
 Z_s:=\frac{\delta}{k}\big(\log B+\psi(\ell y)\big)
       -s\left(2-\frac{\delta}{k}\right)w .
\]
By \eqref{12131702} and \eqref{inner:Z}, we have
\[
 F_k(W_K[-w])=e^{Z_1},\qquad W_K[0]=K^{-1}A_K.
\]
By \eqref{inner:conformal},
\[
 \frac{\dd}{\dd s}W_K[-sw]
 =K^{-1}\left(\nabla_K^2w+2s\,\dd w\otimes \dd w
                   -s|\dd w|_K^2K\right).
\]
By the Newton--Leibniz formula and using $w=\varepsilon f_j$,
we obtain
    \begin{align}
        &\int_0^1 DF_k(W_K[-sw])
 \bigg[K^{-1}\bigg(\nabla_K^2f_j +s\big(\dd w\otimes \dd f_j+\dd f_j\otimes \dd w
                   -\langle \dd w,\dd f_j\rangle_K K\big)
                 \bigg)\bigg]\,\dd s \notag\\
 &\quad+\left(2-\frac{\delta}{k}\right)
       \left(\int_0^1e^{Z_s}\,\dd s\right)f_j
 =\frac{e^{Z_0}-F_k(K^{-1}A_K)}{\varepsilon}.\label{12161615}
    \end{align}
This is a linear equation for $f_j$.
By \eqref{12142059}, on each fixed ball
\[
 K\longrightarrow g_*,\qquad
 w\longrightarrow0,\qquad
 W_K[-sw]\longrightarrow g_*^{-1}A_{g_*}=I
\]
smoothly and uniformly for $0\le s\le1$.
So the equation
is uniformly elliptic with uniformly bounded coefficients
in every $C^a$ norm.

We next estimate the right-hand side of \eqref{12161615}.
By \eqref{inner:metric-limit},
\begin{align}\label{12161645}
    \widetilde\beta=I+\varepsilon H+o(\varepsilon),
 \qquad K=g_*+O(\varepsilon)
 \quad\text{in }C^\infty_{\rm loc}(\mathbb R^n).
\end{align}
Since the Schouten tensor depends smoothly on the metric
and its first two derivatives, we have
\[
 K^{-1}A_K=I+O(\varepsilon),\qquad
 F_k(K^{-1}A_K)=1+O(\varepsilon).
\]
On the other hand, $\delta=O(\varepsilon^2)$ by
\eqref{inner:size}, so
\[
 Z_0=\frac{\delta}{k}\big(\log B+\psi(\ell y)\big)
       =O(\varepsilon^2).
\]
Thus the right-hand side is uniformly bounded in every
$C^a$ norm on fixed balls.
By \eqref{inner:local-L2} and classical interior elliptic
estimates, we obtain, after passing to a subsequence,
\[
 f_j=\frac{w}{\varepsilon}\longrightarrow f
 \qquad\text{in }C^\infty_{\rm loc}(\mathbb R^n)
\]
for some $f \in C^\infty(\mathbb R^n)$.

\smallskip
\noindent\textit{The limiting equation.}
Dividing \eqref{inner:trace} by $\varepsilon$ gives
\begin{align}\label{inner:normalized-trace}
     (\Delta_K+2n)f_j
 =\frac{n\delta}{k\varepsilon}q
    +\frac{E_k}{\varepsilon}
    -\frac{J_K-n}{\varepsilon}.
\end{align}
By \eqref{inner:bubble} and \eqref{12142059},
$\int_{t\le2}|q|\,\dd v_K\le C$. Since $\Phi\ge1/3$ for $t\ge2$
by \eqref{12141637}, \eqref{inner:theta-mass} gives
\[
 \int_{t<R_\ell}|q|\,\dd v_K
 \le C+3\int_{2\le t<R_\ell}|\Phi q|\,\dd v_K\le C.
\]
Thus \eqref{inner:size} gives
\[
 \int_{t<R_\ell}\left\vert\frac{n\delta}{k\varepsilon}q + \frac{E_k}{\varepsilon}\right\vert\,\dd v_K
 \le C\varepsilon\longrightarrow0.
\]

It remains to compute the limit of $(J_K-n)/\varepsilon$.
By \eqref{12161645} and \eqref{inner:linearized-scalar},
\[
 \frac{R_{\widetilde\beta}}{\varepsilon}
 \longrightarrow R'_I[H]
 =\partial_i\partial_jH_{ij},
\]
where we used $\tr H=0$ in \eqref{12161635}.
Moreover, by \eqref{inner:polar-density} and \eqref{inner:metric-limit}
\[
 \frac{\log\mathcal D_\ell}{\varepsilon}
 =\frac12\tr\left(\frac{\log\widetilde\beta}{\varepsilon}\right)
 \longrightarrow\frac12\tr H=0
 \qquad\text{in }C^\infty_{\rm loc}(\mathbb R^n).
\]
Since $\partial_t\log B=t/B$ and
$\mathcal X=t\partial_t$, \eqref{inner:density-errors} gives
\begin{align*}
 \frac{J_K-n}{\varepsilon}
 &=\frac{B^2}{2(n-1)}
       \frac{R_{\widetilde\beta}}{\varepsilon}
    +B\mathcal X\left(
       \frac{\log\mathcal D_\ell}{\varepsilon}\right)\\
 &\longrightarrow\frac{B^2 R'_I[H]}{2(n-1)}.
\end{align*}
Since $K\to g_*$ and $f_j\to f$ in
$C^\infty_{\rm loc}(\mathbb R^n)$, passing to the limit
in \eqref{inner:normalized-trace} in $L^1_{\rm loc}(\mathbb R^n)$
and using \eqref{12161707}, we obtain
\begin{equation}\label{inner:jacobi}
 (\Delta_*+2n)f=-\frac{B^2R'_I[H]}{2(n-1)},
 \qquad f(0)=0,\qquad \dd f(0)=0 .
\end{equation}

\smallskip
\noindent\textit{Finite energy of the limit.}
By \eqref{inner:Z} and \eqref{inner:size},
\begin{align}\label{12170935}
    \frac{Z}{\varepsilon}
 =\frac{\delta}{k\varepsilon}q
       -2f_j
 \longrightarrow-2f
\end{align}
locally uniformly. Taylor expansion at $Z=0$ gives
\[
 \frac{n(e^Z-1-Z)}{\varepsilon^2}
 =\left(\frac n2+O(|Z|)\right)
       \left(\frac{Z}{\varepsilon}\right)^2
 \longrightarrow 2nf^2.
\]
Applying the Maclaurin inequality in \eqref{12161451}, and using \eqref{inner:size}, we get
for each fixed $\rho>0$ and sufficiently large $j$,
\begin{align*}
 &\int_{t<\rho}
 \left(
 \frac{n-2}{2}|\dd f_j|_K^2
 +\frac{n(e^Z-1-Z)}{\varepsilon^2}
 \right)\dd v_K\\
 &\qquad\le\frac1{\varepsilon^2}
       \int_{t<R_\ell}E_k\,\dd v_K
 \le C.
\end{align*}
Letting $j\to\infty$ and using the local smooth convergence,
we obtain
\[
 \int_{t<\rho}
 \left(\frac{n-2}{2}|\dd f|_*^2+2nf^2\right)\dd v_*
 \le C.
\]
Letting $\rho\to\infty$, we conclude that $f$ has finite energy.

The next lemma shows that
$H$ determines $f$ uniquely.

\begin{lemma}\label{inner:polynomial-solution}
Let $H=\sum_{d=2}^m H_d$, where each $H_d$ is a homogeneous
symmetric matrix polynomial of degree $d$ satisfying
\[
 H_d(y)y=0,\qquad \tr H_d=0.
\]
Then \eqref{inner:jacobi} admits a unique finite-energy
solution $f$ depending linearly on $H$.
Moreover, $Bf$ is a polynomial and, for $H\ne0$,
\[
 \deg(Bf)\le\deg H+2.
\]
\end{lemma}
\begin{proof}
We first determine the kernel. Let $u$ satisfy
\begin{gather}
 -\Delta_*u=2nu\quad\text{in }\mathbb R^n,\label{12162023}\\
 \int_{\mathbb R^n}\big(|\dd u|_*^2+u^2\big)\,\dd v_*<\infty.\label{12162024}
\end{gather}
With $B$ and $\Phi$ as in \eqref{12141603} and \eqref{12141637},
the inverse stereographic projection
\[
 y\longmapsto\left(\frac{y_1}{B},\ldots,\frac{y_n}{B},
                    \frac{\Phi}{\sqrt2}\right)
\]
identifies $(\mathbb R^n,g_*)$ with the round sphere of sectional
curvature $2$, except its north pole $N$.
Let $\chi_b$ be a smooth cutoff on the sphere, equal to zero on
$B_b(N)$ and one outside $B_{2b}(N)$, with $0\le\chi_b\le1$ and
$|\dd\chi_b|_*\le C/b$.
For any smooth function $\varphi$ on the sphere, testing
\eqref{12162023} with $\chi_b\varphi$ and integrating by parts gives
\[
 \int_{\mathbb S^n}\chi_b u(\Delta_*+2n)\varphi\,\dd v_*
 =\int_{\mathbb S^n}
 \langle\varphi\,\dd u-u\,\dd\varphi,\dd\chi_b\rangle_*\,\dd v_* .
\]
The right-hand side tends to zero by \eqref{12162024} and
Cauchy--Schwarz, since
$\|\dd\chi_b\|_{L^2(g_*)}\le Cb^{(n-2)/2}$.
Thus \eqref{12162023} holds weakly on the whole sphere, and $u$
is smooth by elliptic regularity.
The first positive eigenvalue of $-\Delta_*$ is $2n$,
and the corresponding eigenfunctions are precisely
the restrictions of linear functions on $\mathbb R^{n+1}$
to the sphere. Thus, by the inverse stereographic
projection above,
\[
 u=a_0\Phi+\sum_{i=1}^n a_i\frac{y_i}{B}.
\]
At the origin, we have
\[
 u(0)=-a_0,\qquad \partial_i u(0)=a_i.
\]
For the difference of two finite-energy solutions of
\eqref{inner:jacobi}, we have $u(0)=0$ and $\dd u(0)=0$.
Hence $u\equiv0$, proving uniqueness.

For existence, take $f=0$ if $H=0$. Otherwise, we seek $f=P/B$
with $P$ a polynomial of degree at most $\deg H+2$.
By \eqref{12152154} with $b=I$,
\begin{equation}
 \Delta_*f=B^2\Delta_I f-(n-2)B\mathcal X(f).
\end{equation}
Since $\Delta_I B=n$ and $\mathcal X(B)=2(B-1)$, the product rule gives
\begin{equation}\label{inner:jacobi-polynomial}
 \mathcal LP:=(\Delta_*+2n)\frac PB
 =B\Delta_I P-n\mathcal X(P)+nP .
\end{equation}
Thus $\mathcal L$ preserves the space of polynomials of degree
at most $\deg H+2$. On this space we use the inner product
\[
 (P,Q):=\int_{\mathbb R^n}PQ\,\frac{\dd v_*}{B}.
\]
The bound $\deg P\le\deg H+2\le m+2$ gives $f=O(t^m)$ and
$|\dd f|_*=B|\dd f|_I=O(t^{m+1})$ at infinity.
Using $\dd v_*=B^{-n}t^{n-1}\,\dd t\,\dd\theta$ and
$2m+2<n$ by \eqref{indices}, we obtain
\[
 \int_{\mathbb R^n}\left(|\dd f|_*^2+Bf^2\right)\dd v_*
 \le C+C\int_1^\infty t^{2m+1-n}\,\dd t<\infty.
\]
Thus $(P,P)<\infty$ and $f$ satisfies \eqref{12162024}.
Since $\dd S_*=(t/B)^{n-1}\dd\theta$, the boundary terms on $|y|=t$
are $O(t^m t^{m+1} t^{1-n})=o(1)$.

Integrating by parts twice and letting the radius tend to infinity gives
\begin{align*}
 (\mathcal LP,Q)
 &=\int_{\mathbb R^n}\left((\Delta_*+2n)\frac PB\right)\frac QB\,\dd v_*\\
 &=\int_{\mathbb R^n}\frac PB\left((\Delta_*+2n)\frac QB\right)\,\dd v_*
 =(P,\mathcal LQ).
\end{align*}

Since $B\Phi=B-2$, our description of the kernel gives
\begin{equation}\label{inner:polynomial-kernel}
 \ker\mathcal L=\operatorname{span}\{B-2,y_1,\ldots,y_n\}.
\end{equation}
Since $\tr H=0$, \eqref{inner:linearized-scalar} gives
$B^2R'_I[H]=B^2\partial_i\partial_jH_{ij}$, a polynomial of
degree at most $\deg H+2$. By self-adjointness it suffices to
check orthogonality to the kernel in \eqref{inner:polynomial-kernel}.
Differentiating $y_iH_{ij}=0$ gives
\[
 0=\partial_j(y_iH_{ij})
   =\tr H+y_i\partial_jH_{ij}.
\]
Thus for $Q\in\ker\mathcal L$, two integrations by parts give
\begin{align*}
 (B^2R'_I[H],Q)
 &=\int_{\mathbb R^n}(\partial_i\partial_jH_{ij})B^{1-n}Q\,\dd y\\
 &=\int_{\mathbb R^n}H_{ij}\partial_i\partial_j(B^{1-n}Q)\,\dd y\\
 &=\int_{\mathbb R^n}B^{1-n}H_{ij}\partial_i\partial_jQ\,\dd y=0.
\end{align*}
Both boundary terms vanish because
$Hy=0$ and $y_i\partial_jH_{ij}=-\tr H=0$.
Since $DB=y$ and $D^2B=I$, every term in which a derivative
falls on $B^{1-n}$ vanishes upon contraction with $H$.
Finally, since $D^2(B-2)=I$ and $D^2y_i=0$,
\eqref{inner:polynomial-kernel} and $\tr H=0$ give
\[
 H_{ij}\partial_i\partial_jQ=0.
\]

By the Fredholm alternative, there exists a polynomial
solution $P$, unique modulo $\ker\mathcal L$.
In view of \eqref{inner:polynomial-kernel}, we may choose
$P$ so that $P(0)=0$ and $\dd P(0)=0$.
Thus $f=P/B$ solves \eqref{inner:jacobi} and has finite
energy. A linear combination of two such solutions solves \eqref{inner:jacobi}
for the same linear combination of the data. By uniqueness, $f$
depends linearly on $H$.
\end{proof}

\medskip
\noindent\textit{First variation of the Schouten tensor.}
To compute the limit of $E_k/\varepsilon^2$ in \eqref{inner:local-size},
we need the first variation of the trace-free part of $W_K[-w]$.
We first carry out the calculation for any $H$ and its corresponding
solution $f$ in Lemma~\ref{inner:polynomial-solution}. Set
\begin{equation}\label{inner:metric-path}
 K_s:=B^{-2}\exp(sH),\qquad g_s:=e^{-2sf}K_s .
\end{equation}
Since $g_0=g_*$ and $g_*^{-1}A_{g_*}=I$, we have
\begin{equation}\label{inner:corrected-variation}
 g_s^{-1}A_{g_s}=I+sT+O(s^2),\qquad
 T:=\left.\partial_s(g_s^{-1}A_{g_s})\right|_{s=0}.
\end{equation}
All expansions below hold on fixed balls. Our aim is to get $T$.

Write $b:=\exp(sH)$ and $B_s:=Be^{sf}$, so that $g_s=B_s^{-2}b$.
By \eqref{inner:conformal} and \eqref{inner:raise},
\begin{align}\label{12170207}
     g_s^{-1}A_{g_s}
 =B_s^2 b^{-1}A_b+B_s b^{-1}\nabla_b^2 B_s-\tfrac12|\dd B_s|_b^2 I.
\end{align}
Since $Hy=0$, we have 
\begin{align}\label{12170137}
    by=y,
\end{align}
and hence $b^{-1}y=y$.
As $\dd B=y_i\,\dd y^i$, it follows that
\[
 |\dd B|_b^2=b^{ij}y_i y_j=|y|^2=t^2.
\]
Differentiating \eqref{12170137} gives
$y_a\partial_i b_{ja}=\delta_{ij}-b_{ij}$. Since $\mathcal X=y_a\partial_a$, we obtain
\begin{align}
 (\nabla_b^2 B)_{ij}
 &=\partial_i\partial_jB-\Gamma_{ij}^a(b)\partial_aB \notag\\
 &=\delta_{ij}-\Gamma^a_{ij}(b)y_a\notag\\
 &=\delta_{ij}-\frac12 y_a
   (\partial_i b_{ja}+\partial_j b_{ia}-\partial_a b_{ij})
   \notag\\
 &=b_{ij}+\frac12\mathcal X(b_{ij}).
 \label{inner:radial-hessian}
\end{align}
Consequently,
\[
 b^{-1}\nabla_b^2B=I+\frac12b^{-1}\mathcal X(b).
\]
Since $b|_{s=0}=I$ and $\partial_s b|_{s=0}=H$, we have
\begin{align}\label{12170151}
     \left.\partial_s(b^{-1}\nabla_b^2B)\right|_{s=0}
 =\frac12\mathcal X(H).
\end{align}
In particular, 
\begin{align}\label{12170150}
    b^{-1}\nabla_b^2B=I+\frac s2\mathcal X(H)+O(s^2).
\end{align}
Using $A_I=0$ and $B_s=B+sBf+O(s^2)$, we obtain
\begin{align*}
 B_s^2 b^{-1}A_b
 &=sB^2 A'_I[H]+O(s^2),\\
 B_s b^{-1}\nabla_b^2 B_s
 &=B_s\left(b^{-1}\nabla_b^2B+sD^2(Bf)\right)+O(s^2)\\
 &=BI+s\left(BfI+\frac B2\mathcal X(H)+BD^2(Bf)\right)+O(s^2),\\
 |\dd B_s|_b^2
 &=|\dd B|_b^2+2s\langle \dd B,\dd(Bf)\rangle_b+O(s^2)\\
 &=t^2+2s\mathcal X(Bf)+O(s^2).
\end{align*}
Collecting the coefficients of $s$ gives
\begin{equation}\label{inner:full-variation}
 T=B^2 A'_I[H]+\frac B2\mathcal X(H)+B D^2(Bf)
       +\big(Bf-\mathcal X(Bf)\big)I .
\end{equation}

Taking the trace in \eqref{inner:full-variation} and using
\eqref{inner:linearized-schouten} and $\tr H=0$, we obtain
\begin{equation}\label{inner:corrected-trace}
 \begin{aligned}
 \left.\partial_s J_{g_s}\right|_{s=0}
 =\tr T
 &=\frac{B^2R'_I[H]}{2(n-1)}
   +B\Delta_I(Bf)-n\mathcal X(Bf)+nBf\\
 &=\frac{B^2R'_I[H]}{2(n-1)}+(\Delta_*+2n)f=0,
 \end{aligned}
\end{equation}
where the last line follows from \eqref{inner:jacobi-polynomial}
and \eqref{inner:jacobi}.
Write $S^\circ:=S-(\tr S)I/n$. Since $T=T^\circ$,
taking the trace-free part of \eqref{inner:full-variation}
and using \eqref{inner:linearized-schouten} gives
\begin{equation}\label{inner:schouten-polynomial}
 \frac{T}{B}=
 \left(\frac{B}{n-2}\Ric'_I[H]+\frac12\mathcal X(H)+
                            D^2(Bf)\right)^{\circ}.
\end{equation}
By Lemma~\ref{inner:polynomial-solution}, $f$ depends linearly
on $H$ and $Bf$ is a polynomial of degree at most $\deg H+2$
for $H\ne0$. Since $\Ric'_I[H]$ involves only second derivatives
of $H$ and $\mathcal X=y_a\partial_a$, each term on the
right-hand side of \eqref{inner:schouten-polynomial} is a
polynomial of degree at most $\deg H$. 
Thus
\begin{equation}\label{inner:degree-T}
 \deg(T/B)\le\deg H.
\end{equation}
Moreover, all three terms depend linearly on $H$, and hence
so does $T$.

\medskip
\noindent\textit{Limit of the normalized energy $\frac{E_k}{\varepsilon^2}$.}
We now return to the sequence in \eqref{inner:metric-limit}.
On each fixed ball, $\log\widetilde\beta=\varepsilon H+o(\varepsilon)$
and $w=\varepsilon f+o(\varepsilon)$ in $C^2$. Hence
\eqref{12141123} and \eqref{inner:metric-path} give
\[
 e^{-2w}K=B^{-2}e^{-2w}\widetilde\beta
 =g_\varepsilon+o(\varepsilon)\quad\text{in }C^2.
\]
The Schouten tensor depends smoothly on the metric and its first
two derivatives. Thus, by \eqref{inner:raise} and
\eqref{inner:corrected-variation},
\[
 e^{2w}W_K[-w]=g_\varepsilon^{-1}A_{g_\varepsilon}+o(\varepsilon)
 =I+\varepsilon T+o(\varepsilon).
\]
Multiplying by $e^{-2w}=1-2\varepsilon f+o(\varepsilon)$ and using
\eqref{inner:corrected-trace}, we find
\begin{align}\label{12170823}
     W_K[-w]=I+\varepsilon(T-2fI)+o(\varepsilon),\qquad
 \frac{(W_K[-w])^\circ}{\varepsilon}\longrightarrow T.
\end{align}

To evaluate $\tr W_K[-w]-nF_k(W_K[-w])$ in \eqref{12161451},
we use the following expansion at $I$.
For a symmetric matrix $S$, write
\[
 I+S=aI+S^{\circ},\qquad
 a:=1+\frac{\tr S}{n}.
\]
Since $\tr S^{\circ}=0$ and
$\sigma_2(S^{\circ})=-|S^{\circ}|^2/2$, expanding
$\sigma_k$ at $aI$ gives
\begin{align*}
 \sigma_k(I+S)
 &=\binom nk a^k
   +\binom{n-2}{k-2}a^{k-2}\sigma_2(S^{\circ})
   +O(|S|^3)\\
 &=\binom nk a^k
   -\frac12\binom{n-2}{k-2}a^{k-2}|S^{\circ}|^2
   +O(|S|^3).
\end{align*}
By \eqref{intro:Fk} and $a=1+O(|S|)$, we obtain
\begin{align*}
 F_k(I+S)
 &=a\left(1-\frac{k(k-1)}{2n(n-1)a^2}|S^{\circ}|^2
           +O(|S|^3)\right)^{1/k}\\
 &=a-\frac{k-1}{2n(n-1)}|S^{\circ}|^2+O(|S|^3).
\end{align*}
Since $\tr(I+S)=na$, it follows that
\begin{equation}\label{inner:maclaurin-defect}
 \tr(I+S)-nF_k(I+S)
 =\frac{k-1}{2(n-1)}|S^{\circ}|^2+O(|S|^3).
\end{equation}
Since $W_K[-w]$ is self-adjoint with respect to $K$, we can apply
\eqref{inner:maclaurin-defect} to $S=W_K[-w]-I$ in a $K$-orthonormal
frame.  As $K\to g_*$ and using \eqref{12170823}, the equation \eqref{inner:maclaurin-defect} gives
\begin{align*}
 \frac{\tr W_K[-w]-nF_k(W_K[-w])}{\varepsilon^2}
 &=\frac{k-1}{2(n-1)}
   \left|\frac{(W_K[-w])^\circ}{\varepsilon}\right|_K^2
   +O(\varepsilon)\\
 &\longrightarrow\frac{k-1}{2(n-1)}|T|_*^2.
\end{align*}
For the remaining terms of $\frac{E_k}{\varepsilon^2}$ in \eqref{12161451}, $w/\varepsilon\to f$ in $C^2_{\rm loc}$
and $Z/\varepsilon\to-2f$ locally uniformly in \eqref{12170935} give
\[
 \frac{|\dd w|_K^2}{\varepsilon^2}\longrightarrow |\dd f|_*^2,\qquad
 \frac{n(e^Z-1-Z)}{\varepsilon^2}
 =\left(\frac n2+O(|Z|)\right)\left(\frac Z\varepsilon\right)^2
 \longrightarrow 2nf^2.
\]
It follows from \eqref{12161451} that
\begin{equation}\label{inner:normalized-error}
 \frac{E_k}{\varepsilon^2}\longrightarrow E_\infty:=
 \frac{k-1}{2(n-1)}|T|_*^2+\frac{n-2}{2}|\dd f|_*^2+2nf^2
\end{equation}
locally uniformly.

\medskip
\noindent\textit{Nonvanishing of the limit.}
Dividing \eqref{inner:local-size} by $\varepsilon^2$ gives
\[
 1=\int_{t<2}\frac{E_k}{\varepsilon^2}\,\dd v_K
   +\sum_{d=2}^m\left\|\frac{\ell^d H_{d,z}}{\varepsilon}\right\|_2^2 .
\]
On $t\le2$, $K\to g_*$ uniformly, so \eqref{inner:metric-limit}
and \eqref{inner:normalized-error} give
\begin{equation}\label{inner:nonzero-limit}
 1=\int_{t<2}E_\infty\,\dd v_*+\sum_{d=2}^m\|H_d\|_2^2 .
\end{equation}
If $H=0$, all its homogeneous terms vanish and
Lemma~\ref{inner:polynomial-solution} gives $f=0$.
Then \eqref{inner:full-variation} gives $T=0$, so $E_\infty=0$,
contradicting \eqref{inner:nonzero-limit}. Thus $H\ne0$ and $m\ge2$.

We also need a global bound on $T$. For each fixed $\rho>0$,
\eqref{inner:normalized-error} and \eqref{inner:size} give
\[
 \frac{k-1}{2(n-1)}\int_{t<\rho}|T|_*^2\,\dd v_*
 \le\int_{t<\rho}E_\infty\,\dd v_*
 =\lim_{j\to\infty}\int_{t<\rho}\frac{E_k}{\varepsilon^2}\,\dd v_K
 \le C .
\]
Since $C$ is independent of $\rho$ and $k\ge2$, letting
$\rho\to\infty$ gives $T\in L^2(g_*)$.

\medskip
\noindent\textit{Step 3. The degree restriction.}
To apply the positivity assumption to $H$, it remains to
show that $2d+4<n$ for every nonzero term $H_d$ in
\eqref{inner:metric-limit}.
Since $2\le d\le m$, \eqref{indices} gives
\[
 2d+4\le 2m+4\le n-2k+4\le n .
\]
Thus we only need to exclude equality, which can occur
only when $k=2$ and $d=m=(n-4)/2$.

Suppose that $H_d\ne0$ and $2d+4=n$.
Then $d=m$. So Lemma~\ref{inner:polynomial-solution}
and \eqref{inner:degree-T} give
\[
 \deg(Bf)\le d+2,\qquad \deg T\le d+2.
\]
We claim that the homogeneous term of degree $d+2$ in $T$
vanishes. Otherwise, denoting this term by $T_{d+2}$, we have
\[
 t^{-(d+2)}T(t\theta)\longrightarrow T_{d+2}(\theta)
 \qquad\text{uniformly on } \theta \in \mathbb S^{n-1}.
\]
Since $T$ is a $(1,1)$-tensor and $g_*=B^{-2}I$,
we have $|T|_*=|T|_I$. Hence
\[
 \lim_{t\to\infty}
 t^{-2d-4}\langle |T|_*^2\rangle
 =\|T_{d+2}\|_2^2>0.
\]
Using $2d+4=n$ and $B=1+t^2/2$, we obtain, for large $R$,
\begin{align*}
 \int_{t>R}|T|_*^2\,\dd v_*
 &=|\mathbb S^{n-1}|
   \int_R^\infty\langle|T|_*^2\rangle
   B^{-n}t^{n-1}\,\dd t\\
 &\ge c\int_R^\infty t^{2d+4-n}\,\frac{\dd t}{t}\\
 &=c\int_R^\infty\frac{\dd t}{t}=\infty,
\end{align*}
contradicting $T\in L^2(g_*)$ established in Step~2. 

We next show that $T_{d+2}=0$ forces $H_d=0$.
We state the algebraic argument as a lemma for later use in
Section~\ref{sec:cylinder}.

\begin{lemma}\label{lem:homogeneous-vanishing}
Let $2\le d<n-2$. Let $H_d$ be a homogeneous symmetric matrix
polynomial of degree $d$ with $H_d y=0$ and $\tr H_d=0$,
and let $P$ be a homogeneous polynomial of degree $d+2$.
Thus
\begin{equation}\label{12171312}
 \mathcal X(H_d)=dH_d,\qquad \mathcal X(P)=(d+2)P.
\end{equation}
If
\begin{equation}\label{peak:top-injective}
 \frac{t^4}{4}A'_I[H_d]+\frac{d}{4}t^2H_d
       +\frac{t^2}{2}D^2P-(d+1)P I=0,
\end{equation}
then $H_d=0$ and $P=0$.
\end{lemma}

\begin{proof}
For a symmetric tensor $S$ satisfying $Sy=0$ and $\tr S=0$,
we have $y_i\partial_aS_{ai}=0$ as in the proof of
\eqref{12152214}. Differentiating this identity and applying
$\Delta_I$ to $y_iS_{ij}=0$ give
\[
 y_i\partial_j\partial_aS_{ai}=-\partial_aS_{aj},
 \qquad
 y_i\Delta_I S_{ij}=-2\partial_iS_{ij}.
\]
Thus \eqref{inner:linearized-ricci} gives
\begin{align}
 2y_i\Ric'_I[S]_{ij}
 &=(\mathcal X+1)\partial_aS_{aj}
 =\partial_a\big(\mathcal X(S_{aj})\big).
 \label{inner:ricci-mixed}
\end{align}
Since $\mathcal X(S)y=0$ and $\tr\mathcal X(S)=0$,
a second contraction gives
\begin{equation}\label{inner:ricci-radial}
 2y_i y_j\Ric'_I[S]_{ij}
 =y_j\partial_a\big(\mathcal X(S_{aj})\big)=0.
\end{equation}

By \eqref{inner:linearized-schouten} and
\eqref{inner:ricci-radial},
\[
 y_i y_j A'_I[H_d]_{ij}
 =-\frac{t^2R'_I[H_d]}{2(n-1)(n-2)}.
\]
Since $H_d y=0$ and
$y_i y_j\partial_i\partial_jP=(d+2)(d+1)P$,
contracting \eqref{peak:top-injective} with $y_i y_j$ gives
\begin{align*}
 0
 &=-\frac{t^6R'_I[H_d]}{8(n-1)(n-2)}
   +\frac{d(d+1)}2t^2P.
\end{align*}
Hence
\[
 P=\frac{t^4R'_I[H_d]}{4(n-1)(n-2)d(d+1)}.
\]
Taking the trace in \eqref{peak:top-injective} and using
\eqref{inner:linearized-schouten} and $\tr H_d=0$, we obtain
\begin{align*}
 t^2\Delta_I P
 &=2n(d+1)P-\frac{t^4R'_I[H_d]}{4(n-1)}\\
 &=(d+1)\big(2n-(n-2)d\big)P.
\end{align*}
In polar coordinates, $\mathcal X=t\partial_t$ and
\begin{equation}\label{inner:homogeneous-laplace}
 t^2\Delta_I=\mathcal X^2+(n-2)\mathcal X+\Delta_\theta.
\end{equation}
Consequently, on $t=1$,
\[
 -\Delta_\theta P
 =\big((d+2)(d+n)-(d+1)(2n-(n-2)d)\big)P
 =(n-1)d^2P.
\]
On the same sphere $P$ is a multiple of $R'_I[H_d]$, a polynomial
of degree at most $d-2$. Its restriction is therefore a sum of
spherical harmonics of degrees at most $d-2$. Their eigenvalues
are at most $(d-2)(d+n-4)<(n-1)d^2$, so $P$ vanishes on the
sphere. By homogeneity, $P=0$ and hence $R'_I[H_d]=0$ everywhere.

Equation \eqref{peak:top-injective} now reduces to
$t^2\Ric'_I[H_d]+d(n-2)H_d=0$.
Contracting with $y$ and using $H_d y=0$,
\eqref{inner:ricci-mixed} and \eqref{12171312}, we obtain
\[
 0=2y_i\Ric'_I[H_d]_{ij}
 =d\,\partial_i(H_d)_{ij}.
\]
Since $\partial_i(H_d)_{ij}=0$ and $\tr H_d=0$,
\eqref{inner:linearized-ricci} gives
\[
 2\Ric'_I[H_d]=-\Delta_I H_d.
\]
Thus \eqref{inner:homogeneous-laplace} gives,
componentwise on $t=1$,
\[
 -\Delta_\theta H_d=-d(n-2-d)H_d .
\]
Since $d<n-2$ and $-\Delta_\theta$ is nonnegative,
we obtain $H_d=0$.
\end{proof}

Returning to Step~3, let $P$ be the term of degree $d+2$ in $Bf$.
By \eqref{12171312}, the terms of degree $d+2$ in
\eqref{inner:full-variation} give precisely the left-hand side of
\eqref{peak:top-injective}. Since $T_{d+2}=0$ and $d=(n-4)/2<n-2$,
Lemma~\ref{lem:homogeneous-vanishing} gives $H_d=0$, a contradiction.
Thus $2d+4<n$ whenever $H_d\ne0$.

\begin{proof}[Step 4. Contradiction with positive definiteness]
Fix $\rho\ge2$ and take $j$ large enough that $\rho<R_\ell$.
By \eqref{inner:defect-pieces} and \eqref{inner:outer-bound},
\begin{align*}
 &\int_{t<\rho}\Phi\big(E_k-(J_K-n)\big)\,\dd v_K
 +\int_{\rho<t<R_\ell}\Phi E_k\,\dd v_K\\
 &\qquad\le
 \int_{\rho<t<R_\ell}\Phi(J_K-n)\,\dd v_K
 +C\mathcal R(\ell).
\end{align*}
The second integral on the left is nonnegative since
$\Phi\ge0$ for $t\ge\rho$ by \eqref{inner:dilation-field}.
Thus \eqref{scalar:tail} and \eqref{inner:local-size} give
\begin{equation}\label{inner:fixed-ball-defect}
 \int_{t<\rho}\Phi\big(E_k-(J_K-n)\big)\,\dd v_K
 \le C\varepsilon^2\rho^{-2}+C\mathcal R(\ell).
\end{equation}

Let $R_2$ be the coefficient of $s^2$ in the Taylor expansion of
$R_{\exp(sH)}$ at $s=0$. On $t\le\rho$, Taylor expansion and
\eqref{inner:metric-limit} give
\[
 R_{\widetilde\beta}
 =R'_I[\log\widetilde\beta]+\varepsilon^2R_2+o(\varepsilon^2).
\]
By \eqref{12160947},
$\tr\log\widetilde\beta=2\log\mathcal D_\ell
=O_2(\ell^{n+1}t^{n+1})$. Since $(\log\widetilde\beta)y=0$,
\eqref{inner:radial-cancellation} gives
\[
 \langle R'_I[\log\widetilde\beta]\rangle
 =O(\ell^{n+1}t^{n-1})
\]
uniformly up to $t=0$. Since $\ell^{n+1}=o(\varepsilon^2)$
by \eqref{peak:error} and \eqref{inner:size},
\eqref{inner:density-errors} yields uniformly on $t\le\rho$
\[
 \frac{\langle(J_K-n)\mathcal D_\ell\rangle}{\varepsilon^2}
 \longrightarrow \frac{B^2}{2(n-1)}\langle R_2\rangle .
\]

Since $\Phi$ is radial, only this average enters the curvature
integral. Dividing \eqref{inner:fixed-ball-defect} by $\varepsilon^2$
and letting $j\to\infty$, we obtain from \eqref{12161041},
\eqref{inner:size} and \eqref{inner:normalized-error}
\[
 \int_{t<\rho}\Phi\left(E_\infty-\frac{B^2R_2}{2(n-1)}\right)
 \,\dd v_*\le C\rho^{-2}.
\]
By Step~2, $E_\infty\in L^1(g_*)$. Each quadratic term in $R_2$
contains two derivatives in total, so
$\deg(B^2R_2)\le2\deg H+2<n$ by Step~3.
Thus we may let $\rho\to\infty$ to obtain
$\mathfrak Q_k(H)\le0$, where
\begin{equation}\label{inner:form}
 \mathfrak Q_k(H):=\int_{\mathbb R^n}\Phi
 \left\{\frac{k-1}{2(n-1)}|T|_*^2
       +\frac{n-2}{2}|\dd f|_*^2+2nf^2
       -\frac{B^2R_2}{2(n-1)}\right\}\,\dd v_* .
\end{equation}
By Steps~2 and~3, $H$ is a nonzero element of the space in
Theorem~\ref{thm:upper}, contradicting positive definiteness.
This proves \eqref{upper}.

\end{proof}

\section{An upper bound for the spherical mean}\label{sec:cylinder}

We prove Theorem~\ref{two} by contradiction. Suppose that, along
a subsequence,
\begin{equation}\label{small}
 \mathcal P_j=o(\ell_j^{n-2k}).
\end{equation}
In the coordinates $x$ of \eqref{inner:volume}, let $r=|x|$.
For $0<r\le r_0$, set
\begin{equation}\label{flux:normalized-factor}
 v_j(x):=u_j(x)+\psi_j(x)-u_j(z_j)+\log\frac{r^2}{2\ell_j^2}.
\end{equation}
The logarithmic term in \eqref{flux:normalized-factor} is motivated by the
bubble in \eqref{inner:bubble}. Indeed, as $r/\ell_j\to\infty$,
\[
 -\log B(x/\ell_j)
 =-\log\left(1+\frac{r^2}{2\ell_j^2}\right)
 =-\log\frac{r^2}{2\ell_j^2}
   +O\left(\frac{\ell_j^2}{r^2}\right).
\]
Thus adding $\log(r^2/(2\ell_j^2))$ in \eqref{flux:normalized-factor} cancels the leading term
of the bubble. Our aim is to prove
\begin{equation}\label{mean-bound}
 \limsup_{r\downarrow0}r^{2-n}
 \limsup_{j\to\infty}\langle v_j\rangle(r)\le0 .
\end{equation}
In Section~\ref{sec:green} we obtain a strictly positive lower
bound from the mass of the Green metric.

Chang, Han and Yang~\cite{lit34-chy} classified radial
solutions of the $\sigma_k$-Yamabe equation on Euclidean
annuli. In their study of isolated singularities,
Han, Li and Teixeira~\cite[Section~3]{lit34-hlt}
derived an approximate radial ODE for the spherical mean
of the conformal factor.
We also study the spherical mean, but derive a differential
inequality directly from admissibility, allowing for a
nonflat background and a subcritical exponent.

\subsection{The initial estimate}

Since the spherical average in \eqref{12132011} is taken with
respect to the fixed measure $\dd\theta$ on $\mathbb S^{n-1}$,
we have
\[
 \mathcal X\langle v_j\rangle(r)
 =\langle\mathcal Xv_j\rangle(r).
\]
Under the rescaling $x=\ell_j y$, we have
$\mathcal X=r\partial_r=t\partial_t$.
By \eqref{12131702} and \eqref{flux:normalized-factor},
\begin{align}
 v_j(\ell_j y)&=-\log\left(1+ \frac{2}{t^2} \right)-w_j(y),\label{flux:bubble-value}\\
 (\mathcal Xv_j)(\ell_j y)&=\frac4{t^2+2}-\mathcal Xw_j(y).
 \label{flux:slope-w}
\end{align}
From now on, we define
\begin{align}
    \eta:=(n-2k)/k>0.
\end{align}
\begin{lemma}\label{lem:truncated-flux}
There are radii $r_j\to0$ with
$r_j/\ell_j\to\infty$ such that
\begin{equation}\label{flux:start}
 \langle v_j\rangle(r_j)\to0,\qquad
 r_j^{-\eta}\mathcal X\langle v_j\rangle(r_j)\to0.
\end{equation}
\end{lemma}

\begin{proof}
We use the boundary integral in \eqref{inner:signed}
to estimate the radial derivative of the spherical mean of $v$.
As in \eqref{defect}, we omit the index $j$ except in
$\mathcal P_j$.

For $3\le t\le R_\ell$, apply \eqref{inner:signed} on the ball
$|y|<t$. By \eqref{inner:theta-mass} and \eqref{inner:defect-pieces},
\[
 \frac{n\delta}{k}
 \left|\int_{|y|<t}\Phi q\,\dd v_K\right|
 \le C\delta,\qquad
 \left|\int_{|y|<t}\Phi E_k\,\dd v_K\right|
 \le Q_++Q_-.
\]
Using \eqref{scalar:moment} and \eqref{inner:volume-error}
for the remaining two volume integrals, we obtain from
\eqref{inner:signed} and \eqref{defect}
\begin{equation}\label{flux:boundary}
 \left|\int_{|y|=t}
 (\Phi\,\partial_{\nu_K}w-w\,\partial_{\nu_K}\Phi)
 \,\dd S_K\right|
 \le C\big(\mathcal P_j+\mathcal R(\ell)\big).
\end{equation}
Since $\partial_{\nu_K}=(B/t)\mathcal X$,
\eqref{12161042} and \eqref{flux:boundary} give
\[
 \left(\frac{t}{B}\right)^{n-2}
 \left|\left\langle\mathcal D_\ell
 (\Phi\mathcal Xw-w\mathcal X\Phi)\right\rangle\right|
 \le C\big(\mathcal P_j+\mathcal R(\ell)\big).
\]

To recover the spherical mean of $w$, we remove the weight
$\mathcal D_\ell$. By \eqref{12160947} and
\eqref{sphere:dilation-bound},
\begin{align*}
 &\left(\frac{t}{B}\right)^{n-2}
 \left|\left\langle(\mathcal D_\ell-1)
 (\Phi\mathcal Xw-w\mathcal X\Phi)\right\rangle\right|\\
 &\qquad\le Ct^{2-n}(\ell t)^{n+1}
 =C\ell^{n-2}(\ell t)^3
 \le C\mathcal R(\ell),
\end{align*}
where we used $\ell t\le r_0$ and \eqref{peak:error}.
Since $\Phi$ is radial, we have
\begin{align*}
 \langle\Phi\mathcal Xw-w\mathcal X\Phi\rangle
 &=\Phi^2\mathcal X\left(\frac{\langle w\rangle}{\Phi}\right).
\end{align*}
As $\Phi\ge\Phi(3)>0$ and $B/t\le Ct$ for $t\ge3$,
we conclude that
\begin{equation}\label{flux:truncated}
 \left|\mathcal X\left(\frac{\langle w\rangle}{\Phi}\right)\right|
 \le C\big(\mathcal P_j+\mathcal R(\ell)\big)t^{n-2}.
\end{equation}

Integrating \eqref{flux:truncated} from $3$ to $t$ gives
\begin{align*}
 \left|\frac{\langle w\rangle(t)}{\Phi(t)}
       -\frac{\langle w\rangle(3)}{\Phi(3)}\right|
 &\le C\big(\mathcal P_j+\mathcal R(\ell)\big)
       \int_3^t s^{n-2}\,\frac{\dd s}{s}\\
 &\le C\big(\mathcal P_j+\mathcal R(\ell)\big)t^{n-2}.
\end{align*}
Since $\Phi(3)\le\Phi(t)\le1$, we obtain
\begin{equation}\label{flux:mean-w}
 |\langle w\rangle(t)|
 \le C|\langle w\rangle(3)|
    +C\big(\mathcal P_j+\mathcal R(\ell)\big)t^{n-2}.
\end{equation}
Using \eqref{flux:truncated}, \eqref{flux:mean-w} and
$\mathcal X\Phi=O(t^{-2})$, we have
\begin{align*}
 |\mathcal X\langle w\rangle(t)|
 &\le \Phi\left|\mathcal X
       \left(\frac{\langle w\rangle}{\Phi}\right)\right|
       +\frac{|\langle w\rangle|}{\Phi}|\mathcal X\Phi|\\
 &\le C\big(\mathcal P_j+\mathcal R(\ell)\big)t^{n-2}
       +Ct^{-2}|\langle w\rangle(t)|\\
 &\le C\left(t^{-2}
       +\big(\mathcal P_j+\mathcal R(\ell)\big)t^{n-2}\right),
\end{align*}
where $|\langle w\rangle(3)|\le C$ by \eqref{12141614}.
Taking the spherical mean in \eqref{flux:slope-w} therefore gives
\begin{align}
 |\mathcal X\langle v\rangle(\ell t)|
 &\le \frac{4}{t^2+2}+|\mathcal X\langle w\rangle(t)|\notag\\
 &\le C\left(t^{-2}
       +\big(\mathcal P_j+\mathcal R(\ell)\big)t^{n-2}\right).
 \label{flux:mean-slope}
\end{align}

We now recover the index $j$ and choose $T_j$ so that
the two terms in \eqref{flux:mean-slope} are equal.
Thus
\[
 T_j:=\big(\mathcal P_j+\mathcal R(\ell_j)\big)^{-1/n},
 \qquad r_j:=\ell_j T_j.
\]
By \eqref{small} and \eqref{peak:error}, $T_j\to\infty$.
Since $\mathcal R(\ell_j)\ge\ell_j^{n-2}$, we have
\[
 r_j\le\ell_j^{2/n}\to0.
\]
Hence $3\le T_j\le R_{\ell_j}$ for large $j$.

By \eqref{flux:mean-w} and \eqref{12142059},
\[
 |\langle w_j\rangle(T_j)|
 \le C|\langle w_j\rangle(3)|+CT_j^{-2}\to0.
\]
It follows from \eqref{flux:bubble-value} that
\[
 \langle v_j\rangle(r_j)
 =-\log(1+2/T_j^2)-\langle w_j\rangle(T_j)\to0.
\]
Finally, \eqref{flux:mean-slope} gives
\begin{align*}
 r_j^{-\eta}|\mathcal X\langle v_j\rangle(r_j)|
 &\le C\ell_j^{-\eta}T_j^{-2-\eta}\\
 &=C\left(\frac{\mathcal P_j+\mathcal R(\ell_j)}
                 {\ell_j^{n-2k}}\right)^{1/k}
 \to0,
\end{align*}
since $2+\eta=n/k$ and
$\mathcal P_j+\mathcal R(\ell_j)=o(\ell_j^{n-2k})$
by \eqref{small} and \eqref{peak:error}.
\end{proof}

\subsection{Propagation by admissibility}

Pass to a subsequence such that $z_j\to p$ and the orthonormal
frames at $z_j$ converge. Let $\beta_p=e^{-2\psi_p}h$ be the
corresponding metric in \eqref{inner:volume}.

In Lemma~\ref{lem:cone-slope} below, the background curvature
enters the differential inequality for $\langle v_j\rangle$
through the error $e_L(r)$ in \eqref{inner:radial-error}.
We first estimate this error.

For $\ell_j\le r\le r_0$, since $2i\le n-2k$ for $2\le i\le m$,
\eqref{defect} and \eqref{small} give
\begin{align}
 \sum_{i=2}^m r^{2i}\|H_{i,z_j}\|_2^2
 &\le \left(\frac r{\ell_j}\right)^{n-2k}
       \sum_{i=2}^m\ell_j^{2i}\|H_{i,z_j}\|_2^2\notag\\
 &\le r^{n-2k}\frac{\mathcal P_j}{\ell_j^{n-2k}}
 =o_j(1)r^{n-2k}.
 \label{flux:initial-vanishing}
\end{align}
Fixing $r>0$ and letting $j\to\infty$, we obtain
\[
 H_{i,p}=0,\qquad 2\le i\le m.
\]

Let $d$ be the smallest integer $i>m$ such that
$2i\le n-2$ and $H_{i,p}\ne0$.
If there is no such $i$, set $d:=\lfloor n/2\rfloor$.
Then
\begin{equation}\label{flux:first-degree}
 H_{i,p}=0\quad(2\le i<d),\qquad n-2k<2d\le n.
\end{equation}
For $m<i<d$, we have $H_{i,z_j}\to H_{i,p}=0$ and
$r^{2i}\le r^{n-2k}$.
Together with \eqref{flux:initial-vanishing}, this gives
\begin{equation}\label{error-bounds}
 e_{d-1}(r)
 \le o_j(1)r^{n-2k}+r^{2d}
 \qquad(\ell_j\le r\le r_0),
\end{equation}
where $o_j(1)$ is uniform in $r$.

The next lemma gives an upper bound of order $r^{2d}$ for
the spherical mean of $v_j$ in the limit.
In the next subsection we show that $2d>n-2$, which yields
\eqref{mean-bound}.

\begin{lemma}\label{lem:cone-slope}
For $0<r\le r_0$ we have
\begin{equation}\label{flux:mean}
 \limsup_{j\to\infty}\langle v_j\rangle(r)\le Cr^{2d}.
\end{equation}
For $0<2\rho\le r_0$ we have
\begin{equation}\label{flux:annulus}
 \limsup_{j\to\infty}\int_{\rho/2}^{2\rho}r^2
 \left\langle
 \left|\nabla^2_{r^{-4}\beta_j}v_j-A_{r^{-4}\beta_j}\right|_{\beta_j}
 +|\dd v_j|_{\beta_j}^2\right\rangle
 \frac{\dd r}{r}\le C\rho^{2d}.
\end{equation}
The constant $C$ is independent of $r$ and $\rho$.
\end{lemma}

\begin{proof}
Let $g_j:=e^{2u_j}h$. The second radial derivative of $v_j$
occurs in the full trace of $A_{g_j}$ and cancels in the tangential
trace. We compare the two traces by admissibility and then average
to obtain a differential inequality for $\langle v_j\rangle$.

Omit $j$ and work on $\ell\le r\le r_0$. Write
$(A_g)_{rr}:=A_g(\partial_r,\partial_r)$ and let $\tr_T$ denote
the trace with respect to the metric induced by $\beta$ on
$|x|=r$. Since $g$ is conformal to $\beta$, the eigenvalues
$\lambda_1\le\cdots\le\lambda_n$ of $\beta^{-1}A_g$ belong
to $\Gamma_k\subset\Gamma_2$. By \eqref{inner:tangential},
\begin{equation}\label{cone:positive}
 \tr_\beta A_g>|A_g|_\beta,\qquad
 \tr_T A_g=\tr_\beta A_g-(A_g)_{rr}>0 .
\end{equation}
We claim that
\begin{equation}\label{cone:weighted}
 \frac{n-2-\eta}{n-1}\tr_T A_g<\tr_\beta A_g.
\end{equation}
Indeed, put $\bar\lambda:=(\lambda_2+\cdots+\lambda_n)/(n-1)>0$.
Averaging over permutations of the last $n-1$ entries and using
convexity gives $(\lambda_1,\bar\lambda,\ldots,\bar\lambda)\in\Gamma_k$.
Thus
\[
 0<\sigma_k(\lambda_1,\bar\lambda,\ldots,\bar\lambda)
 =\binom{n-1}{k-1}\bar\lambda^{k-1}
   \left(\lambda_1+\frac{n-k}{k}\bar\lambda\right).
\]
Since $(A_g)_{rr}\ge\lambda_1$, $1+\eta=(n-k)/k$ and
$n-2-\eta=n(k-1)/k>0$, we obtain
\begin{align*}
 (n-1)\tr_\beta A_g-(n-2-\eta)\tr_T A_g
 &=(1+\eta)\tr_\beta A_g+(n-2-\eta)(A_g)_{rr}\\
 &\ge(n-1)\big(\lambda_1+(1+\eta)\bar\lambda\big)>0.
\end{align*}
This proves \eqref{cone:weighted}.

\smallskip
\noindent\textit{The background curvature.}
By \eqref{flux:normalized-factor}, $g$ is a constant multiple
of $e^{2v}r^{-4}\beta$. Applying \eqref{inner:conformal} gives
\begin{equation}\label{flux:schouten}
 A_g=A_{r^{-4}\beta}-\nabla_{r^{-4}\beta}^2v
   +\dd v\otimes\dd v-\tfrac12|\dd v|_\beta^2\beta .
\end{equation}
We first estimate the contribution of $A_{r^{-4}\beta}$ to
both traces. By \eqref{inner:radial-hessian} in the $x$ coordinates,
\begin{equation}\label{flux:distance-hessian}
 \nabla_\beta^2(r^2/2)=\beta+\tfrac12\mathcal X\beta,\qquad
 \Delta_\beta(r^2/2)=n+\tfrac12\mathcal X\log\det\beta,
\end{equation}
where $\mathcal X$ acts on the coefficients of $\beta$.
Hence \eqref{inner:conformal} with conformal factor $-2\log r$ gives
\begin{equation}\label{flux:background}
 r^2 A_{r^{-4}\beta}
 =r^2 A_\beta+2\nabla_\beta^2(r^2/2)-2\beta
 =r^2 A_\beta+\mathcal X\beta .
\end{equation}
By \eqref{inner:volume}, $(\mathcal X\beta)x=0$ and
$\tr_\beta(\mathcal X\beta)=\mathcal X\log\det\beta=O(r^{n+1})$.

For $r^2 A_\beta$, \eqref{inner:scalar-average} controls the
average of the full trace. To estimate the radial component,
use $\nabla_\beta(r^2/2)=\mathcal X$ and $|\mathcal X|_\beta^2=r^2$.
The Bochner formula for $r^2/2$ and \eqref{flux:distance-hessian} give
\begin{align}
 \Ric_\beta(\mathcal X,\mathcal X)
 &=\Delta_\beta(r^2/2)-|\nabla_\beta^2(r^2/2)|_\beta^2
      -\mathcal X\Delta_\beta(r^2/2)\notag\\
 &=-\tfrac14|\mathcal X\beta|_\beta^2
     -\tfrac12\mathcal X(\mathcal X+1)\log\det\beta .
 \label{flux:radial-ricci}
\end{align}
The Taylor estimate in the proof of \eqref{inner:scalar-average}
with $L=d-1$ gives
$|\mathcal X\beta|_\beta^2\le C|\mathcal X\log\beta|_I^2
\le Ce_{d-1}(r)$. The determinant term in \eqref{flux:radial-ricci}
is $O(r^{n+1})$ by \eqref{inner:volume}, and $r^{n+1}\le r^{2d}\le e_{d-1}(r)$.
Since $\mathcal X=r\partial_r$, \eqref{intro:schouten} and
\eqref{flux:background} now give
\begin{equation}\label{flux:background-traces}
 r^2\big|\langle\tr_\beta A_{r^{-4}\beta}\rangle\big|
 +r^2\big|\langle\tr_T A_{r^{-4}\beta}\rangle\big|
 \le Ce_{d-1}(r).
\end{equation}

\smallskip
\noindent\textit{The two traces.}
The conformal Hessian formula gives
\begin{equation}\label{flux:radial-hessian}
 \nabla_{r^{-4}\beta}^2v
 =\nabla_\beta^2v+\frac2r
 (\dd r\otimes\dd v+\dd v\otimes\dd r-\partial_r v\,\beta).
\end{equation}
By the Gauss lemma the radial curves are unit-speed geodesics
of $\beta$. Thus
\begin{align*}
 r^2(\nabla_{r^{-4}\beta}^2v)_{rr}
 &=r^2\partial_{rr}v+2\mathcal Xv=\mathcal X^2v+\mathcal Xv,\\
 r^2\tr_\beta\nabla_{r^{-4}\beta}^2v
 &=r^2\Delta_\beta v-2(n-2)\mathcal Xv .
\end{align*}
To average $\Delta_\beta v$, note that $\beta x=x$ gives
$\nabla_\beta v\cdot\theta=\partial_r v$ in the Euclidean
inner product. Apply the Euclidean divergence theorem to
$\nabla_\beta v$ on $s<|x|<r$ and differentiate in $r$ with
$s>0$ fixed, as in \eqref{12152213}. We obtain
\begin{align}
 r^2\langle\Delta_\beta v\rangle
 &=r^2\langle\operatorname{div}_I(\nabla_\beta v)\rangle
    +\tfrac{r^2}{2}\langle\beta^{-1}(\dd\log\det\beta,\dd v)\rangle
    \notag\\
 &=r^{3-n}\partial_r\big(r^{n-1}\partial_r\langle v\rangle\big)
    +O(r^{n+1})\notag\\
 &=\mathcal X^2\langle v\rangle+(n-2)\mathcal X\langle v\rangle
    +O(r^{n+1}).
 \label{flux:mean-laplacian}
\end{align}
For the error we used $r|\dd\log\det\beta|_\beta\le Cr^{n+1}$
from \eqref{inner:volume} and $r^2\langle|\dd v|_\beta^2\rangle\le C$.
Indeed, \eqref{flux:bubble-value} gives
$\nabla_\theta v(\ell t\theta)=-\nabla_\theta w(t\theta)$.
Together with \eqref{flux:slope-w}, this gives the second bound
by \eqref{sphere:bounds}.

Subtracting the radial component from the full trace cancels
$\mathcal X^2\langle v\rangle$ and gives
\[
 r^2\langle\tr_T\nabla_{r^{-4}\beta}^2v\rangle
 =-(n-1)\mathcal X\langle v\rangle+O(r^{n+1}).
\]
Also $\tr_T(\dd v\otimes\dd v)=|\dd v|_\beta^2-(\partial_r v)^2$.
Thus \eqref{flux:schouten}, \eqref{flux:background-traces}
and \eqref{flux:mean-laplacian} yield
\begin{align}
 r^2\langle\tr_\beta A_g\rangle
 &=-\mathcal X^2\langle v\rangle+(n-2)\mathcal X\langle v\rangle
   -\frac{n-2}{2}r^2\langle|\dd v|_\beta^2\rangle
   +O(e_{d-1}(r)),\label{cone:trace}\\
 r^2\langle\tr_T A_g\rangle
 &=(n-1)\mathcal X\langle v\rangle-\langle(\mathcal Xv)^2\rangle
   -\frac{n-3}{2}r^2\langle|\dd v|_\beta^2\rangle
   +O(e_{d-1}(r)).\label{cone:tangent}
\end{align}

\smallskip
\noindent\textit{The differential inequality.}
Since $0\le(\mathcal Xv)^2\le r^2|\dd v|_\beta^2$,
\eqref{cone:tangent} gives
\begin{equation}\label{cone:tangent-bounds}
 \begin{aligned}
 \mathcal X\langle v\rangle-\tfrac12r^2\langle|\dd v|_\beta^2\rangle
       -Ce_{d-1}(r)
 &\le \frac{r^2}{n-1}\langle\tr_T A_g\rangle\\
 &\le \mathcal X\langle v\rangle+Ce_{d-1}(r).
 \end{aligned}
\end{equation}
The upper bound and \eqref{cone:positive} imply
\begin{equation}\label{cone:slope-lower}
 \mathcal X\langle v\rangle\ge-Ce_{d-1}(r).
\end{equation}
Next average \eqref{cone:weighted}. Since $n-2-\eta>0$,
we use the lower bound in \eqref{cone:tangent-bounds} for the
term with the negative coefficient. By \eqref{cone:trace},
\begin{align*}
 0&<r^2\langle\tr_\beta A_g\rangle
       -\frac{n-2-\eta}{n-1}r^2\langle\tr_T A_g\rangle\\
 &\le-\mathcal X^2\langle v\rangle+\eta\mathcal X\langle v\rangle
       -\frac\eta2 r^2\langle|\dd v|_\beta^2\rangle
       +Ce_{d-1}(r).
\end{align*}
Dropping the nonpositive gradient term gives
\begin{equation}\label{cone:slope}
 \mathcal X^2\langle v\rangle\le
 \eta\mathcal X\langle v\rangle+Ce_{d-1}(r).
\end{equation}

Restoring the index $j$, we rewrite \eqref{cone:slope} as
\[
 \mathcal X(r^{-\eta}\mathcal X\langle v_j\rangle)
 \le Cr^{-\eta}e_{d-1}(r).
\]
Integrating from $r_j$ to $r$ and using \eqref{flux:start}
and \eqref{error-bounds}, we get
\[
 r^{-\eta}\mathcal X\langle v_j\rangle(r)
 \le o_j(1)+C\int_{r_j}^r
 \big(o_j(1)s^{n-2k-\eta}+s^{2d-\eta}\big)\,\frac{\dd s}{s}
 \le o_j(1)+Cr^{2d-\eta}
\]
since $2d>n-2k>\eta$. Together with \eqref{cone:slope-lower}
and \eqref{error-bounds}, this gives
\begin{equation}\label{flux:propagated}
 |\mathcal X\langle v_j\rangle(r)|
 \le o_j(1)r^\eta+Cr^{2d}\qquad(r_j\le r\le r_0).
\end{equation}
Integrating once more gives
\[
 \langle v_j\rangle(r)
 \le \langle v_j\rangle(r_j)+o_j(1)r^\eta+Cr^{2d}.
\]
Fixing $r$ and using \eqref{flux:start} proves \eqref{flux:mean}.

Finally, fix $0<2\rho\le r_0$ and take $j$ large enough that
$r_j<\rho/2$. Move the gradient term in \eqref{cone:trace} to
the left and integrate against $\dd r/r$. This gives
\begin{align*}
 &\int_{\rho/2}^{2\rho}r^2
 \left\langle\tr_{\beta_j} A_{g_j}
   +\frac{n-2}{2}|\dd v_j|_{\beta_j}^2\right\rangle\frac{\dd r}{r}\\
 &\quad=\mathcal X\langle v_j\rangle(\rho/2)
             -\mathcal X\langle v_j\rangle(2\rho)\\
 &\qquad+\int_{\rho/2}^{2\rho}
 \big((n-2)\mathcal X\langle v_j\rangle+O(e_{d-1}(r))\big)
 \frac{\dd r}{r}\\
 &\quad\le o_j(1)+C\rho^{2d}
\end{align*}
by \eqref{flux:propagated} and \eqref{error-bounds}.
By \eqref{flux:schouten} and \eqref{cone:positive},
\begin{align*}
 \left|\nabla^2_{r^{-4}\beta_j}v_j-A_{r^{-4}\beta_j}\right|_{\beta_j}
 &\le |A_{g_j}|_{\beta_j}+C|\dd v_j|_{\beta_j}^2\\
 &\le \tr_{\beta_j}A_{g_j}+C|\dd v_j|_{\beta_j}^2.
\end{align*}
The preceding integral estimate now gives \eqref{flux:annulus}
on taking the upper limit in $j$.
\end{proof}

\subsection{Vanishing of the Taylor coefficients}

By \eqref{flux:mean}, it suffices to show that $2d>n-2$.
Suppose that $2d\le n-2$. By the choice of $d$ and
\eqref{flux:first-degree},
\[
 H_{d,p}\ne0,\qquad \beta_p(x)=I+H_{d,p}(x)+O_2(r^{d+1}).
\]
After rescaling, the gradient bound in \eqref{flux:annulus}
gives a weak limit and the Hessian bound determines its equation.
We solve the radial part of this equation to find the polynomial
in Lemma~\ref{lem:homogeneous-vanishing}.

\smallskip
\noindent\textit{The limiting Hessian equation.}
Fix $0<\rho<r_0/2$. By smooth convergence of the metrics in the
$x$ coordinates and \eqref{flux:annulus}, we can choose $j=j(\rho)$
so large that
\[
 \|\beta_j-\beta_p\|_{C^2(\{|x|\le2\rho\})}\le\rho^{d+1}
\]
and the integral in \eqref{flux:annulus} is at most $2C\rho^{2d}$.
We take $j(\rho)\to\infty$ as $\rho\downarrow0$.

Under $x=\rho y$, the region $\rho/2<|x|<2\rho$ becomes
$\Omega:=\{y\in\mathbb R^n:1/2<|y|<2\}$. Set $t=|y|$ and define
\begin{align}
 (b_\rho)_{ab}(y)&:=(\beta_j)_{ab}(\rho y),
 \label{flux:rescaled-metric}\\
 v_\rho(y)&:=\rho^{-d}\left(v_j(\rho y)
 -\frac{1}{|\Omega|}\int_\Omega v_j(\rho\xi)\,\dd\xi\right).
 \label{flux:rescaled-function}
\end{align}
Since $H_{d,p}(\rho y)=\rho^dH_{d,p}(y)$ and each $y$-derivative
contributes a factor $\rho$, Taylor expansion of $\beta_p$ and
the choice of $j(\rho)$ give
\begin{equation}\label{flux:rescaled-b}
 \|b_\rho-I-\rho^dH_{d,p}\|_{C^2(\Omega)}\le C\rho^{d+1}.
\end{equation}

We now rescale \eqref{flux:annulus} directly.
By \eqref{flux:rescaled-metric}, the dilation $y\mapsto\rho y$
pulls $r^{-4}\beta_j$ back to $\rho^{-2}t^{-4}b_\rho$.
For any constant $c>0$, $\nabla^2_{cg}u=\nabla^2_g u$ and $A_{cg}=A_g$.
The pullback multiplies the components of both covariant
two-tensors at $\rho y$ by $\rho^2$.
Thus \eqref{flux:rescaled-function} gives, in coordinates,
\begin{align*}
 Dv_\rho(y)&=\rho^{1-d}Dv_j(\rho y),\\
 \big(\nabla^2_{t^{-4}b_\rho}v_\rho-\rho^{-d}A_{t^{-4}b_\rho}\big)(y)
 &=\rho^{2-d}\big(\nabla^2_{r^{-4}\beta_j}v_j
                  -A_{r^{-4}\beta_j}\big)(\rho y).
\end{align*}
Since $r=\rho t$, $1/2<t<2$ and $\dd y=t^n(\dd r/r)\,\dd\theta$,
the bound in \eqref{flux:annulus} gives
\[
 \int_\Omega\left(\rho^{2d}|Dv_\rho|^2+
 \rho^d\left|\nabla^2_{t^{-4}b_\rho}v_\rho
             -\rho^{-d}A_{t^{-4}b_\rho}\right|_I\right)\dd y
 \le C\rho^{2d},
\]
where we used the uniform equivalence of $b_\rho$ and $I$.
Hence
\begin{equation}\label{flux:rescaled-energy}
 \|Dv_\rho\|_{L^2(\Omega)}\le C,\qquad
 \left\|\nabla^2_{t^{-4}b_\rho}v_\rho
       -\rho^{-d}A_{t^{-4}b_\rho}\right\|_{L^1(\Omega)}
 \le C\rho^d.
\end{equation}

Since $\int_\Omega v_\rho\,\dd y=0$, the first estimate in
\eqref{flux:rescaled-energy} and the Poincar\'e inequality give
$\|v_\rho\|_{H^1(\Omega)}\le C$. After passing to a subsequence,
\begin{equation}\label{flux:weak-limit}
 v_\rho\rightharpoonup v\qquad\text{in }H^1(\Omega)
 \quad\text{as }\rho\downarrow0.
\end{equation}

By \eqref{inner:volume}, $b_\rho(y)y=\rho^{-1}\beta_j(\rho y)(\rho y)=y$.
Thus \eqref{flux:background} applies to $b_\rho$.
Using \eqref{flux:rescaled-b}, $A_I=0$ and
$\mathcal X H_{d,p}=dH_{d,p}$, we obtain
\begin{align}
 \rho^{-d}A_{t^{-4}b_\rho}
 &=\rho^{-d}\big(A_{b_\rho}+t^{-2}\mathcal X b_\rho\big)\notag\\
 &=A'_I[H_{d,p}]+\frac d{t^2}H_{d,p}+O(\rho).
 \label{flux:leading-curvature}
\end{align}
By \eqref{flux:weak-limit}, $D^2v_\rho\to D^2v$ in distributions
and $Dv_\rho\rightharpoonup Dv$ in $L^2(\Omega)$.
The coefficients of $Dv_\rho$ in the Hessian converge uniformly
by \eqref{flux:rescaled-b}. Passing to the limit in the second
estimate of \eqref{flux:rescaled-energy} using
\eqref{flux:leading-curvature}, we conclude that
\begin{equation}\label{flux:hessian-error}
 \nabla^2_{t^{-4}I}v=A'_I[H_{d,p}]+\frac d{t^2}H_{d,p}.
\end{equation}
Taking the trace of \eqref{flux:hessian-error} with respect to $I$
and using $\tr H_{d,p}=0$, we obtain
\[
 \tr_I\nabla^2_{t^{-4}I}v
 =\tr_I A'_I[H_{d,p}]
 =\frac{R'_I[H_{d,p}]}{2(n-1)}.
\]
Thus \eqref{flux:radial-hessian} with $\beta=I$ gives
\[
 \Delta_I v-\frac{2(n-2)}{t^2}\mathcal X v
 =\frac{R'_I[H_{d,p}]}{2(n-1)}
 \qquad\text{in }\Omega.
\]
Since $1/2<t<2$ on $\Omega$, all coefficients and the
right-hand side are smooth. Hence $v\in C^\infty(\Omega)$
by interior elliptic regularity.

\smallskip
\noindent\textit{The radial equation.}
Write $y=t\theta$. By \eqref{12161440},
\eqref{inner:ricci-radial} and \eqref{inner:linearized-schouten},
\[
 H_{d,p}(\theta,\theta)=0,\qquad
 A'_I[H_{d,p}](\theta,\theta)
 =-\frac{R'_I[H_{d,p}]}{2(n-1)(n-2)}.
\]
Evaluating both sides of \eqref{flux:hessian-error} on
$(\theta,\theta)$ and using \eqref{flux:radial-hessian}
with $\beta=I$, we obtain
\begin{equation}\label{flux:radial-ode}
 \frac1t\partial_{tt}(tv)
 =\partial_{tt}v+\frac2t\partial_t v
 =-\frac{R'_I[H_{d,p}]}{2(n-1)(n-2)}.
\end{equation}
Since $R'_I[H_{d,p}](t\theta)=t^{d-2}R'_I[H_{d,p}](\theta)$,
multiplying \eqref{flux:radial-ode} by $t$ and integrating twice
at fixed $\theta$ gives
\begin{equation}\label{flux:radial-solution}
 v(t,\theta)=-\frac{t^2R'_I[H_{d,p}](t\theta)}
 {2(n-1)(n-2)d(d+1)}+a_0(\theta)+\frac{a_1(\theta)}t.
\end{equation}
The integration constants depend on $\theta$. Write the first term
as $-2P/t^2$, where
\begin{equation}\label{flux:polynomial}
 P:=\frac{t^4R'_I[H_{d,p}]}{4(n-1)(n-2)d(d+1)}
\end{equation}
is a homogeneous polynomial of degree $d+2$.

By \eqref{flux:radial-hessian} and the product rule,
\begin{equation}\label{flux:hessian-product}
 t^2\nabla^2_{t^{-4}I}v=D^2(t^2v)-2(v+\mathcal Xv)I .
\end{equation}
Substituting \eqref{flux:radial-solution} into
\eqref{flux:hessian-error} and using \eqref{flux:hessian-product}
and $\mathcal XP=(d+2)P$, we obtain
\begin{align*}
 &\underbrace{-2D^2P+\frac{4(d+1)}{t^2}PI}_{\text{degree }d}
 +\underbrace{D^2(t^2a_0)-2a_0I}_{\text{degree }0}
 +\underbrace{D^2(ta_1)}_{\text{degree }-1}\\
 &=t^2A'_I[H_{d,p}]+dH_{d,p}.
\end{align*}
Comparing the terms of degree $d$ gives
\[
 t^2A'_I[H_{d,p}]+dH_{d,p}
 =-2D^2P+\frac{4(d+1)}{t^2}PI.
\]
Multiplying by $t^2/4$ and rearranging, we obtain
\begin{equation}\label{flux:top-identity}
 \frac{t^4}{4}A'_I[H_{d,p}]+\frac{d}{4} t^2H_{d,p}
 +\frac{t^2}{2}D^2P-(d+1)P I=0 .
\end{equation}
By homogeneity, \eqref{flux:top-identity} gives \eqref{peak:top-injective}
on $\mathbb R^n$. Since $2\le d\le(n-2)/2<n-2$ and \eqref{12161440}
holds at $p$, Lemma~\ref{lem:homogeneous-vanishing} gives
$H_{d,p}=0$, a contradiction. Thus
\begin{equation}\label{flux:vanishing}
 d=\lfloor n/2\rfloor,\qquad
 \beta_p-I=O_3(r^d),\qquad 2d>n-2.
\end{equation}
Together with \eqref{flux:mean}, this proves \eqref{mean-bound}.

\section{Green function comparison and positive mass}\label{sec:green}

We finish the proof of Theorem~\ref{two} by comparing
$\langle v_j\rangle$ with the spherical mean of the logarithm
of the Green function. This use of the Green metric goes back to
Schoen~\cite{lit1-schoen}. For nonlinear Green functions of
admissible conformal equations, see Li and Nguyen~\cite{lit1-lngreen}.

\subsection{Green function comparison}

Recall from \eqref{intro:scalar-factor} that
\[
 L_h=-\Delta_h+\frac{n-2}{4(n-1)}R_h.
\]
Since $R_h>0$, the first eigenvalue of $L_h$ is positive.
Hence $L_h$ is invertible, and its Green function is positive
by the strong maximum principle.
For $b=h,\beta_j,\beta_p$, let $G_b$ be the Green kernel of
$L_b$, normalized by
\[
 L_bG_b(\cdot,z)=(n-2)|\mathbb S^{n-1}|\delta_z.
\]
By conformal covariance, for $b=e^{-2\psi}h$ we have
\begin{equation}\label{green:kernel}
 G_b(x,z)=e^{\frac{n-2}{2}(\psi(x)+\psi(z))}G_h(x,z)>0 .
\end{equation}
Write $G_j:=G_{\beta_j}(\cdot,z_j)$ and $G_p:=G_{\beta_p}(\cdot,p)$.

 In the
respective normal coordinates, we need the leading singularity uniformly at the moving poles
and a sharper estimate at $p$ for the mass calculation:
\begin{align}
 r^{n-2}G_j&=1+O(r^2),\label{green:moving-decay}\\
 r^{n-2}G_p&=1+O_2(r^d).\label{green:decay}
\end{align}
For the Green function expansion in conformal normal coordinates,
see Lee and Parker~\cite[Lemma~6.4]{lp}.
For the expansion at $p$ under the vanishing condition
\eqref{flux:vanishing}, see also Khuri, Marques and
Schoen~\cite[pp.~170--171]{kms} and Gong, Kim and
Wei~\cite[Theorem~5.8]{gkw} with $N=1$.
We prove both pointwise bounds by the same comparison argument.

By \eqref{flux:vanishing}, $(n-2)/2<d<n-2$ and
$R_{\beta_p}=O_1(r^{d-2})$. Let $\chi$ be a smooth cutoff
supported in the coordinate ball and equal to one near $p$.
By \eqref{inner:polar-laplacian} and \eqref{inner:volume},
$\Delta_{\beta_p}r=(n-1)/r+O_1(r^n)$. Thus
near $p$ we have
\begin{align*}
 L_{\beta_p}(\chi r^{2-n})
 &=(n-2)|\mathbb S^{n-1}|\delta_p+O_1(r^{d-n}),\\
 L_{\beta_p}(\chi r^{d+2-n})
 &=d(n-2-d)r^{d-n}+o(r^{d-n}).
\end{align*}
The point masses are determined by the integrals of the negative
radial derivatives over $|x|=r$, which tend to
$(n-2)|\mathbb S^{n-1}|$ and zero, respectively.
Thus $L_{\beta_p}(G_p-\chi r^{2-n})$ is locally integrable.
Since $d(n-2-d)>0$, we can choose $C,C'>0$ so that
\[
 |L_{\beta_p}(G_p-\chi r^{2-n})|
 \le L_{\beta_p}\big(C\chi r^{d+2-n}+C'e^{(n-2)\psi_p/2}\big).
\]
The first term suffices near $p$. The second controls the
bounded errors away from $p$ since
$L_{\beta_p}e^{(n-2)\psi_p/2}=e^{(n+2)\psi_p/2}L_h1>0$.
Applying the positive inverse gives
$|G_p-r^{2-n}|\le Cr^{d+2-n}$ near $p$.

For $\beta_j$ the same comparison works with $d$ replaced by
$2$. Indeed, $\beta_j-I=O_3(r^2)$ uniformly, the coefficient
$2(n-4)$ is positive since $n\ge5$, and
$e^{(n+2)\psi_j/2}L_h1$ has a uniform positive lower bound.
Thus the cutoff radius and the two constants can be chosen
independently of $j$. This gives $|G_j-r^{2-n}|\le Cr^{4-n}$,
which proves \eqref{green:moving-decay}.

For the derivatives at $p$, rescale $s/2<|x|<2s$ by $x=sy$.
On $1/2<|y|<2$, the functions
$s^{n-2-d}(G_p-r^{2-n})(sy)$ are therefore uniformly bounded.
Their images under the conformal Laplacian of $\beta_p(s\,\cdot)$
are $-s^{n-d}(L_{\beta_p}r^{2-n})(sy)$, uniformly bounded in $C^1$.
Interior elliptic estimates near $|y|=1$ give \eqref{green:decay}.

\begin{lemma}\label{lem:green-lower}
For each $0<r\le r_0$,
\begin{equation}\label{green:mean-upper}
 \frac2{n-2}\langle\log(r^{n-2}G_p)\rangle
 \le\liminf_{j\to\infty}\langle v_j\rangle(r).
\end{equation}
\end{lemma}

\begin{proof}
We compare the two conformal metrics on $M\setminus\{z_j\}$.
The Green metric $G_j^{4/(n-2)}\beta_j$ is scalar-flat by
\eqref{intro:scalar-factor}, and
\[
 g_j=e^{2u_j}h
 =\left(\frac{e^{(n-2)(u_j+\psi_j)/2}}{G_j}\right)^{4/(n-2)}
 G_j^{4/(n-2)}\beta_j.
\]
Since $R_{g_j}>0$, a second application of
\eqref{intro:scalar-factor} gives
\begin{equation}\label{green:superharmonic}
 -\Delta_{G_j^{4/(n-2)}\beta_j}
 \left(\frac{e^{(n-2)(u_j+\psi_j)/2}}{G_j}\right)>0.
\end{equation}
Fix $T>0$ and take $j$ large enough that $\ell_jT<r_0$.
By the minimum principle, the quotient in \eqref{green:superharmonic}
attains its minimum on $M\setminus\{|x|<\ell_jT\}$ at a point of
$|x|=\ell_jT$. The same holds for its logarithm multiplied by
$2/(n-2)$. In the coordinate ball, \eqref{flux:normalized-factor}
gives
\begin{align*}
 &u_j(x)+\psi_j(x)-\frac2{n-2}\log G_j(x)
       -u_j(z_j)-\log(2\ell_j^2)\\
 &\qquad=v_j(x)-\frac2{n-2}\log\big(r^{n-2}G_j(x)\big).
\end{align*}
On $|x|=\ell_jT$, \eqref{flux:bubble-value}, \eqref{12142059}
and \eqref{green:moving-decay} give, uniformly in $\theta$,
\[
 v_j(\ell_jT\theta)=-\log(1+2/T^2)+o_j(1),\qquad
 (\ell_jT)^{n-2}G_j(\ell_jT\theta)=1+o_j(1).
\]
Consequently, for $\ell_jT\le r\le r_0$,
\begin{equation}\label{green:exterior}
 v_j(r\theta)\ge\frac2{n-2}\log\big(r^{n-2}G_j(r\theta)\big)
                  -\log(1+2/T^2)+o_j(1).
\end{equation}
At fixed $r>0$, $G_j(r\theta)\to G_p(r\theta)>0$ uniformly
in $\theta$ by \eqref{green:kernel} and smooth convergence of
the charts. Averaging \eqref{green:exterior} and taking the
lower limit in $j$ gives
\[
 \liminf_{j\to\infty}\langle v_j\rangle(r)
 \ge\frac2{n-2}\langle\log(r^{n-2}G_p)\rangle-\log(1+2/T^2).
\]
Letting $T\to\infty$ proves \eqref{green:mean-upper}.
\end{proof}

\subsection{The mass at the pole}

On $M\setminus\{p\}$ set $g_G:=G_p^{4/(n-2)}\beta_p$.
For the relation between the constant term in the Green function
expansion and the ADM mass, see Khuri, Marques and
Schoen~\cite[pp.~170--171]{kms}.
For the mass formula and strict positivity, see Gong, Kim and
Wei~\cite[Proposition~5.11 and Corollary~5.12]{gkw} with $N=1$.
Here we derive the expansion of the spherical mean of
$\log(r^{n-2}G_p)$ directly from the definition of the ADM mass.

\begin{lemma}\label{lem:green-mass}
The Green metric $g_G$ is complete and scalar-flat.
In the inverted coordinates $\xi=x/r^2$, it is
asymptotically flat of order $d>(n-2)/2$, and
\begin{equation}\label{green:adm}
 \langle\log(r^{n-2}G_p)\rangle
 =\tfrac12m_{\rm ADM}r^{n-2}+o(r^{n-2}).
\end{equation}
\end{lemma}

\begin{proof}
In the inverted coordinates, $R:=|\xi|=1/r$ and
$\theta=\xi/R=x/r$. Set
\[
 U(\xi):=\log\big(R^{2-n}G_p(\xi/R^2)\big).
\]
Thus $U(R\theta)=\log(r^{n-2}G_p(r\theta))$.
By \eqref{green:decay}, $U=O_2(R^{-d})$.
The derivative of $\xi\mapsto x$ is $R^{-2}(I-2\theta\otimes\theta)$.
Since $\beta_p(x)\theta=\theta$, the reflection preserves $\beta_p(x)$.
The factor $R^{-4}$ cancels the factor $R^4$ in $G_p^{4/(n-2)}$.
Hence the components of $g_G$ in the $\xi$ coordinates satisfy
\begin{equation}\label{green:mass-metric}
 (g_G)_{ab}(\xi)=e^{4U/(n-2)}(\beta_p)_{ab}(x)
               =\delta_{ab}+O_2(R^{-d}).
\end{equation}
Thus $g_G$ is uniformly equivalent to the Euclidean metric
outside a compact set and is therefore complete.
Since $L_{\beta_p}G_p=0$ on $M\setminus\{p\}$,
\eqref{intro:scalar-factor} gives $R_{g_G}=0$.

We use the same radial cancellation as in \eqref{12152214}.
Set $S(\xi):=\log\beta_p(\xi/R^2)$. By \eqref{inner:volume}
and \eqref{flux:vanishing},
\[
 S\xi=0,\qquad \tr S=O_2(R^{-n-1}),\qquad S=O_2(R^{-d}).
\]
Expanding \eqref{green:mass-metric} gives
\begin{equation}\label{green:linear-metric}
 g_G=I+\frac4{n-2}U I+S+O_2(R^{-2d}).
\end{equation}
Write $\partial_a:=\partial/\partial\xi_a$ in these coordinates.
Since $S\xi=0$, \eqref{12152214} gives
\begin{equation}\label{green:radial-cancellation}
 \theta_a(\partial_b S_{ab}-\partial_a S_{bb})
 =-R^{-1}(R\partial_R+1)\tr S=O(R^{-n-2}).
\end{equation}
For the scalar term, $\theta_a(\partial_b(U\delta_{ab})
-\partial_a(nU))=-(n-1)\partial_R U$.
Thus \eqref{green:linear-metric}, \eqref{green:radial-cancellation}
and $2d\le n$ give, with $g_{ab}:=(g_G)_{ab}$,
\begin{equation}\label{green:mass-integrand}
 \theta_a(\partial_b g_{ab}-\partial_a g_{bb})
 =-\frac{4(n-1)}{n-2}\partial_R U+O(R^{-2d-1}).
\end{equation}
The integral of the error in \eqref{green:mass-integrand} over
$|\xi|=R$ is $O(R^{n-2-2d})=o(1)$ by
\eqref{flux:vanishing}. Hence
\begin{align}
 m_{\rm ADM}
 &=\frac1{2(n-1)|\mathbb S^{n-1}|}
 \lim_{R\to\infty}\int_{|\xi|=R}
       \theta_a(\partial_b g_{ab}-\partial_a g_{bb})\,\dd S_I\notag\\
 &=-\frac2{n-2}\lim_{R\to\infty}
             R^{n-1}\partial_R\langle U\rangle(R) .
 \label{green:adm-flux}
\end{align}
The limit exists by Bartnik~\cite{lit34-bartnik}, since
$d>(n-2)/2$ and $R_{g_G}=0$.
Solving \eqref{green:adm-flux} for the leading term of
$\partial_R\langle U\rangle$ gives
\begin{equation}\label{green:mean-derivative}
 \partial_R\langle U\rangle(R)
 =-\frac{n-2}{2}m_{\rm ADM}R^{1-n}+o(R^{1-n}).
\end{equation}
Since $U\to0$, integration of \eqref{green:mean-derivative}
from $R$ to infinity gives
\[
 \langle U\rangle(R)
 =-\int_R^\infty\partial_s\langle U\rangle(s)\,\dd s
 =\tfrac12m_{\rm ADM}R^{2-n}+o(R^{2-n}).
\]
Inversion preserves $\theta$, so this is \eqref{green:adm}.
\end{proof}

By Lemma~\ref{lem:green-mass}, the positive mass theorem
\cite[Theorem~5.3]{sy}, \cite[Theorem~1.1]{kww}
gives $m_{\rm ADM}\ge0$.
If $m_{\rm ADM}=0$, rigidity gives an isometry from
$\mathbb R^n$ onto $(M\setminus\{p\},g_G)$.
Since $g_G$ is conformal to $h$, this is a conformal embedding
of $\mathbb R^n$ into $(M,h)$.
By Eastwood~\cite[Theorem~1]{eastwood}, $(M,h)$ is then
conformally diffeomorphic to the round sphere, contrary to
the hypothesis of Theorem~\ref{two}. Hence
\begin{equation}\label{green:positive-mass}
 m_{\rm ADM}>0.
\end{equation}

Combining \eqref{green:positive-mass}, \eqref{green:adm} and
\eqref{green:mean-upper} with the upper bound \eqref{mean-bound},
we obtain
\begin{align*}
 0<\frac{m_{\rm ADM}}{n-2}
 &=\lim_{r\downarrow0}\frac{2r^{2-n}}{n-2}
           \langle\log(r^{n-2}G_p)\rangle\\
 &\le\limsup_{r\downarrow0} r^{2-n}
      \limsup_{j\to\infty}\langle v_j\rangle(r)\le0.
\end{align*}
This contradiction proves Theorem~\ref{two}.

\clearpage
\section{Reduction to linear algebra}\label{sec:dimension-certificate}

Let $H\ne0$ be as in Theorem~\ref{thm:upper}. To prove that
$\mathfrak Q_k(H)>0$, we express \eqref{inner:form} as a quadratic
form in the coefficients of $H$ and $Bf$.

Recall that $R_2$ is the coefficient of $s^2$ in $R_{\exp(sH)}$.
Since $\Phi B^2$ is radial, only the spherical mean of $R_2$
enters \eqref{inner:form}. We claim that
\begin{equation}\label{dim:average-R2}
 \langle R_2\rangle
 =\left\langle\frac12|\operatorname{div}_I H|^2-\frac14|DH|^2\right\rangle ,
\end{equation}
where $(\operatorname{div}_I H)_j=\partial_iH_{ij}$ and
$|DH|^2=\sum_{i,j,a}(\partial_a H_{ij})^2$.
For related variations of curvature integrals, see \cite{lit5-labbi,sw}.

Let $\varphi=\varphi(t)\in C_c^\infty(0,\infty)$ and $b=\exp(sH)$.
Since $\partial_s b=bH$, $\tr_b(bH)=0$ and $\dd v_b=\dd y$,
the first variation of scalar curvature \cite{FM,Viaclovsky2016}
and two integrations by parts give
\[
 \frac{\dd}{\dd s}\int_{\mathbb R^n}\varphi R_b\,\dd y
 =\int_{\mathbb R^n}\tr\big(Hb^{-1}
          (\nabla_b^2\varphi-\varphi\Ric_b)\big)\,\dd y .
\]
Since $\dd\varphi=(\varphi'/t)\dd B$ and $Hb^{-1}y=Hy=0$,
\eqref{inner:radial-hessian} gives
\[
 \tr(Hb^{-1}\nabla_b^2\varphi)
 =\frac{\varphi'}t\tr(Hb^{-1}\nabla_b^2 B)
 =\frac{\varphi'}{2t}\tr\big(Hb^{-1}\mathcal X(b)\big).
\]
Differentiating the integral identity at $s=0$ and using $\Ric_I=0$, we obtain
\[
 2\int\varphi R_2\,\dd y
 =\int\frac{\varphi'}{2t}\langle H,\mathcal X(H)\rangle_I\,\dd y
       -\int\varphi\langle H,\Ric'_I[H]\rangle_I\,\dd y .
\]
By \eqref{inner:linearized-ricci} and $\tr H=0$,
\begin{align*}
 \int\varphi\langle H,\Ric'_I[H]\rangle_I\,\dd y
 &=\int\varphi H_{ij}
     \left(\partial_i\partial_aH_{aj}-\tfrac12\Delta_I H_{ij}\right)\dd y\\
 &=\int\varphi\left(\tfrac12|DH|^2-|\operatorname{div}_I H|^2\right)\dd y
 +\int\frac{\varphi'}{2t}\langle H,\mathcal X(H)\rangle_I\,\dd y .
\end{align*}
Here we used $(\partial_i\varphi)H_{ij}=0$ in the first term.
The terms with $\varphi'$ cancel. Since $\varphi$ is arbitrary,
we obtain \eqref{dim:average-R2}.

We next express \eqref{inner:form} in Euclidean coordinates.
Since $g_*=B^{-2}I$ and $T$ is an endomorphism,
\eqref{12141603} and \eqref{12141637} give
\begin{equation}\label{dim:weights}
 |\dd f|_*^2=B^2|Df|^2,\qquad
 |T|_*^2=B^2|T/B|_I^2,\qquad
 \Phi\,\dd v_*=\frac{B-2}{B^{n+1}}\,\dd y .
\end{equation}
Substituting \eqref{inner:linearized-ricci} into
\eqref{inner:schouten-polynomial}, we obtain
\begin{equation}\label{dim:T}
 \frac{T}{B}=\left[
 \frac{B}{2(n-2)}
 \big(\partial_i\partial_a H_{aj}+\partial_j\partial_a H_{ai}
                     -\Delta_I H_{ij}\big)_{i,j}
 +\frac12\mathcal X(H)+D^2(Bf)\right]^\circ .
\end{equation}
Combining \eqref{inner:form} with \eqref{dim:average-R2} and
\eqref{dim:weights}, we obtain
\begin{equation}\label{dim:reduction}
 2(n-1)\mathfrak Q_k(H)
 =\int_{\mathbb R^n} B^{-n-3}P_{H,f}\,\dd y ,
\end{equation}
where
\begin{equation}\label{dim:raw}
 \begin{aligned}
 P_{H,f}:=(B-2)B^4\bigg\{&
 \frac14|DH|^2-\frac12|\operatorname{div}_I H|^2
                        +(k-1)|T/B|_I^2\\
 &+(n-1)(n-2)|Df|^2+\frac{4n(n-1)}{B^2}f^2\bigg\}.
 \end{aligned}
\end{equation}

By Lemma~\ref{inner:polynomial-solution}, $\deg(Bf)\le\deg H+2$.
Since $B^2Df=B D(Bf)-(Bf)y$, both $B^4|Df|^2$ and $B^2f^2$
are polynomials. Thus for $H$ of degree $d$, \eqref{dim:T} and
\eqref{dim:raw} give
\[
 \deg(T/B)\le d,\qquad \deg P_{H,f}\le 2d+10<n+6.
\]

Odd homogeneous terms integrate to zero in \eqref{dim:reduction}.
Let $P$ be homogeneous of degree $2s$, $1\le s\le d+5$.
Since $\mathcal X(P)=2sP$ and $\mathcal X(\Delta_I P)=(2s-2)\Delta_I P$,
integration by parts gives
\begin{align*}
 \int B^{-n-2}\Delta_I P\,\dd y
 &=2s(n+2)\int B^{-n-3}P\,\dd y,\\
 (n+6-2s)\int B^{-n-2}\Delta_I P\,\dd y
 &=2(n+2)\int B^{-n-3}\Delta_I P\,\dd y .
\end{align*}
For the second equality, we integrate
$\operatorname{div}_I(B^{-n-2}y\Delta_I P)$ and use $|y|^2=2(B-1)$.
Both boundary terms on $|y|=\rho$ are $O(\rho^{2s-n-6})=o(1)$.
Combining the two equalities gives
\begin{equation}\label{dim:moment}
 \int B^{-n-3}P\,\dd y
 =\frac1{s(n+6-2s)}\int B^{-n-3}\Delta_I P\,\dd y .
\end{equation}
Since $\Delta_I^sP$ is constant, we iterate \eqref{dim:moment}
$s$ times and sum over the homogeneous terms of $P_{H,f}$ to obtain
\begin{equation}\label{dim:at-zero}
 \frac{2(n-1)\mathfrak Q_k(H)}{\int_{\mathbb R^n}B^{-n-3}\,\dd y}
 =\sum_{s=0}^{d+5}
 \frac{(\Delta_I^sP_{H,f})(0)}{s!\prod_{j=0}^{s-1}(n+4-2j)} .
\end{equation}
The term with $s=0$ is $P_{H,f}(0)$.

In the following theorem all derivatives and norms are Euclidean,
$B=1+|y|^2/2$ and $\mathcal X=y\cdot D$.

\begin{theorem}\label{dim:positivity}
Let $k\ge2$ and $2k<n\le N(k)$, with $N(k)$ as in \eqref{intro:threshold}.
Let $H$ be a nonzero symmetric matrix polynomial on $\mathbb R^n$
of degree $d$ with
$2d\le n-2k$ and $2d+4<n$. Suppose that
\[
 H=\sum_{i=2}^d H_i,\qquad H_i(y)y=0,\qquad \tr H_i=0,
\]
where $H_i$ is homogeneous of degree $i$.
Suppose that $Bf$ is a polynomial of degree at most $d+2$ and
\begin{equation}\label{dim:solve-f}
 B\Delta_I(Bf)-n\mathcal X(Bf)+nBf
 =-\frac{B^2}{2(n-1)}\partial_i\partial_jH_{ij},
 \qquad f(0)=0,\quad Df(0)=0 .
\end{equation}
Define $T/B$ and $P_{H,f}$ by \eqref{dim:T} and \eqref{dim:raw}, respectively. Then
\begin{equation}\label{dim:positive-sum}
 \sum_{s=0}^{d+5}
 \frac{(\Delta_I^sP_{H,f})(0)}
 {s!\prod_{j=0}^{s-1}(n+4-2j)}>0 .
\end{equation}
\end{theorem}

Equation \eqref{dim:solve-f} is a linear system for the coefficients
of $Bf$. We prove the resulting quadratic inequality
\eqref{dim:positive-sum} in Appendix~\ref{app:algebra}.

For $H$ as in Theorem~\ref{thm:upper}, we have $2d\le n-2k$
by \eqref{indices}, and \eqref{dim:solve-f} follows from
\eqref{inner:jacobi}, \eqref{inner:jacobi-polynomial} and
\eqref{inner:linearized-scalar}. Thus \eqref{dim:at-zero} and
Theorem~\ref{dim:positivity} give $\mathfrak Q_k(H)>0$.

\section{Compactness and existence from an upper bound}\label{sec:continuation}

Assume the hypotheses of Theorem~\ref{main} with
$2k<n\le N(k)$.
We first establish uniform estimates for admissible solutions
of \eqref{peak-eq} with $0\le\delta\le k$.
We then use a fixed point argument to obtain a solution
at $\delta=0$.
All norms on $M$ are taken with respect to $h$.

\subsection{Uniform estimates for the family}

For related arguments deriving uniform estimates from an upper
bound on the conformal factor, see Li and Li~\cite[p.~1447]{lili-first},
Gursky and Viaclovsky~\cite[Proposition~4.1 and Section~8.2]{gv},
Sheng, Trudinger and Wang~\cite[proof of Lemma~4.4]{stw}
and Li and Nguyen~\cite[proofs of Theorems~1.3 and~4.1]{linguyen}. Following these works,
we give the proof for \eqref{peak-eq} to show that the estimates
are uniform for $0\le\delta\le k$.

\begin{lemma}\label{lem:height-regularity}
If $u$ solves \eqref{peak-eq} and $\max_M u\le H_0$, then
\begin{equation}\label{continuation:regularity}
 \|u\|_{C^r(M,h)}\le C_r
 \quad\text{for every integer }r\ge0,\qquad
 \inf_M\operatorname{dist}\big(\lambda(g^{-1}A_g),\partial\Gamma_k\big)
     \ge c>0 .
\end{equation}
The constants depend only on $(M,h)$, $k$, $H_0$ and, for $C_r$,
on $r$. In particular, they are uniform for $0\le\delta\le k$.
\end{lemma}

\begin{proof}
At a maximum point $x_0$ of $u$ we have $\dd u=0$ and
$-\nabla_h^2u\ge0$. Monotonicity in \eqref{inner:equation-u}
therefore gives
\begin{equation}\label{continuation:w-eq}
 e^{(2-\delta/k)u(x_0)}
 =F_k\big(h^{-1}(A_h-\nabla_h^2u)(x_0)\big)
 \ge\min_M F_k(h^{-1}A_h)>0 .
\end{equation}
Taking logarithms and using $1\le 2-\delta/k\le2$ yields a
lower bound for $u(x_0)$. Thus $-C\le u(x_0)\le H_0$.

We apply Chen's estimate~\cite[Theorem~1(a)]{chen} to $-u$ as in
Lemma~\ref{lem:peak-limit}. The gradient terms in
\eqref{inner:conformal} have coefficients $1$ and $-1/2$, with
$1-n/2<0$.
The functions $s\mapsto e^{-(2-\delta/k)s}$ are uniformly bounded
in $C^2([-H_0,\infty))$, and no positive lower bound is needed.
A finite cover gives
\[
 \|\dd u\|_{L^\infty}+\|\nabla_h^2u\|_{L^\infty}\le C .
\]
In particular, for every $x\in M$,
\[
 u(x_0)-\operatorname{diam}_h(M)\|\dd u\|_{L^\infty}
 \le u(x)\le u(x_0).
\]
Thus $\|u\|_{C^2(M,h)}\le C$. By \eqref{inner:conformal}
and \eqref{inner:equation-u},
\[
 |\lambda(W_h[u])|\le C,\qquad
 F_k(W_h[u])=e^{(2-\delta/k)u}\ge c>0.
\]
Since $F_k$ vanishes on $\partial\Gamma_k$, both
$\lambda(W_h[u])$ and
$\lambda(g^{-1}A_g)=e^{-2u}\lambda(W_h[u])$
remain in a fixed compact subset of $\Gamma_k$.
The equation is therefore uniformly elliptic.
By concavity, the Evans--Krylov estimates
\cite{lit26-evans,lit26-krylov} and standard Schauder estimates
give \eqref{continuation:regularity}.
\end{proof}

We now prove the uniform upper bound for $\max_M u$.
Suppose by contradiction that $\max_M u_j\to\infty$
along a sequence of admissible solutions of \eqref{peak-eq}.
Then $\ell_j\to0$ by \eqref{intro:scale}.

By \eqref{dim:at-zero} and Theorem~\ref{dim:positivity},
the positivity assumption of Theorem~\ref{thm:upper} holds.
Combining Theorems~\ref{two} and~\ref{thm:upper}
with \eqref{peak:error}, we obtain the contradiction
\begin{equation}\label{continuation:contradiction}
 0<c\ell_j^{n-2k}\le\mathcal P_j
 \le C\mathcal R(\ell_j)=o(\ell_j^{n-2k}).
\end{equation}
Thus
\begin{equation}\label{continuation:height}
 \max_M u\le C \qquad (0\le\delta\le k).
\end{equation}
Lemma~\ref{lem:height-regularity} now gives
\eqref{continuation:regularity} uniformly in $\delta$.

\subsection{A fixed point for the critical equation}

For $0<\delta\le k$, existence was announced by Li and
Li~\cite[Theorem~4]{lili-subcritical} and stated by Trudinger and
Wang~\cite[Corollary~4.3]{tw-harnack}. We construct a solution
directly at $\delta=0$.
Write $g=ae^{-2q}h$ with $a>0$ and $\min_M q=0$.
By \eqref{inner:raise} and \eqref{12122344},
\[
 F_k(g^{-1}A_g)=1
 \quad\Longleftrightarrow\quad
 F_k(W_h[-q])=ae^{-2q}.
\]
Replacing $q$ on the right by a given function $\varphi$
leads to the following eigenvalue problem.

\begin{lemma}\label{lem:normalized-map}
For each $\varphi\in C^2(M)$ there is a unique pair
$a>0$, $q\in C^2(M)$ satisfying
\begin{equation}\label{continuation:eigenvalue}
 F_k(W_h[-q])=ae^{-2\varphi},\qquad
 \lambda(W_h[-q])\in\Gamma_k,\qquad \min_M q=0.
\end{equation}
Moreover, $q\in C^{2,\alpha}(M)$ for some $\alpha>0$, and the map
$\mathcal T\colon C^2(M)\to C^2(M)$ defined by $\mathcal T\varphi:=q$ is continuous
and compact.
\end{lemma}

\begin{proof}
First suppose that $\varphi$ is smooth. Apply the eigenvalue
theorem of Duncan and Nguyen~\cite[Theorem~1.1]{dn} with
$(F_k,\Gamma_k)$, $\tau=1$ and background metric $b=e^{-2\varphi}h$.
Since $[b]$ contains the $k$-admissible metric $h$, their theorem
gives $a>0$ and a smooth $k$-admissible metric $e^{-2q}h\in[b]$
such that
\[
 F_k(b^{-1}A_{e^{-2q}h})=a.
\]
Since $b^{-1}A_{e^{-2q}h}=e^{2\varphi}W_h[-q]$, homogeneity gives
$F_k(W_h[-q])=ae^{-2\varphi}$. By \eqref{12122344} we may
subtract $\min_M q$ from $q$.

At a minimum of $q$, we have $W_h[-q]\ge h^{-1}A_h$ by
\eqref{inner:conformal}. The reverse inequality holds at a maximum.
Thus
\begin{equation}\label{continuation:eigenvalue-bounds}
 \min_M\big(e^{2\varphi}F_k(h^{-1}A_h)\big)
 \le a\le
 \max_M\big(e^{2\varphi}F_k(h^{-1}A_h)\big).
\end{equation}
For $\varphi$ bounded in $C^2(M)$, the right-hand side of
\eqref{continuation:eigenvalue} is therefore bounded in $C^2(M)$
and bounded away from zero.
Chen's estimate~\cite[Theorem~1(a)]{chen} on the fixed metric $h$
bounds $|\dd q|_h$ and $|\nabla_h^2q|_h$. Since $\min_M q=0$, it
also bounds $q$. As in Lemma~\ref{lem:height-regularity}, the
eigenvalues stay in a compact subset of $\Gamma_k$ and the
Evans--Krylov estimate gives a uniform $C^{2,\alpha}$ bound.
Approximating any $\varphi\in C^2(M)$ in $C^2$ by smooth functions
and passing to a subsequence gives a solution of
\eqref{continuation:eigenvalue} with the same bounds.

To prove uniqueness, let $(a_i,q_i)$ be two such pairs with
$a_1\ge a_2$ and put $W_i:=W_h[-q_i]$. By concavity,
\[
 0\le (a_1-a_2)e^{-2\varphi}
    =F_k(W_1)-F_k(W_2)
    \le DF_k(W_2)[W_1-W_2].
\]
By \eqref{inner:conformal}, the last expression is a linear
uniformly elliptic operator applied to $q_1-q_2$, with no
zeroth order term. Indeed, the Hessians enter linearly and
the difference of the quadratic gradient terms is linear in
$\dd(q_1-q_2)$ with coefficients depending on $\dd q_1$ and $\dd q_2$.
Thus $q_1-q_2$ is constant by the strong maximum principle.
Since both minima are zero, $q_1=q_2$ and hence $a_1=a_2$.

The $C^{2,\alpha}$ estimate gives compactness of $\mathcal T$ in $C^2(M)$.
If $\varphi_j\to\varphi$ in $C^2$, let $(a_j,\mathcal T\varphi_j)$ be the
corresponding pairs. By \eqref{continuation:eigenvalue-bounds}
and compactness, every subsequence has a further subsequence
converging in $\mathbb R\times C^2(M)$ to a solution of
\eqref{continuation:eigenvalue} for $\varphi$. Uniqueness gives
$\mathcal T\varphi_j\to \mathcal T\varphi$ in $C^2$.
\end{proof}

\begin{proof}[Completion of the proof of Theorem~\ref{main}]
A fixed point of $\mathcal T$ gives the desired metric. By Schaefer's
fixed point theorem~\cite[\S9.2.2, Theorem~4]{evans-pde},
it suffices to prove a uniform $C^2(M)$ bound for all solutions of
\[
 \varphi=t\mathcal T\varphi,\qquad 0\le t\le1.
\]
For $t=0$ we have $\varphi=0$. For $0<t\le1$, put $q:=\mathcal T\varphi$.
Then \eqref{continuation:eigenvalue} gives
\begin{equation}\label{continuation:homotopy}
 F_k(W_h[-q])=ae^{-2tq},\qquad \min_M q=0.
\end{equation}
Since $q\in C^{2,\alpha}(M)$, elliptic regularity gives $q\in C^\infty(M)$.

It suffices to bound $a$ from above. Indeed, this bounds
$s\mapsto ae^{-2ts}$ in $C^2([0,\infty))$ uniformly in $t$.
Chen's estimate~\cite[Theorem~1(a)]{chen} and $\min_M q=0$
then give $\|\varphi\|_{C^2}=t\|q\|_{C^2}\le C$.

To use the height estimate \eqref{continuation:height}, set
\begin{equation}\label{continuation:shift}
 u:=\frac{\log a}{2t}-q,\qquad \delta:=2k(1-t).
\end{equation}
By \eqref{12122344} and \eqref{continuation:homotopy},
\begin{align*}
 F_k(W_h[u])&=ae^{-2tq}=e^{2tu}=e^{(2-\delta/k)u},\\
 \max_M u&=\frac{\log a}{2t}.
\end{align*}
The estimate \eqref{continuation:height} applies only for
$\delta\le k$, or equivalently $t\ge1/2$. We show that blow-up
would force $t\to1$.

Suppose that $a_j\to\infty$ along a sequence
$\varphi_j=t_j\mathcal T\varphi_j$ with $0<t_j\le1$.
After passing to a subsequence, $t_j\to t_\infty\in[0,1]$.
By \eqref{continuation:shift}, $\delta_j=2k(1-t_j)$ and
\[
 u_j=\frac{\log a_j}{2t_j}-\mathcal T\varphi_j,\qquad
 \max_M u_j=\frac{\log a_j}{2t_j}\to\infty .
\]
Let $z_j$ be a minimum point of $\mathcal T\varphi_j$, hence a maximum point
of $u_j$. In normal coordinates at $z_j$, \eqref{intro:scale} gives
\[
 \ell_j=e^{-t_j\max_M u_j}=a_j^{-1/2}\to0,\qquad
 q_j(y)=u_j(z_j)-u_j(\ell_j y)=(\mathcal T\varphi_j)(\ell_j y).
\]
Since $\ell_j^2a_j=1$, $q_j$ satisfies \eqref{inner:scaled}
with $2-\delta_j/k=2t_j$. The local estimates in the proof
of Lemma~\ref{lem:peak-limit} still apply, since the functions
$s\mapsto e^{-2t_js}$ are uniformly bounded in $C^2([0,\infty))$
even if $t_j\to0$.
As in Lemma~\ref{lem:peak-limit}, a subsequence of
$e^{-(n-2)q_j/2}$ converges locally smoothly to $V_\infty$,
which satisfies \eqref{inner:liouville-equation}
with $\delta=2k(1-t_\infty)$ and $-\Delta_I V_\infty>0$.
Since $V_\infty$ is nonconstant, the classification of Li and
Li~\cite[Theorem~1.3]{lili}, valid also for $p=1$, gives
\[
 p=\frac{n+2}{n-2}-\frac{4(1-t_\infty)}{n-2}
   =1+\frac{4t_\infty}{n-2}
   =\frac{n+2}{n-2}.
\]
Hence $t_\infty=1$ and $\delta_j\le k$ for large $j$,
contradicting \eqref{continuation:height}.

This proves the required bound. Schaefer's theorem now gives
a fixed point $q$ of $\mathcal T$. Taking $t=1$ in \eqref{continuation:shift},
we obtain a smooth admissible solution $u=\frac12\log a-q$
of \eqref{peak-eq} with $\delta=0$.

For any sequence of admissible solutions at $\delta=0$,
\eqref{continuation:height} and \eqref{continuation:regularity}
give a smoothly convergent subsequence. Uniform separation from
$\partial\Gamma_k$ preserves admissibility, so the limit is again
a solution. This proves compactness for $F_k=1$.

By \eqref{intro:Fk} and \eqref{intro:normalization}, the rescaling
$g\mapsto\binom nk^{1/k}g$ maps this nonempty compact set
homeomorphically onto the solution set of $\sigma_k=1$,
since every such solution is admissible by the argument after
Theorem~\ref{main}.
\end{proof}

\clearpage
\appendix
\section{Proof of Theorem~\ref{dim:positivity}}\label{app:algebra}

Our goal is to reduce \eqref{dim:positive-sum} to the two
inequalities in \eqref{dim:matrix-entry} for polynomials in one
variable. Most terms follow from the first inequality by
completing squares. Only radial multiples of quadratic matrices
require the second. We prove both in Section~\ref{sec:additional-dimensions}
using matrices of order at most five.

\subsection{A formula for the quadratic form}

Take $H$ and $f$ as in Theorem~\ref{dim:positivity}. In this appendix
$m$ denotes the largest allowed degree of $H$, namely
\begin{equation}\label{app:degree}
 m:=\min\left\{\left\lfloor\frac{n-2k}{2}\right\rfloor,
                      \left\lfloor\frac{n-5}{2}\right\rfloor\right\}.
\end{equation}
We may assume $m\ge2$, so $n\ge9$. All derivatives are Euclidean
and all matrix fields are symmetric. As in Section~\ref{sec:dimension-certificate},
$t=|y|$ and $\mathcal X=t\partial_t$. Write
\[
 z:=t^2/2,\qquad B=1+z,\qquad \Phi=(z-1)/B,\qquad
 p:=n-1,\qquad c:=n-2 .
\]
We use $H:K=\sum_{i,j}H_{ij}K_{ij}$. To separate the terms in
\eqref{dim:T} that depend on $H$, put
\begin{align}
 R(H)&:=\partial_i\partial_jH_{ij},\qquad
 (\operatorname{div}H)_j:=\partial_iH_{ij},\label{app:div}\\
 2A(H)_{ij}&:=\partial_i\partial_aH_{aj}+
              \partial_j\partial_aH_{ai}-\Delta H_{ij},\qquad
 S(H):=\frac Bc A(H)+\frac12\mathcal X H .\label{app:A}
\end{align}
Then \eqref{dim:solve-f} and \eqref{dim:T} give
\begin{align}
 n(\mathcal X-1)(Bf)-B\Delta(Bf)&=\frac{B^2}{2p}R(H),
 \qquad f(0)=0,\quad Df(0)=0,\label{app:u}\\
 T/B&=(S(H)+D^2(Bf))^\circ .\label{app:T}
\end{align}
Here $M^\circ=M-(\tr M)I/n$.

Let $\langle\,\cdot\,\rangle$ denote the average over $y=t\theta$
with respect to the unit sphere, and write $\|K\|_2^2=\langle|K|^2\rangle$.
For a function of $z$, let $[\,\cdot\,]_n$ denote its average
with respect to $B^{1-n}\,\dd y$. In polar coordinates,
\begin{equation}\label{app:mu}
 [a]_n=\int_0^\infty a(z)\,\dd\nu_n,\qquad
 \dd\nu_n=\frac{z^{n/2-1}(1+z)^{1-n}\,\dd z}
               {\int_0^\infty z^{n/2-1}(1+z)^{1-n}\,\dd z}.
\end{equation}
By \eqref{dim:moment}, the sum in \eqref{dim:positive-sum} has the
same sign as
\begin{equation}\label{app:goal}
 \mathcal Q(H):=
 \frac{\int_{\mathbb R^n}B^{-n-3}P_{H,f}\,\dd y}
      {\int_{\mathbb R^n}B^{1-n}\,\dd y}.
\end{equation}

We integrate by parts so that the term involving $f$ vanishes
whenever the double divergence $R(H)$ in \eqref{app:div} is zero.
We claim that
\begin{equation}\label{app:polynomial}
 \begin{aligned}
 \mathcal Q(H)
 &=\left[(z-1)\left(\frac14\|DH\|_2^2
             -\frac12\|\operatorname{div}H\|_2^2\right)
                     +\langle Bf(\mathcal X+2)R(H)\rangle\right]_n\\
 &\quad +(k-1)\left[(z-1)
       \left(\|S(H)\|_2^2-\frac{nB^2}{4pc^2}\|R(H)\|_2^2\right)\right]_n .
 \end{aligned}
\end{equation}
In the proof write $R=R(H)$, $S=S(H)$ and integrate over
$\mathbb R^n$ with respect to $\dd y$.

\smallskip
\noindent\textit{The terms involving $f$ and $Df$.}
Dividing \eqref{app:u} by $-B^n$ gives
\[
 \operatorname{div}(B^{2-n}Df)+2nB^{-n}f=-\frac{B^{2-n}}{2p}R .
\]
To check the first line of \eqref{app:polynomial}, integrate the
term containing $\mathcal XR$ by parts. Using
$\operatorname{div}(B^{2-n}y)=(2-c\Phi)B^{2-n}$ gives
\begin{align*}
 \frac1{2p}\int B^{2-n}f(\mathcal X+2)R
 &=\int(\mathcal Xf-c\Phi f)
       \big(\operatorname{div}(B^{2-n}Df)+2nB^{-n}f\big)\\
 &=\int B^{2-n}\big((c\Phi-1)|Df|^2-\tfrac12\mathcal X(|Df|^2)\big)\\
 &\quad+\int B^{-n}\big((n+c)\mathcal X(f^2)-2nc\Phi f^2\big)\\
 &=\frac12\int\Phi B^{-n}\big(cB^2|Df|^2+4nf^2\big).
\end{align*}
The second equality uses $B^2D\Phi=2y$ and
$Df\cdot D(\mathcal Xf)=|Df|^2+\mathcal X(|Df|^2)/2$.
For the last equality we also used
$\operatorname{div}(B^{-n}y)=-n\Phi B^{-n}$.
Multiplying by $2p$ recovers the contribution of the last
two terms of \eqref{dim:raw} to the numerator in \eqref{app:goal}.

\smallskip
\noindent\textit{The term involving $D^2(Bf)$.}
By \eqref{app:T}, the difference of the squares is
\[
 |T/B|^2-|S^\circ|^2=M:D^2(Bf),\qquad M:=T/B+S^\circ .
\]
To integrate by parts, we compute the weighted divergence of $M$.
By \eqref{app:A},
\begin{equation}\label{app:div-A}
 2\operatorname{div}A(H)=DR,\qquad
 2A(H)y=\operatorname{div}(\mathcal X H),\qquad \tr S=BR/c .
\end{equation}
Indeed $Hy=0$ and $\tr H=0$ give
$y\cdot\operatorname{div}H=0$ and $(\Delta H)y=-2\operatorname{div}H$.
Thus $2A(H)y=(\mathcal X+1)\operatorname{div}H$.
By \eqref{app:div-A} and $(\mathcal X H)y=0$, the two terms containing $A(H)y$
cancel in $\operatorname{div}(B^{1-n}S)$, giving $B^{2-n}DR/(2c)$.
Subtracting the trace and using \eqref{app:u}, we obtain
\begin{align*}
 \operatorname{div}(B^{1-n}S^\circ)&=\frac{B^{-n}}{2n}D(B^2R),\\
 \operatorname{div}\big(B^{1-n}(D^2(Bf))^\circ\big)
 &=\frac pn B^{-n}D\big(B\Delta(Bf)-n(\mathcal X-1)(Bf)\big)
 =-\frac{B^{-n}}{2n}D(B^2R).
\end{align*}
Thus $\operatorname{div}(B^{1-n}T/B)=0$ and
$\operatorname{div}(B^{1-n}M)=B^{-n}D(B^2R)/(2n)$.

Integrating by parts and using $D(z-1)=y$ gives
\begin{align*}
 \int(z-1)B^{1-n}M:D^2(Bf)
 &=-\int\operatorname{div}(B^{1-n}M)
      \cdot\big((z-1)D(Bf)-Bf\,y\big)\\
 &=-\frac1{2n}\int B^{-n}D(B^2R)\cdot\big((z-1)D(Bf)-Bf\,y\big)\\
 &=-\frac1{4np}\int(z-1)B^{3-n}R^2 .
\end{align*}
In the first equality we used $\tr M=0$ to write
$-\int B^{1-n}My\cdot D(Bf)=\int Bf\,y\cdot\operatorname{div}(B^{1-n}M)$.
The last equality follows from \eqref{app:u} and
\[
 \operatorname{div}\big(B^{-n}((z-1)D(Bf)-Bf\,y)\big)
 =(z-1)B^{-n-1}\big(B\Delta(Bf)-n(\mathcal X-1)(Bf)\big).
\]
Now $|S^\circ|^2=|S|^2-B^2R^2/(nc^2)$ and
$1/(nc^2)+1/(4np)=n/(4pc^2)$, proving \eqref{app:polynomial}.
All integrations by parts can first be made on $t<\rho$.
Since $\deg(Bf)\le m+2$, $\deg R\le m-2$ and
$\deg S\le m$, the boundary terms are
$O(\rho^{2m+4-n})=o(1)$ as $\rho\to\infty$.

\subsection{Separation of the angular variables}\label{app:moments}

We first identify the terms in $H$ that contribute to $R(H)$
and hence to $Bf$. For related decompositions of trace-free
symmetric tensors on the sphere, see Homma and
Tomihisa~\cite[Sections~4--5]{ht}.
For polynomial tensors in compactness arguments, see \cite{kms,gkw}.

Write $\theta=y/t$. If $Y=Y(\theta)$ is a spherical harmonic of
degree $L$, then $t^LY$ is a homogeneous harmonic polynomial.
We extend $Y$ constantly along rays. The product rule gives
\begin{align}
 \Delta(t^Lz^jY)
 &=j(n+2L+2j-2)t^L z^{j-1}Y,\label{app:laplace}\\
 \big(n(\mathcal X-1)-B\Delta\big)(t^Lz^jY)
 &=t^L Y\big((n-2j)(L+j-1)z^j\notag\\
 &\hspace{24mm}{}-j(n+2L+2j-2)z^{j-1}\big).\label{app:triangular}
\end{align}
For $j=0$ the terms in $z^{j-1}$ are omitted. Every polynomial
is a sum of such terms. Indeed, for each homogeneous part,
decompose its Laplacian by induction on the degree. By
\eqref{app:laplace} each resulting term has a polynomial
preimage of the same angular type. Subtracting these preimages
leaves a harmonic polynomial. Harmonics of distinct degrees
are orthogonal by integration by parts on the unit ball, since
their normal derivatives are their degrees times their values.
Choose an orthonormal basis in each degree.

For a tangential vector field $V$, that is, $V\cdot y=0$, we have
\begin{equation}\label{app:parts}
 \langle v\operatorname{div}V\rangle=-\langle Dv\cdot V\rangle .
\end{equation}
This follows by applying the divergence theorem to $vV$ between
any two concentric spheres. In particular $\operatorname{div}H$
is tangential since $y_j\partial_iH_{ij}=-\tr H=0$. Thus
\begin{equation}\label{app:twice}
 \langle v R(H)\rangle=\langle H:D^2v\rangle .
\end{equation}
Taking $v=1,y_1,\ldots,y_n$ shows that $R(H)$ contains only
harmonics of degrees $L\ge2$. On each such harmonic the
coefficient $(n-2j)(L+j-1)$ in \eqref{app:triangular} is positive
for $L+2j\le m+2$. Matching powers of $z$ from the
highest down determines $Bf$ linearly in $H$. Since $L\ge2$, both
conditions in \eqref{app:u} hold at zero. In the kernel the highest
power for each harmonic must have
$(L,j)=(0,1)$ or $(1,0)$, so the kernel is spanned by
$z-1,y_1,\ldots,y_n$. The conditions at zero give uniqueness.

\smallskip
\noindent\textit{The scalar part.}
For each basis element $Y$ of degree $L\ge2$, put
\[
 \lambda:=\frac{L(L+c)}p,\qquad
 \Pi:=I-\theta\otimes\theta .
\]
Since $t^2\Delta Y=-p\lambda Y$, the matrix
\begin{equation}\label{app:theta}
 \Theta_Y:=t^2D^2Y+y\otimes DY+DY\otimes y+\lambda Y\Pi
\end{equation}
has zero trace. It is tangential since $D^2Y\,y=-DY$.
Also $t^{L+2}\Theta_Y$
is a polynomial, as seen by writing $Y=t^{-L}(t^LY)$.

Direct differentiation gives
\begin{equation}\label{app:theta-div}
 \operatorname{div}\Theta_Y=-c(\lambda-1)DY,\qquad
 t^2 R(\Theta_Y)=c_LY,\qquad c_L:=cp\lambda(\lambda-1).
\end{equation}
Indeed, the divergences of $t^2D^2Y$ and $y\otimes DY+DY\otimes y$
are $-(p\lambda+2)DY+2p\lambda Yy/t^2$ and $nDY-p\lambda Yy/t^2$,
respectively. The remaining term uses
$\operatorname{div}(Y\Pi)=DY-pYy/t^2$.
By \eqref{app:twice}, every tangential trace-free symmetric $H$ satisfies
\begin{equation}\label{app:scalar-adjoint}
 \langle H:\Theta_Y\rangle=t^2\langle YR(H)\rangle .
\end{equation}
Taking $H=\Theta_Y$ or $H=\Theta_{Y'}$ for a different basis
element $Y'$ gives $\|\Theta_Y\|_2^2=c_L$ and
$\langle\Theta_{Y'}:\Theta_Y\rangle=0$. For a radial $F$,
$R(F\Theta_Y)=F R(\Theta_Y)$ by tangency of both $\Theta_Y$
and its divergence. Hence the projection of $H$ onto these
matrices has the same double divergence as $H$. For each $Y$
the coefficient is $F_Y(t):=t^2\langle YR(H)\rangle(t)/c_L$.
Thus the scalar part is a sum of terms of the form
\begin{equation}\label{app:scalar-degrees}
 F_Y(t)\Theta_Y=t^L P(z)\Theta_Y,\qquad
 P\in\operatorname{span}\{z,\ldots,z^{\lfloor(m-L)/2\rfloor}\},
 \quad 2\le L\le m-2 .
\end{equation}
In fact $R(H_d)$ has degree $d-2$, so \eqref{app:laplace}
and \eqref{app:scalar-adjoint} allow only $d=L+2,L+4,\ldots$.

\subsection{Orthogonal decomposition of the quadratic form}

Subtracting the scalar terms in \eqref{app:scalar-degrees} leaves
a matrix with zero double divergence. We separate its radial
multiples of quadratic matrices, since only these can give a
linear term in $DH$. For the remaining terms we need only the
sign of the angular eigenvalues.

Let $K=K(\theta)$ be tangential and trace-free. Extend it constantly
along rays. For a radial function $F$, the product rule in
\eqref{app:A} gives
\begin{equation}\label{dim:product-Ric}
 \begin{aligned}
 \frac{2ct^2}{B}S(FK)
 &=2t^2 FA(K)-(\mathcal X^2F-c\Phi\mathcal XF)K\\
 &\quad+(\mathcal XF)(y\otimes\operatorname{div}K+
                            \operatorname{div}K\otimes y).
 \end{aligned}
\end{equation}
Indeed, $\operatorname{div}(FK)=F\operatorname{div}K$,
$t^2\Delta F=\mathcal X^2F+c\mathcal XF$ and $t^2/B=1+\Phi$.
The first line is tangential by \eqref{app:div-A}. For two such
matrices $K,Z$, integration by parts using \eqref{app:parts} gives
\begin{equation}\label{app:angular-energy}
 \langle K:2t^2 A(Z)\rangle
 =t^2\langle DK:DZ-2\operatorname{div}K\cdot\operatorname{div}Z\rangle ,
\end{equation}
since $DZ_{ij}$ is tangential. Taking $Z=K$ and adding the radial
derivative gives
\begin{equation}\label{dim:product-energy}
 t^2\langle|D(FK)|^2-2|\operatorname{div}(FK)|^2\rangle
 =(\mathcal XF)^2\|K\|_2^2+F^2\langle K:2t^2 A(K)\rangle .
\end{equation}

\smallskip\noindent
\textit{The sign of the eigenvalues.}
Consider the span of all $K=t^{-d}H_d$ with $2\le d\le m$,
where $H_d$ is a homogeneous matrix polynomial of degree $d$
satisfying
\[
 H_dy=0,\qquad \tr H_d=0,\qquad R(H_d)=0 .
\]
For such $K$ we have $R(K)=0$. By \eqref{app:div-A},
$2t^2A(K)$ is tangential, trace-free and divergence-free.
Moreover, \eqref{dim:product-Ric} with $F=t^d$ gives
\[
 t^d\,2t^2 A(K)=2t^2A(H_d)+d(d+c)H_d
 -d(y\otimes\operatorname{div}H_d+\operatorname{div}H_d\otimes y).
\]
Thus $K\mapsto 2t^2 A(K)$ preserves this finite-dimensional space.
It is symmetric by \eqref{app:angular-energy}. If $2t^2A(K)=\mu K$
with $\mu\ne0$, then $\operatorname{div}K=0$ and
\[
 \mu\|K\|_2^2=t^2\|DK\|_2^2\ge0
\]
by the same identity.

For $d=2$ we have $\operatorname{div}H_2=Cy$ for a constant
matrix $C$. Since $y\cdot Cy=0$, $C$ is skew-symmetric.
Since $(\Delta H_2)y=-2Cy$, it is also symmetric. Thus
$\operatorname{div}H_2=0$ and $\Delta H_2=0$. In particular,
\[
 K=t^{-2}H_2\quad\Longrightarrow\quad
 2t^2A(K)=-t^2\Delta K=2nK .
\]
Choose an orthonormal basis of the quadratic terms on the sphere
and extend it to an orthonormal eigenbasis. Each basis element
can be taken even or odd since the operator preserves parity.

This gives the decomposition
\begin{equation}\label{app:split-H}
 H=G+\sum_\alpha K_\alpha(y)P_\alpha(z)+\sum_Y F_Y(t)\Theta_Y .
\end{equation}
Here the $K_\alpha$ are the quadratic matrices just described and
$2\deg P_\alpha+2\le m$. For the remaining eigenvectors $Z_i$
we write the eigenvalues as $-(c-1)\lambda_i$ to agree with
\eqref{dim:action-Y} below. Then
\begin{equation}\label{app:remainder}
 G=\sum_i F_i(t)Z_i(\theta),\qquad
 2t^2A(Z_i)=-(c-1)\lambda_i Z_i,\qquad \lambda_i\le0 .
\end{equation}
Since $H_d(t\theta)=t^d H_d(\theta)$, only basis elements of
parity $(-1)^d$ occur in $H_d$. Thus each $F_i$ contains powers
of a single parity, from $3$ to $m$. By subtraction in
\eqref{app:split-H}, $G$ is a polynomial with $R(G)=0$.

\smallskip\noindent
\textit{Orthogonality in the quadratic form.}
For the scalar terms we need
\begin{equation}\label{dim:action-Y}
 2t^2 A(\Theta_Y)=-(c-1)\lambda\Theta_Y+\frac{2c_L}p Y\Pi .
\end{equation}
For any tangential trace-free angular $K$, set $E=2t^2 A(K)$.
By \eqref{app:div-A}, $Ey=0$, $\tr E=2t^2 R(K)$ and
$\operatorname{div}E=t^2 DR(K)$. At $t=1$,
\eqref{app:angular-energy}, \eqref{app:theta} and \eqref{app:parts} give
\begin{align*}
 \langle K:2t^2 A(\Theta_Y)\rangle
 &=\langle E:\Theta_Y\rangle\\
 &=-\langle DR(K)\cdot DY\rangle+2\lambda\langle R(K)Y\rangle\\
 &=-(c-1)\lambda\langle K:\Theta_Y\rangle .
\end{align*}
The last equality uses $\Delta Y=-p\lambda Y$ at $t=1$ and
\eqref{app:scalar-adjoint}. This determines the tangential
trace-free part. The trace is $2c_L Y$ by \eqref{app:theta-div},
which proves \eqref{dim:action-Y}.

The choice of eigenbasis and \eqref{dim:action-Y} give orthogonality
in \eqref{dim:product-energy} and in the tangential part of
\eqref{dim:product-Ric}. The mixed terms vanish for $K_\alpha$.
For $G$ and the scalar terms, \eqref{app:parts} gives
\[
 \langle\operatorname{div}Z_i\cdot DY\rangle=-\langle R(Z_i)Y\rangle=0,
 \qquad t^2\langle DY\cdot DY'\rangle=p\lambda\langle YY'\rangle=0
 \quad(Y'\ne Y).
\]
Only scalar terms contribute to $R(H)$ and $Bf$, and distinct
harmonics remain orthogonal by \eqref{app:triangular}. Thus
\begin{equation}\label{dim:form-split}
 \mathcal Q(H)=\mathcal Q(G)+
  \sum_\alpha\mathcal Q(K_\alpha P_\alpha)+\sum_Y \mathcal Q(F_Y\Theta_Y).
\end{equation}

\subsection{Weighted integrals of squares}\label{sec:common-sign}

The factor $z-1$ in \eqref{app:polynomial} changes sign.
We shall prove in Section~\ref{sec:additional-dimensions} that
\begin{equation}\label{dim:W}
 [(z-1)z^2 P^2]_n>0
 \qquad\text{for }P\ne0,\quad 2\deg P+2\le m .
\end{equation}
Here and below $P$ is a polynomial in $z$. We explain how this
one inequality applies to the different terms of \eqref{dim:form-split}.

Let $E=\sum_{j=2}^{m}t^j E_j(\theta)\ne0$, with scalar,
vector or matrix coefficients. Suppose its even and odd powers
are orthogonal on the sphere. Then
\begin{equation}\label{eq:square-test}
 [(z-1)\|E\|_2^2]_n>0 .
\end{equation}
Indeed, write $E=t^2P(z)+t^3Q(z)$ with angular coefficients.
Both satisfy the degree bound in \eqref{dim:W}. Since $(z-1)z^3\ge(z-1)z^2$,
\[
 (z-1)\|E\|_2^2\ge
 4(z-1)z^2\big(\|P\|_2^2+2\|Q\|_2^2\big).
\]
Apply \eqref{dim:W} to each component and average over
the sphere. If the powers start at $j=3$, we also have
\begin{equation}\label{dim:vector-square}
 \left[(z-1)\frac{B^2}{t^4}\|E\|_2^2\right]_n>0 .
\end{equation}
Indeed, by \eqref{app:mu}, $(B^2/t^2)\,\dd\nu_n$ is a positive
multiple of $\dd\nu_{n-2}$. Since $m\ge3$, we have
$2k<n-2\le N(k)$. Replacing $n$ by $n-2$ in \eqref{app:degree}
lowers $m$ by one. Apply \eqref{eq:square-test} to $E/t$, with
powers from $2$ to $m-1$, using this new radial measure and the
same angular average.

We next complete a square that occurs in both $S(G)$ and
$S(F_Y\Theta_Y)$ in \eqref{dim:product-Ric}. Put
\[
 \dd\eta:=\frac{B^3}{t^4}\,\dd\nu_n,\qquad
 \Phi\,\dd\eta=(z-1)\frac{B^2}{t^4}\,\dd\nu_n .
\]
For a sum $F$ of powers $t^j$, $3\le j\le m$, and any
constant $\lambda$, we claim that
\begin{equation}\label{app:one-square}
 \begin{aligned}
 &\int\Phi\Big\{\big(\mathcal X^2F+(c-1)\lambda F-c\Phi\mathcal XF\big)^2\\
 &\hspace{24mm}{}+2c(\lambda-1)(\mathcal XF)^2
                      -(c-2)c\lambda(\lambda-1)F^2\Big\}\,\dd\eta\\
 &\qquad=\int\Phi\big(\mathcal X^2F-\lambda F\big)^2\,\dd\eta .
 \end{aligned}
\end{equation}
Indeed, $\dd\eta$ is proportional to $(t/B)^{c-2}\dd t/t$.
Since $\mathcal X\Phi=1-\Phi^2$, expansion shows that the
difference of the integrands, including the factor $\Phi$, is
\[
 c\big((c-2)\Phi-\mathcal X\big)
 \Big(\Phi^2(\mathcal XF)^2+\lambda\big(F^2-2\Phi F\mathcal XF\big)\Big).
\]
Its integral vanishes by parts, since
$\mathcal X(t/B)^{c-2}=-(c-2)\Phi(t/B)^{c-2}$. The boundary
terms vanish because $F=O(t^3)$ at zero and $2m<c-2$.

\subsection{The terms with zero double divergence}\label{sec:zero-double}

Here $R(H)=0$, so $f=0$ by \eqref{app:u} and
Section~\ref{app:moments}. We consider the first two terms in
\eqref{dim:form-split}.

\smallskip\noindent
\textit{The terms of order at least three.}
For $G$ in \eqref{app:remainder}, \eqref{dim:product-energy} gives
\[
 \|DG\|_2^2-2\|\operatorname{div}G\|_2^2
 =\sum_i\left((\partial_t F_i)^2-(c-1)\lambda_i(F_i/t)^2\right).
\]
Since $\lambda_i\le0$ and both $\partial_t F_i$ and $F_i/t$ start
at order $t^2$, \eqref{eq:square-test} gives strict positivity
in the first line of \eqref{app:polynomial} if $G\ne0$.

To estimate $\|S(G)\|_2^2$, note that the tangential and mixed
parts of \eqref{dim:product-Ric} are orthogonal. Since
$y\cdot\operatorname{div}(\mathcal XG)=0$, we obtain
\begin{align*}
 \frac{4c^2t^4}{B^2}\|S(G)\|_2^2
 &=\sum_i\big(\mathcal X^2F_i+(c-1)\lambda_iF_i
                                  -c\Phi\mathcal XF_i\big)^2\\
 &\quad+2\|t\operatorname{div}(\mathcal XG)\|_2^2 .
\end{align*}
The last term contributes a nonnegative integral by
\eqref{dim:vector-square}, since the even and odd powers are
orthogonal by parity. Under integration against $\Phi\,\dd\eta$,
\eqref{app:one-square} replaces each square in the sum by
\[
 (\mathcal X^2F_i-\lambda_iF_i)^2
 +2c(1-\lambda_i)(\mathcal XF_i)^2
 +c(c-2)\lambda_i(\lambda_i-1)F_i^2 .
\]
All coefficients are nonnegative and the powers in each square
start at order $t^3$. Thus \eqref{dim:vector-square} gives
$[(z-1)\|S(G)\|_2^2]_n\ge0$.

\smallskip\noindent
\textit{The quadratic case.}
Take a nonzero term $H=K(y)P(z)$ from the quadratic part of
\eqref{app:split-H}. Then $2\deg P+2\le m$, $Ky=0$ and
$\operatorname{div}K=0$. By \eqref{app:A},
\begin{equation}\label{dim:T-AP}
 \operatorname{div}H=0,\qquad
 2cB^{1-n}S(H)=-B^{2-n}\Delta H+cB^{1-n}\mathcal XH
              =-\operatorname{div}(B^{2-n}DH).
\end{equation}
Put $b:=n/2-3$ and $a:=b+4$, so $c=a+b$. The factor $|K|^2$
is homogeneous of degree four. It is therefore convenient to use
the average
\begin{equation}\label{dim:normalized-moment}
 [P]:=\frac{[z^2P]_n}{[z^2]_n}
      =\int_0^\infty P(z)w(z)\,\dd z,\qquad
 w(z)=\frac{z^a(1+z)^{-c-1}}{\int_0^\infty z^a(1+z)^{-c-1}\,\dd z}.
\end{equation}
By \eqref{dim:T-AP} and \eqref{app:laplace}, $S(KP)=K V(P)$,
where
\begin{equation}\label{dim:monomial-T}
 V(P):=P-\frac{(zBwP')'}{cw},\qquad
 V(z^i)=t_i z^i-\frac{i(a+i)}c z^{i-1},\qquad
 t_i:=1+\frac{i(b-i)}c .
\end{equation}
Indeed, $\Delta(Kz^i)=2i(a+i)Kz^{i-1}$ and
$\mathcal X(Kz^i)=2(i+1)Kz^i$, while $(zBw)'/w=a+1-(b-1)z$.

We claim that
\begin{equation}\label{tt:V-energy}
 \frac{\mathcal Q(KP)}{4[z^2]_n\|K(\theta)\|_2^2}
 =2[V(P)(zP)']+(k-1)[(z-1)V(P)^2].
\end{equation}
To compute the gradient term, multiply \eqref{dim:T-AP} by
$\mathcal XH$ and integrate by parts. Since
$\operatorname{div}(B^{2-n}y)=(2-c\Phi)B^{2-n}$, we obtain
\begin{align*}
 2c\int B^{1-n}S(H):\mathcal XH\,\dd y
 &=\int B^{2-n}\left(|DH|^2+\tfrac12\mathcal X(|DH|^2)\right)\dd y\\
 &=\frac c2\int (z-1)B^{1-n}|DH|^2\,\dd y .
\end{align*}
The boundary terms are $O(t^{2m+2-n})=o(1)$ at infinity.
Now $\mathcal XH=2K(zP)'$ and
$\langle|K(y)|^2\rangle=4z^2\|K(\theta)\|_2^2$, proving
\eqref{tt:V-energy}. We verify positivity in
Section~\ref{sec:additional-dimensions}.

\subsection{The scalar terms}\label{sec:scalar-blocks}

Fix a spherical harmonic $Y$ of degree $L\ge2$, with $\|Y\|_2=1$.
By \eqref{app:scalar-degrees} we may take
\[
 H=F(t)\Theta_Y,\qquad F=t^L P(z),\qquad
 P(0)=0,\quad P\ne0,\quad L+2\deg P\le m.
\]
Recall that $p\lambda=L(L+c)$ and $c_L=cp\lambda(\lambda-1)$.
By \eqref{app:theta-div},
\[
 R(H)=c_Lt^{-2}FY .
\]
We first treat the second line of \eqref{app:polynomial}, which
does not involve $f$.

\smallskip\noindent
\textit{The coefficient of $k-1$.}
By \eqref{dim:product-Ric}, \eqref{dim:action-Y} and
\eqref{app:theta-div},
\begin{align*}
 \frac{2ct^2}{B} S(H)
 &=-\big(\mathcal X^2 F+(c-1)\lambda F-c\Phi\mathcal XF\big)\Theta_Y\\
 &\quad+\frac{2c_L}{p}FY\Pi
    -c(\lambda-1)(\mathcal XF)(y\otimes DY+DY\otimes y).
\end{align*}
These three matrices are mutually orthogonal. Since
$\|\Theta_Y\|_2^2=c_L$, $|\Pi|^2=p$ and $\|tDY\|_2^2=p\lambda$,
\begin{align*}
 &\frac{4c^2t^4}{c_LB^2}\left(\|S(H)\|_2^2
      -\frac{nB^2}{4pc^2}\|R(H)\|_2^2\right)\\
 &\quad=\big(\mathcal X^2F+(c-1)\lambda F-c\Phi\mathcal XF\big)^2
   +2c(\lambda-1)(\mathcal XF)^2-(n-4)c\lambda(\lambda-1)F^2 .
\end{align*}
Here the coefficient of $F^2$ outside the square is
$(4-n)c_L/p$. Since $n-4=c-2$, \eqref{app:one-square} gives
\begin{equation}\label{app:scalar-square}
 \left[(z-1)\left(\|S(H)\|_2^2
      -\frac{nB^2}{4pc^2}\|R(H)\|_2^2\right)\right]_n
 =\frac{c_L}{4c^2}\int\Phi(\mathcal X^2 F-\lambda F)^2\,\dd\eta .
\end{equation}
The powers of $t$ in $\mathcal X^2F-\lambda F$ start at $L+2$.
Thus \eqref{dim:vector-square} gives nonnegativity in
\eqref{app:scalar-square}.

\smallskip\noindent
\textit{The part independent of $k$.}
By \eqref{app:triangular} we can write $f=g(t)Y$.
Put $\dd\sigma:=Bt^{-2}\dd\nu_n$. By
\eqref{dim:product-energy} and \eqref{dim:action-Y}, the first
line of \eqref{app:polynomial} equals
\begin{equation}\label{dim:scalar-F}
 \frac{c_L}{4}\int\Big\{\Phi\big((\mathcal XF)^2-(c-1)\lambda F^2\big)
                 +4g\mathcal XF\Big\}\,\dd\sigma .
\end{equation}
Indeed, $(\mathcal X+2)R(H)=c_Lt^{-2}(\mathcal XF)Y$ and $\langle Y^2\rangle=1$.

We will complete the square in $\mathcal XF$ using the equation
for $g$. By \eqref{app:u},
\begin{equation}\label{app:radial-g}
 n\frac{(\mathcal X-1)(Bg)}B
 =\frac{(\mathcal X^2+c\mathcal X-p\lambda)(Bg)}{t^2}
                         +\frac{Bc_L F}{2pt^2}.
\end{equation}
The factorization
\[
 \mathcal X^2+c\mathcal X-p\lambda
 =(\mathcal X+p)(\mathcal X-1)-p(\lambda-1)
\]
suggests setting
\[
 v:=\frac{2(\mathcal X-1)(Bg)}{(\lambda-1)B}
   =\frac{2(\mathcal X+\Phi)g}{\lambda-1}.
\]
Since $\mathcal XB/B=t^2/B=1+\Phi$, equation \eqref{app:radial-g}
becomes
\[
 \mathcal Xv=p(2g+\Phi v)-c\lambda F .
\]
Writing $2g=(2g+\Phi v)-\Phi v$ in \eqref{dim:scalar-F}
produces the cross term $-2\Phi v\mathcal XF$ in
$\Phi(\mathcal XF-v)^2$. To find the missing term $\Phi v^2$, put
\begin{equation}\label{app:scalar-link}
 \lambda U:=2g+\Phi v-\lambda F .
\end{equation}
Substitution of \eqref{app:scalar-link} gives the first identity
below, and differentiation gives the second,
\begin{equation}\label{app:scalar-U}
 \mathcal Xv=\lambda(F+pU),\qquad
 v=\mathcal XF+\mathcal XU-c\Phi U .
\end{equation}
Indeed, using $\mathcal X\Phi=1-\Phi^2$ gives
\[
 \mathcal X(2g+\Phi v)
 =\lambda v+\Phi(\mathcal Xv-2g-\Phi v)
 =\lambda(v+c\Phi U).
\]

To apply \eqref{eq:square-test} later, we check the powers of $t$
in $U$. By \eqref{app:triangular}, $Bg$ contains only the powers
$t^L,t^{L+2},\ldots$ up to degree $m+2$. The operator
$\mathcal X^2+c\mathcal X-p\lambda$ kills $t^L$ and
$F=O(t^{L+2})$. Thus \eqref{app:radial-g} shows that $v$ is
$t^L$ times a polynomial in $z$, of total degree at most $m$ in $t$.
By \eqref{app:scalar-U} the same holds for $U$ and $\Phi U$.
Since $z-1$ and $B=z+1$ are coprime, we have
\begin{equation}\label{app:scalar-degree}
 U=t^LBQ(z),\qquad L+2+2\deg Q\le m .
\end{equation}
Moreover $U\ne0$, for otherwise \eqref{app:scalar-U} gives
$\mathcal X^2F=\lambda F$, whereas $j^2>\lambda$ for every
power $t^j$ in $F$.

Since $\dd\sigma$ is proportional to $(t/B)^c\dd t/t$,
\[
 \int\mathcal X(ab)\,\dd\sigma=c\int\Phi ab\,\dd\sigma .
\]
Here $ab$ is bounded at zero and $O(t^{2m})$ at infinity, with
$2m<c$. Multiplying the first identity in \eqref{app:scalar-U} by
$v$ and using the second gives
\begin{align*}
 \frac c2\int\Phi v^2\,\dd\sigma
 &=\int v\mathcal Xv\,\dd\sigma\\
 &=\lambda\int(\mathcal XF+\mathcal XU-c\Phi U)(F+pU)\,\dd\sigma\\
 &=\frac{c\lambda}2\int\big(\Phi(F^2-pU^2)+2U\mathcal XF\big)\,\dd\sigma .
\end{align*}
In the last line we used
$\int F(\mathcal XU-c\Phi U)\,\dd\sigma=-\int U\mathcal XF\,\dd\sigma$.
Using \eqref{app:scalar-link} and
$2\int F\mathcal XF\,\dd\sigma=c\int\Phi F^2\,\dd\sigma$,
we now obtain
\begin{align*}
 &\int\Big\{\Phi\big((\mathcal XF)^2-(c-1)\lambda F^2\big)
                      +4g\mathcal XF\Big\}\,\dd\sigma\\
 &\quad=\int\Phi\big((\mathcal XF-v)^2+p\lambda U^2\big)\,\dd\sigma\\
 &\quad=\int\Phi\big((\mathcal XU-c\Phi U)^2+p\lambda U^2\big)\,\dd\sigma .
\end{align*}

When $L=2$, $U/t$ may contain a linear term. To cancel it
we replace $\mathcal XU-c\Phi U$ by $\mathcal XU+L\Phi U$.
The difference of the squares is
\[
 (c+L)\big(-\Phi\mathcal X(U^2)+(c-L)\Phi^2 U^2\big).
\]
Integrating by parts with $\mathcal X\Phi=1-\Phi^2$ and
$p\lambda=L(c+L)$ gives
\begin{align*}
 &\int\Phi\big((\mathcal XU-c\Phi U)^2+p\lambda U^2\big)\,\dd\sigma\\
 &\quad=\int\Phi\big((\mathcal XU+L\Phi U)^2
              +(L+2)(c+L)(1-\Phi^2)U^2\big)\,\dd\sigma .
\end{align*}
Now $\Phi\,\dd\sigma=(z-1)t^{-2}\dd\nu_n$ and by \eqref{app:scalar-degree},
\[
 \frac{\mathcal XU+L\Phi U}{t}
   =t^{L+1}\big((L+1)Q+BQ'\big),\qquad
 \frac{1-\Phi^2}{t^2}U^2=2t^{2L}Q^2 .
\]
In each square the polynomial has powers between $2$ and $m$
of the same parity. Since $Q\ne0$, \eqref{eq:square-test} gives
strict positivity in \eqref{dim:scalar-F}.

\subsection{The two moment matrices}\label{sec:additional-dimensions}

It remains to prove \eqref{dim:W} and the positivity of
\eqref{tt:V-energy}. With the average in \eqref{dim:normalized-moment}
we must therefore show that both forms below are positive for
$P\ne0$ and $2\deg P+2\le m$,
\begin{equation}\label{dim:matrix-entry}
 [(z-1)P^2],\qquad 2[V(P)(zP)']+(k-1)[(z-1)V(P)^2] .
\end{equation}
For fixed $n$, let $k_0$ be the least $k\ge2$ such that $n\le N(k)$.
At $k=k_0$ the largest allowed degree of $P$ is
$r=\lfloor(m-2)/2\rfloor$. By \eqref{intro:threshold} and \eqref{app:degree},
\begin{equation}\label{dim:cutoff}
 \begin{array}{c|ccccc}
 n&9\text{--}26&27\text{--}28&29\text{--}34&35\text{--}62&\ge63\\ \hline
 k_0&2&\lceil(n-19)/2\rceil&\lceil(n-15)/2\rceil&
       \lceil(n-11)/2\rceil&\lceil(n-7)/2\rceil\\
 r&\lfloor(n-9)/4\rfloor&3&2&1&0
 \end{array}
\end{equation}
For example, when $35\le n\le62$, $n-2k_0$ is $10$ or $11$,
so $m=5$ and $r=1$.
Since $m$ cannot increase with $k$, we first prove positivity of
the first form through degree $r$. As $\deg V(P)\le\deg P$,
this makes the second form increasing in $k$. It therefore
suffices to check the second form at $k_0$ through degree $r$.

We use the following elementary test. Let $M$ be symmetric with
$M_{ij}\le0$ for $i\ne j$. For $x_i>0$ and $v_i=x_i u_i$,
\begin{equation}\label{dim:row-test}
 v^{\mathsf T}Mv=\sum_i x_i(Mx)_i u_i^2
     +\sum_{i<j}(-M_{ij})x_ix_j(u_i-u_j)^2 .
\end{equation}
Thus $Mx>0$ componentwise implies $M>0$. If $M_{i,i+1}<0$ for all
$i<r$, it suffices that $Mx\ge0$ with one strict inequality.
Indeed, equality forces all $u_i$ to be equal and then zero.

\smallskip\noindent
\textit{A basis for both matrices.}
We choose eigenvectors of $V$ so that multiplication by $z-1$
has a tridiagonal matrix. Recall from \eqref{dim:normalized-moment}
that $b=n/2-3$, $a=b+4$ and $c=a+b$. By \eqref{dim:cutoff},
$b>2r+1$.
For $0\le i\le r+1$, set
\[
 \pi_i(z):=\frac{1}{\binom ci}\sum_{j=0}^i(-1)^j
      \binom{b-i}j\binom{a+i}{i-j}z^j .
\]
Here $\binom{\alpha}{j}=\alpha(\alpha-1)\cdots(\alpha-j+1)/j!$
for $j\ge1$ and $\binom{\alpha}{0}=1$. The ratio of consecutive
coefficients of $\pi_i$, from degree $j$ to $j+1$, is
\[
 -\frac{(i-j)(b-i-j)}{(j+1)(a+j+1)} .
\]
Thus \eqref{dim:monomial-T} gives $V(\pi_i)=t_i\pi_i$.
The binomial formula gives $\pi_i(-1)=1$. For $i<j\le r+1$,
$t_j-t_i=(j-i)(b-i-j)/c>0$. As $z(1+z)w\pi_i\pi_j'$
vanishes at zero and is $O(z^{i+j-b})$ at infinity,
integration by parts gives
\[
 (t_j-t_i)[\pi_i\pi_j]=[\pi_i V(\pi_j)-\pi_j V(\pi_i)]=0 .
\]
In particular, $[\pi_{r+1}^2]$ is never needed.

Set $d_i:=b-2i$ and $\pi_{-1}=0$. For $0\le i\le r$ we have
\begin{align}
 (z-1)\pi_i&=-A_i\pi_{i+1}+(A_i+B_i-2)\pi_i-B_i\pi_{i-1},
       \label{dim:three-terms}\\
 A_i&:=\frac{(b-i)(c-i)}{d_i(d_i-1)},\qquad
 B_i:=\frac{i(a+i)}{d_i(d_i+1)},\qquad
 \frac{[\pi_i^2]}{[\pi_{i-1}^2]}=\frac{B_i}{A_{i-1}}\quad(i\ge1).
       \label{tt:ratios}
\end{align}
Indeed, $[(z-1)\pi_i\pi_j]=0$ for $j\le i-2$ by orthogonality.
The ratio of the leading coefficients of $\pi_i$ and $\pi_{i+1}$
is $-A_i$. In $\pi_i$ the ratio of the next coefficient to the
leading one is $-i(a+i)/(d_i+1)$. Comparing the coefficients of
$z^i$ and evaluating at $-1$ gives the other two coefficients.
The formula for $[\pi_i^2]/[\pi_{i-1}^2]$ follows by pairing consecutive
polynomials in \eqref{dim:three-terms}.

\smallskip\noindent
\textit{The first form.}
The matrix $\big([(z-1)\pi_i\pi_j]\big)_{0\le i,j\le r}$ is tridiagonal
with negative adjacent entries. Taking $x_i=\pi_i(1)/[\pi_i^2]$,
\eqref{dim:three-terms} at $z=1$ gives zero in each row except
the last, which gives $A_r\pi_{r+1}(1)$. To apply
\eqref{dim:row-test}, we verify $\pi_i(1)>0$ up to $i=r+1$.
By the binomial formula, $\binom ci\pi_i(1)$ is the coefficient
of $s^i$ in
\[
 (1-s)^{b-i}(1+s)^{a+i}=(1+s)^{2i+4}(1-s^2)^{b-i}.
\]
For $1\le i\le r+1\le5$ this coefficient is at least
$\binom{2i+4}i-(b-i)\binom{2i+4}{i-2}$, with the second term
zero if $i=1$. The only possible further term has the positive
factor $\binom{b-i}2$ when $i\ge4$. For $i=2,3,4,5$,
\eqref{dim:cutoff} gives $b\le28,14,11,10$, respectively.
The five lower bounds are $6,2,10,33,182$. This proves
\eqref{dim:W} by \eqref{dim:row-test}.

\smallskip\noindent
\textit{The second form.}
We use the basis $\pi_i/t_i$ in \eqref{tt:V-energy} so that
$V(\pi_i/t_i)=\pi_i$. To compute the first term, we claim
\begin{equation}\label{dim:pairing}
 [\pi_i(z\pi_j)']=
 \begin{cases}
 -d_j [\pi_j^2],&i<j,\\
 (j+1)[\pi_j^2],&i=j,\\
 0,&i>j .
 \end{cases}
\end{equation}
The last two cases follow by comparing degrees. For $i\le j$,
use $zw'/w=-b-1+(c+1)/(1+z)$ and integrate by parts to get
\[
 [\pi_i(z\pi_j)']=[((b+1)\pi_i-z\pi_i')\pi_j]
               -(c+1)[\pi_j/(1+z)].
\]
Here $(\pi_i-1)/(1+z)$ is orthogonal to $\pi_j$ since
$\pi_i(-1)=1$. Taking $i=j$ gives $(c+1)[\pi_j/(1+z)]=d_j[\pi_j^2]$.
For $i<j$ the first term vanishes, proving \eqref{dim:pairing}.

Let $M$ be the matrix of the second form in \eqref{dim:matrix-entry}
in the basis $\pi_i/t_i$, with $k-1$ replaced by $q\ge0$.
To check the signs of the rows we divide row $i$ by
$h_i:=[\pi_i^2]/t_i>0$. By \eqref{tt:ratios},
\[
 h_0=1,\qquad h_{i+1}=\frac{B_{i+1}t_i}{A_i t_{i+1}}h_i .
\]
Equations \eqref{dim:three-terms} and \eqref{dim:pairing} now give
\begin{align}
 \frac{(Mx)_i}{h_i}
 &=2(i+1)x_i-d_i\sum_{j<i}x_j
             -\frac1{h_i}\sum_{j>i}d_j h_j x_j\notag\\
 &\quad+qt_i\big((A_i+B_i-2)x_i-A_{i-1}x_{i-1}-B_{i+1}x_{i+1}\big),
 \label{dim:row-values}
\end{align}
omitting terms outside $0,\ldots,r$. The off-diagonal entries
are negative. By \eqref{dim:W} and \eqref{dim:row-test}, it suffices to find $x>0$
giving positive rows for some $0\le q\le k_0-1$.

If $r=0$, the only entry is $2+6(k_0-1)/(b-1)>0$.
For $13\le n\le34$ take $q=k_0-1$. Direct substitution in
\eqref{dim:row-values} gives the following strict lower bounds.
\begin{equation}\label{dim:positive-checks}
 \begin{array}{c|c|c}
 n&x&\min_i (Mx)_i/h_i\\ \hline
 13\text{--}16 &(1,1)&>1\\
 17\text{--}20 &(1,2,1)&>1/2\\
 21\text{--}24 &(8,23,29,15)&>1/2\\
 25 &(3,10,13,8,1)&>1/4\\
 26 &(306,1069,1546,1070,228)&>1/16\\
 27 &(5,17,24,14)&>1/2\\
 28 &(13,46,66,42)&>1/4\\
 29\text{--}32 &(2,7,9)&>2/5\\
 33 &(5,19,26)&>1/2\\
 34 &(12,47,66)&>1/4
 \end{array}
\end{equation}
To check the row of \eqref{dim:positive-checks} for $n=26$, use $b=10$, $q=1$, $t_4=d_4=2$,
$A_4=60$, $B_4=12$ and $A_3=49/4$. The last row gives
\[
 \frac{(Mx)_4}{h_4}
 =10\cdot228-2\cdot3991
       +2\left(70\cdot228-\frac{49}{4}\cdot1070\right)=3 .
\]
In order from $i=0$ to $4$, the values of $(Mx)_i/h_i$ are
\[
 \left(\frac{195425}{892584},\frac{3191}{50715},
             \frac{15291}{4312},\frac{60}{49},3\right).
\]

For $35\le n\le62$ we have $r=1$ and $14<b\le28$.
Take $q=b-4\le k_0-1$ and $x=(7,b+6)$. Then
\begin{align*}
 \frac{(Mx)_0}{h_0}
 &=\frac{4\big(b^2((b-6)(28-b)-5)+170b+348\big)}
             {3(b-2)(b-1)(b+1)},\\
 \frac{(Mx)_1}{h_1}
 &=\frac{2\big(b^2((91-3b)b-155)-551b-138\big)}
             {(b-3)(b-1)(b+2)}.
\end{align*}
The first is positive since $170-5b\ge30$. For the second,
concavity gives $(91-3b)b\ge196$ on $[14,28]$. Hence the
numerator is at least twice
$41b^2-551b-138\ge184$.
This proves positivity of both forms in \eqref{dim:matrix-entry}
by \eqref{dim:row-test}.

By \eqref{dim:form-split}, it follows that $\mathcal Q(H)>0$
for every nonzero $H$. This proves Theorem~\ref{dim:positivity}
by \eqref{app:goal}.
\hfill$\square$

\section*{Use of generative AI}

We used OpenAI Codex primarily to carry out and check the detailed
calculations in 
Appendix~\ref{app:algebra} that led to
the sharp dimension range $n\le N(k)$ for compactness.
Codex also assisted with the literature
search, and the preparation of the English text and \LaTeX\ source.

\end{document}